\documentclass[11pt,a4paper,reqno]{amsart}
\usepackage[margin=27mm,footskip=30pt]{geometry}
\usepackage[T1]{fontenc}
\usepackage{lmodern}
\usepackage{amssymb,mathtools}
\usepackage{microtype,booktabs,needspace}
\usepackage[hidelinks,bookmarksnumbered=true]{hyperref}
\hypersetup{
  pdftitle={Large deviations and fluctuations in the sparse edge–two-star–triangle exponential random graph model},
  pdfauthor={Hui-Lin Liu, Song-Hao Liu and Dawei Lu}
}

\makeatletter
\g@addto@macro\@adjustvertspacing{%
  \setlength{\abovedisplayskip}{11pt plus 3pt minus 3pt}%
  \setlength{\belowdisplayskip}{11pt plus 3pt minus 3pt}%
  \setlength{\abovedisplayshortskip}{3pt plus 2pt minus 1pt}%
  \setlength{\belowdisplayshortskip}{7pt plus 2pt minus 2pt}%
  \setlength{\jot}{4pt}}
\AtBeginDocument{\normalsize}

\renewcommand{\ps@plain}{\ps@empty
  \def\@oddfoot{\normalfont\normalsize\hfil\thepage\hfil}%
  \let\@evenfoot\@oddfoot}
\renewcommand{\@seccntformat}[1]{\csname the#1\endcsname\quad}
\renewcommand{\section}{\@startsection{section}{1}{\z@}%
  {-3.5ex plus -1ex minus -.2ex}{2.3ex plus .2ex}{\normalfont\Large\bfseries\raggedright}}
\renewcommand{\subsection}{\@startsection{subsection}{2}{\z@}%
  {-3.25ex plus -1ex minus -.2ex}{1.5ex plus .2ex}{\normalfont\large\bfseries\raggedright}}

\renewcommand{\maketitle}{%
  \vspace*{30pt}%
  \begingroup\centering
    {\linespread{1}\fontsize{17.28}{22}\selectfont\@title\par}%
    \vspace{16pt}%
    {\large\def\and{, }\authors\par}%
    \vspace{10pt}%
    {\itshape\affiliation\par}%
  \endgroup
  \vspace{24pt}}
\renewenvironment{abstract}
  {\small
   \centerline{\bfseries Abstract}\nobreak\smallskip
   \leftskip=2.5em\relax\rightskip=2.5em\relax
   \noindent\ignorespaces}
  {\par\medskip
   \noindent\textbf{Keywords: }\@keywords.\par
   \noindent\textbf{MSC 2020: }\@subjclass.\par}
\makeatother

\DeclareMathOperator{\Hom}{Hom}
\newtheorem{theorem}{Theorem}[section]
\newtheorem{proposition}{Proposition}[section]
\newtheorem{lemma}{Lemma}[section]
\theoremstyle{definition}
\newtheorem{remark}{Remark}[section]
\numberwithin{equation}{section}
\title[Large deviations and fluctuations in a sparse ERGM]{Large deviations and fluctuations in the sparse\\ edge--two-star--triangle exponential random graph model}

\author[H.-L. Liu]{Hui-Lin Liu}
\author[S.-H. Liu]{Song-Hao Liu}
\author[D. Lu]{Dawei Lu}
\newcommand{\affiliation}{School of Mathematical Sciences, Dalian University of Technology\\ Dalian, Liaoning, China}
\email[Hui-Lin Liu]{\href{mailto:liuhuilin2@mail.dlut.edu.cn}{liuhuilin2@mail.dlut.edu.cn}}
\email[Song-Hao Liu]{\href{mailto:liusonghao@dlut.edu.cn}{liusonghao@dlut.edu.cn}}
\email[Dawei Lu (corresponding author)]{\href{mailto:ludawei_dlut@163.com}{ludawei\_dlut@163.com}}

\subjclass[2020]{60F05; 05C80; 60C05; 82B20}
\keywords{sparse exponential random graphs, free energy, large deviations, subgraph counts, normal and Poisson approximations, Stein's method}

\begin{document}
\maketitle

\begin{abstract} In this paper, we study edge and subgraph counts in sparse exponential random graphs with a two-star penalty and a triangle reward. For power-law coefficients, we characterize when the graph stays sparse and when it is complete with high probability. In each sparse regime we compute the free energy (the limiting normalized log partition function) and bound the edge upper tail on the same exponential scale. On the one hand, when the mean degree stays finite, we approximate the edge count by a normal law with error $O(n^{-1/2})$ and the triangle count by a Poisson law with error $O(n^{-1})$. On the other hand, when the mean degree diverges, we obtain normal approximation bounds for the edge count under explicit conditions on the interaction coefficients. For fixed connected subgraphs satisfying an explicit sparsity condition, the standardized subgraph and edge counts approach each other in mean square. The proofs use exponential tilting for edge upper tails, single-edge updates in Stein's method for normal approximation, and triangle insertion for Poisson approximation. \end{abstract}

\section{Introduction}\label{sec:introduction}

In exponential random graph models (ERGMs), the probability that two vertices are joined by an edge can depend on which other edges are present. A positive triangle coefficient, for example, favours joining vertices that share a neighbour, since the new edge completes a triangle (see Frank and Strauss~\cite{FrankStrauss1986}). We study local clustering in \emph{sparse} networks~\cite{WattsStrogatz1998}, where the marginal edge probability tends to zero as the network grows. At bounded mean degree, triangles can concentrate on a small set of vertices both in models that reward triangles~\cite{BurdaJurkiewiczKrzywicki2004} and in independent graphs conditioned to contain many of them~\cite{ChakrabortyHofstadHollander2026}. In the model we study, a triangle reward favours closure, while a penalty on \emph{two-stars}, pairs of edges with a common endpoint, makes adding an edge at a high-degree vertex more costly.

We consider simple graphs on $[n]\coloneqq\{1,\ldots,n\}$, that is, undirected graphs with no loops or multiple edges. The edge indicators $y\in\{0,1\}^N$ of a graph $G_y$ are indexed by $\mathcal I\coloneqq\{\{i,j\}:1\le i<j\le n\}$, where $N\coloneqq|\mathcal I|=\binom n2$. For $i<j$, $y_{ij}\coloneqq y_{\{i,j\}}$ equals $1$ if $i$ and $j$ are joined and $0$ otherwise. In the random graph $G\coloneqq G_Y$, let $E$ count edges and $T$ count unlabelled triangles. A vertex $i$ of degree $d_i$ is the centre of $\binom{d_i}{2}$ two-stars, so their total number is $S\coloneqq\sum_{i=1}^n\binom{d_i}{2}$. We assign $G$ the Gibbs law
\begin{equation}\label{eq:intro-model}
 \begin{split}
 \mathbb P(G)&\coloneqq Z_n^{-1}\exp\{(a-\eta\log n)E(G)-b_nS(G)+t_nT(G)\},\\
 b_n&\coloneqq Bn^{-\gamma_1},\qquad t_n\coloneqq Cn^{-\gamma_2},
 \end{split}
\end{equation}
where $a\in\mathbb R$, $B,C\ge0$, $0<\eta\le1$ and $\gamma_1,\gamma_2\ge0$ are fixed. Here $a$ is the constant term in the edge parameter $a-\eta\log n$. The exponent in \eqref{eq:intro-model} is the energy function, and the partition function $Z_n$ is the sum of the resulting weights over all simple graphs on $[n]$. In each sparse regime we call the limit of $v_n^{-1}\log Z_n$ the \emph{free energy}, where $v_n$ is the scale specified in Theorem~\ref{thm:log-partition}. The edge--triangle model is the special case $B=0$.

With $B=C=0$, \eqref{eq:intro-model} reduces to the Erd\H{o}s--R\'enyi law $\mathbb P_{q_n}$ with edge log odds $a-\eta\log n$ and edge probability $q_n\coloneqq e^a n^{-\eta}/(1+e^a n^{-\eta})$. The mean degree is asymptotic to $e^a n^{1-\eta}$, so it grows sublinearly for $\eta<1$ and stays bounded at $\eta=1$. Inserting a fixed absent edge creates on average $2(n-2)q_n$ two-stars and $(n-2)q_n^2$ triangles. Since these expected increments have different orders as $q_n\to0$, we allow each coefficient to remain constant or decay at its own rate.

When the interactions are restored, each independent graph weight is multiplied by $e^{-b_nS+t_nT}$. The resulting density is
\[
 \frac{d\mathbb P}{d\mathbb P_{q_n}}(G)
 =\frac{\exp\{-b_n S(G)+t_n T(G)\}}
 {\mathbb E_{q_n}\!\left[\exp\{-b_n S(G)+t_n T(G)\}\right]}.
\]
With only a two-star penalty, the interaction weight $e^{-b_nS}$ factors over vertices. For $\eta=1$, $b_n=b>0$ and $t_n=0$, Annibale and Courtney~\cite{AnnibaleCourtney2015} and Akara-pipattana and Evnin~\cite{AkaraEvnin2025} derived the limiting degree law and free energy of the finite-mean-degree two-star model. Such weights also occur in Mukherjee's model~\cite[Eq.~(2)]{Mukherjee2020} on $G(n,\lambda/n)$ for fixed $\lambda>0$. On the same reference graph, the mean degree has a finite limit in the critical window when vertices in triangles are rewarded~\cite[Theorem~3.1]{ChakrabortyHofstadHollanderTame2026}. Cook and Dembo~\cite[Theorem~1.5]{CookDembo2024} study the typical structure under subgraph-count weights when the sparse reference graph has diverging mean degree.

The combination of a two-star penalty and a triangle reward also occurs in empirical network models. For example, in their study of venture capital co-investment, Gaonkar and Mele~\cite{GaonkarMele2023} interpret the two-star penalty as the cost of dividing resources among partners and find a positive triangle effect. Smith, Calder and Browning~\cite{SmithCalderBrowning2016} found negative two-star and positive triangle coefficients in the Florentine marriage network. Related work models closure in corporate board interlocks through shared partners and weighted connections~\cite{KimHowardPahnkeBoeker2016}, or combines a two-star penalty with a modified triangle count in simulations at mean degree close to six~\cite{AkaraChotibutEvnin2021}.

Whether the graph stays sparse depends on both interaction strengths. Without a two-star penalty, Jonasson~\cite[Theorems~4.1 and~4.5]{Jonasson1999} showed that a strong triangle reward can make the graph nearly complete for reference graphs of bounded or diverging mean degree. Since each triangle contains three two-stars, the interaction in our model can be written as $-b_n(S-3T)+(t_n-3b_n)T$, where $S-3T$ counts open two-stars. When the graph consists of a clique and isolated vertices, every two-star is closed, so the interaction reduces to $(t_n-3b_n)T$. For the fixed powers in \eqref{eq:intro-model}, we show that the graph is sparse precisely when $t_n=O(n^{-1})$ or $t_n\le3b_n$ eventually. Otherwise it is complete with high probability. Adding a small penalty to a sparse edge--triangle model with diverging mean degree can make local triangle concentration less likely. At the same reward and edge parameter, the triangle mean can exceed its value in $G(n,q_n)$ under the small penalty and fall below it under a larger one (Proposition~\ref{prop:triangle-penalty-comparison}).

In each sparse regime we compute the free energy and bound the probability that the edge count exceeds its typical value by a fixed proportion. For $0<\eta<1$ the weak-penalty bound has the same exponent as in the independent graph at the same edge parameter. On the balance line $\gamma_1=1-\eta$ with $B>0$, a fixed relative excess of edges is exponentially less likely than in an independent graph of the same mean degree.

At finite mean degree we approximate the edge count by a normal law and the triangle count by a Poisson law. The error bounds also apply when $b_n=0$ and $t_n=O(n^{-1})$. At fixed $b_n=B$, raising $t_n$ from zero to a constant $C\in(0,3B]$ leaves the limiting degree distribution unchanged and multiplies the limiting mean triangle count by $e^C$. When the mean degree grows, the edge count still admits a quantitative normal approximation under weak penalties and on the balance line with $2Be^a<1$. Under the same assumptions, the standardized count of a fixed connected subgraph approaches the standardized edge count in $L^2$ if pairs of copies sharing exactly one edge dominate its variance in the independent graph of the same mean degree.

For triangles in the independent graph of the same mean degree, pairs sharing an edge dominate the variance when the mean degree grows faster than $\sqrt n$, as in the \emph{dense} case~\cite{Rucinski1988}. The contribution from individual triangles is comparable at mean degree of order $\sqrt n$ and dominates below that scale. Under either penalty regime, our variance formula has one term from individual triangles and another from edge-count fluctuations.

To bound the upper tail of the edge count, we express the exponential moment in the Chernoff bound as a ratio of partition functions by shifting the edge parameter. Our normal approximation uses a single-edge update. At finite mean degree we weight the resulting Stein identity by a function of the endpoint degrees. In the same regime we obtain the Poisson approximation by inserting a triangle, adapting Barbour's argument for independent graphs~\cite{Barbour1982}. When the mean degree grows, we use the edge and triangle drifts together to compute the triangle variance.

\medskip\noindent\textbf{Organization.} Section~\ref{sec:main} states the main results. We treat sparsity, free energy and edge upper tails in Section~\ref{sec:stability-proofs} and prove the results on edge and subgraph counts in Sections~\ref{sec:edge-proofs} and~\ref{sec:subgraph-triangle-proofs}, respectively. The supplement proves the auxiliary lemmas.

\section{Main results}\label{sec:main}

We first characterize sparsity, then compute the free energy and bound the edge upper tail in each sparse regime. The fluctuation results concern edge and subgraph counts when the mean degree stays finite or grows on the scale $n^{1-\eta}$.

\subsection{Sparse and dense regimes}\label{sec:phase-main}

We call a regime sparse if its expected edge density tends to zero and dense if that density stays bounded away from zero. For fixed $a\in\mathbb R$ and $0<\eta\le1$, write $\bar d_n\coloneqq2\mathbb EE/n$ for the mean degree. By symmetry the expected edge density is $\widetilde p_n\coloneqq\mathbb EY_{12}=\mathbb E(E/N)=\bar d_n/(n-1)$. To see how the reward can favour a dense graph, consider the complete graph $K_n$. Every two-star is closed and each edge belongs to $n-2$ triangles, so the interaction contributes $(n-2)(t_n-3b_n)/3$ per edge. For arbitrary nonnegative $b_n,t_n$, comparison with the edge cost $\eta\log n-a$ suggests the two ranges
\begin{equation}\label{eq:phase-window-regions}
 \limsup_{n\to\infty}\frac{n(t_n-3b_n)}{\log n}<3\eta,
 \qquad
 \liminf_{n\to\infty}\frac{n(t_n-3b_n)}{\log n}>3\eta.
\end{equation}
With the fixed powers in \eqref{eq:intro-model}, the limsup condition in \eqref{eq:phase-window-regions} reduces to
\begin{equation}\label{eq:stable-power-regions}
 t_n=O(n^{-1})\qquad\text{or}\qquad t_n\le3b_n\ \text{eventually}.
\end{equation}
The first condition in \eqref{eq:stable-power-regions} is equivalent to $C=0$ or $\gamma_2\ge1$. For $C>0$, the second holds exactly when $B>0$ and either $\gamma_2>\gamma_1$ or $\gamma_2=\gamma_1$ with $C\le3B$. When $B=0<C$, only the first condition can hold, recovering Jonasson's edge--triangle threshold $\gamma_2=1$~\cite[Theorems~4.1--4.5]{Jonasson1999}, with $p=q_n$ and $q=e^{t_n}$ in his notation. We now characterize sparsity by \eqref{eq:stable-power-regions} and determine the order of $E$ under weak or balanced penalties and at finite mean degree.
\begin{proposition}\label{thm:phase-selection} The edge density $E/N$ converges in $L^1$ to zero in the first range of \eqref{eq:phase-window-regions} and to one in the second. If $n(t_n-3b_n)/\log n\to\infty$, then $\mathbb P(G=K_n)\to1$.

In particular, for the fixed powers in \eqref{eq:intro-model}, $E/N\to0$ in $L^1$ if and only if \eqref{eq:stable-power-regions} holds. Otherwise, $\mathbb P(G=K_n)\to1$.

Furthermore, suppose that the fixed powers in \eqref{eq:intro-model} satisfy \eqref{eq:stable-power-regions}. If $0<\eta<1$ and $\gamma_1\geq1-\eta$, let $\rho>0$ be the unique solution of
\begin{equation}\label{eq:balance-equation}
 \log\rho+2B\rho=a.
\end{equation}
Then
\begin{equation}\label{eq:phase-sparse-lln}
 \frac{2E}{n^{2-\eta}}\xrightarrow{\mathbb P}
 \begin{cases}
 e^a,&\gamma_1>1-\eta,\\
 \rho,&\gamma_1=1-\eta,
 \end{cases}
\end{equation}
and the same limits hold for $2\mathbb EE/n^{2-\eta}$. If instead $\eta=1$, there are constants $0<c_1<c_2<\infty$ such that
\[
 \mathbb P(c_1n\leq E\leq c_2n)\longrightarrow1,
\]
where the constants depend only on the fixed parameters. \end{proposition}

\begin{remark}\label{rem:reward-excess} In Proposition~\ref{thm:phase-selection}, even $nt_n\to\infty$ is compatible with sparsity if the excess reward $t_n-3b_n$ is small. For example, with $b_n=n^{-1/2}$ and $t_n=3b_n+1/n$, the excess is only $1/n$ and the graph is sparse. With general coefficient sequences, the critical limit $n(t_n-3b_n)/\log n\to3\eta$ requires finer estimates. Fixed powers exclude this limit, and the graph is complete with high probability precisely when $t_n>3b_n$ eventually and $nt_n\to\infty$. In particular, the graph remains sparse for $b_n=B/n$ and $t_n=C/n$ even when $C>3B$. \end{remark}

\subsection{Free energy and edge upper tails}\label{sec:edge-deviations-main}

When $0<\eta<1$, the free energy depends on the penalty regime. We distinguish weak, balanced and strong penalties by the expected two-star cost of adding an edge. At fixed positive edge density, the expected numbers of two-stars and triangles created by an edge insertion are both of order $n$ in an independent graph, explaining the usual $1/n$ scaling (see Chatterjee and Diaconis~\cite[equation~(1.2)]{ChatterjeeDiaconis2013} for triangles). In $G(n,q_n)$ the expected two-star cost is $2b_n(n-2)q_n$, since each endpoint contributes one two-star per existing neighbour. For $B>0$ and $0<\eta<1$, this cost vanishes when $\gamma_1>1-\eta$, tends to $2Be^a$ on the balance line $\gamma_1=1-\eta$, and diverges when $\gamma_1<1-\eta$. On the balance line, $\rho<e^a$ by \eqref{eq:balance-equation}, so the penalty reduces the leading coefficient of the mean degree.

At finite mean degree ($\eta=1$), we express the free energy in terms of the limiting degree law. In the independent reference graph this law is Poisson. With a fixed two-star penalty $b$ and zero triangle reward, each vertex of degree $k$ contributes the factor $e^{-b\binom{k}{2}}$ because it is the centre of $\binom{k}{2}$ two-stars. Annibale and Courtney~\cite[Section~3]{AnnibaleCourtney2015} and Akara-pipattana and Evnin~\cite[Section~5]{AkaraEvnin2025} derived the degree weights and free energy for this edge--two-star model at finite mean degree. Mukherjee~\cite[Definition~1.3 and Theorem~1.4]{Mukherjee2020} considers $G(n,\lambda/n)$ weighted by $\exp\{\sum_{i=1}^n f(d_i)\}$. Setting $f(k)=-b\binom{k}{2}$ leads to the following normalizing sum for his degree law
\begin{equation}\label{eq:finite-function}
 F_b(z)\coloneqq\sum_{k=0}^{\infty}e^{-b\binom{k}{2}}\frac{z^k}{k!},
 \qquad b,z\geq0.
\end{equation}
For each $z>0$, the summands normalized by $F_b(z)$ form a degree distribution with mean $zF_b'(z)/F_b(z)$. In the zero-reward model, Mukherjee's variational formula equates $z^2$ to $e^a$ times this mean. The resulting equation $z=e^aF_b'(z)/F_b(z)$ has a unique positive solution $z_b$. We write the corresponding degree law and its mean as
\begin{equation}\label{eq:finite-law}
 \pi_b(k)\coloneqq\frac{e^{-b\binom{k}{2}}z_b^k}{k!F_b(z_b)}\quad(k\ge0),\qquad
 d_b\coloneqq\sum_{k=0}^{\infty}k\pi_b(k)=e^{-a}z_b^2.
\end{equation}
At $\eta=1$, Lemma~\ref{lem:triangle-stein}(i) shows that the law of a fixed vertex degree is within $O(n^{-1})$ of $\pi_{b_n}$ in total variation under \eqref{eq:stable-power-regions}. Thus an admissible triangle reward preserves the limit $\pi_b$ when $b_n\to b$, by \eqref{eq:finite-law} and continuity of $z_b$. Write $z_b(u)$ and $d_b(u)$ for the root and mean at intercept $u$. The following theorem expresses the free energy in terms of the penalty strength for $0<\eta<1$ and of $F_b(z_b)$ and $d_b(a)$ for $\eta=1$.

\begin{theorem}\label{thm:log-partition} Assume that the fixed-power coefficients in \eqref{eq:intro-model} satisfy the sparsity condition \eqref{eq:stable-power-regions}.
\begin{subequations}\label{eq:leading-log-partition}
\begin{enumerate}
\item[(i)] Suppose $0<\eta<1$ and the two-star penalty is weak or balanced, that is, $B=0$ or $\gamma_1\ge1-\eta$. Set $\beta\coloneqq\lim_{n\to\infty}b_n n^{1-\eta}$ and let $x_*>0$ solve $\log x_*+2\beta x_*=a$. Then
\begin{equation}\label{eq:free-energy-weak-balanced}
 \frac{\log Z_n}{v_n}\longrightarrow x_*+\beta x_*^2,
 \qquad v_n\coloneqq \frac{n^{2-\eta}}{2}.
\end{equation}
\item[(ii)] Suppose $0<\eta<1$ and the two-star penalty is strong, that is, $B>0$ and $\gamma_1<1-\eta$. With $x_*\coloneqq(1-\eta-\gamma_1)/(2B)$, we have
\begin{equation}\label{eq:free-energy-strong}
 \frac{\log Z_n}{v_n}\longrightarrow Bx_*^2,
 \qquad v_n\coloneqq \frac{n^{1+\gamma_1}(\log n)^2}{2}.
\end{equation}
\item[(iii)] At finite mean degree ($\eta=1$), set $b\coloneqq\lim_{n\to\infty}b_n$ and $x_*\coloneqq d_b(a)$. Let $F_b$ and $z_b$ be as in \eqref{eq:finite-function}--\eqref{eq:finite-law}. Then
\begin{equation}\label{eq:free-energy-finite}
 \frac{\log Z_n}{v_n}\longrightarrow 2\log F_b(z_b)-d_b(a),
 \qquad v_n\coloneqq \frac n2.
\end{equation}
\end{enumerate}
\end{subequations}
\end{theorem}

The parameter $x_*$ in Theorem~\ref{thm:log-partition} is also the typical value of the rescaled edge count $X_n$ in each regime. Under a strong penalty, for example, $2E/(n^{1+\gamma_1}\log n)\to x_*$ in $L^1$ by Section~\ref{sec:partition-proof}. The next theorem bounds $\mathbb P(X_n>x)$ for fixed $x>x_*$ on the free-energy scale $v_n$ in \eqref{eq:leading-log-partition}.

\begin{theorem}\label{thm:deviation-costs} Assume the conditions of Theorem~\ref{thm:log-partition} and retain its notation. In each regime, for every fixed $x>x_*$ and $0<\varepsilon<I(x)$, there is $n_0$ such that
\begin{equation}\label{eq:edge-upper-tail}
 \mathbb P(X_n>x)\leq \exp\{-v_n[I(x)-\varepsilon]\},\qquad n\geq n_0,
\end{equation}
where $n_0$ may depend on $x,\varepsilon$ and the fixed model parameters.
\begin{enumerate}
\item[(i)] For weak or balanced penalties with $0<\eta<1$, take $X_n\coloneqq2E/n^{2-\eta}$. Under a weak penalty $x_*=e^a$, and on the balance line $x_*=\rho$ from \eqref{eq:balance-equation}. In both cases, take
\begin{equation}\label{eq:edge-deviation-rate}
 I(x)\coloneqq x\log(x/x_*)-x+x_*+\beta(x-x_*)^2.
\end{equation}
\item[(ii)] Under a strong penalty with $0<\eta<1$, take $X_n\coloneqq 2E/(n^{1+\gamma_1}\log n)$. If $t_n=o(b_n)$, take $I(x)\coloneqq B(x-x_*)^2$. When $\gamma_2=\gamma_1$ and $0<C\le3B$, put
\[
 x_-\coloneqq\frac{1-\gamma_1}{2B(1-\sqrt{1-C/(3B)})},\qquad
 x_+\coloneqq\frac{x_-}{\sqrt{1-C/(3B)}}\ \ (C<3B),
\]
with $x_+\coloneqq\infty$ when $C=3B$. For these coefficients, take
\[
 I(x)\coloneqq
 \begin{cases}
 B(x-x_*)^2,& x_*<x\le x_-,\\
 B(x_--x_*)^2+2B(x_--x_*)(x-x_-),& x_-<x<x_+,\\
 Bx_*^2+\eta x+(B-C/3)x^2,& x\ge x_+,\ C<3B .
 \end{cases}
\]
\item[(iii)] At finite mean degree ($\eta=1$), take $X_n\coloneqq 2E/n$ and
\[
 I(x)\coloneqq\sup_{z\ge0}\left\{zx-\int_a^{a+z}d_b(u)\,du\right\}.
\]
\end{enumerate}
\end{theorem}

\begin{remark}\label{rem:edge-deviations} We compare the upper-tail bound for the edge count in Theorem~\ref{thm:deviation-costs} with the corresponding binomial tail in $Q_n\coloneqq G(n,\widetilde p_n)$, the independent graph of the same mean degree. On the balance line its edge probability satisfies $\widetilde p_n\sim\rho n^{-\eta}$. For fixed $x>\rho$, let $k_n\coloneqq\lfloor v_nx\rfloor+1$ be the smallest edge count for which $X_n>x$. Under $Q_n$, $E\sim\operatorname{Bin}(N,\widetilde p_n)$ with $N\widetilde p_n/v_n\to\rho$. Since $k_n/v_n\to x$, Stirling's formula yields
\[
 Q_n(X_n>x)\ge Q_n(E=k_n)
 =\exp\bigl\{-v_n[x\log(x/\rho)-x+\rho+o(1)]\bigr\}.
\]
The binomial Chernoff bound has the same exponent. By contrast, the Gibbs exponent in \eqref{eq:edge-deviation-rate} contains the additional term $B(x-\rho)^2$. Using \eqref{eq:edge-upper-tail} for the numerator and the binomial lower bound for the denominator, we obtain
\[
 \limsup_{n\to\infty}\frac{1}{v_n}
 \log\frac{\mathbb P(X_n>x)}{Q_n(X_n>x)}
 \le -B(x-\rho)^2.
\]
The exponent in \eqref{eq:edge-upper-tail} agrees with the binomial exponent under a weak penalty, and also at $\eta=1$, $b=0$, since $d_0(u)=e^u$ in \eqref{eq:finite-law}. \end{remark}

\Needspace{13\baselineskip}
\subsection{Edge fluctuations}\label{sec:edge-fluctuations-main}

Theorem~\ref{thm:deviation-costs} bounds the probability of an excess that is a fixed proportion of the typical edge count. At the scale of the standard deviation, we obtain a normal approximation for the edge count and determine its leading variance in each of the three ranges below. The constants $B_0,C_0,M$ in the table are fixed and nonnegative.

\medskip
\begin{center}
\small
\renewcommand{\arraystretch}{1.20}
\setlength{\tabcolsep}{0pt}
\begin{tabular*}{\linewidth}{@{\extracolsep{\fill}}lp{.36\linewidth}l@{}}
\toprule
Range & Two-star penalty & Reward and other assumptions\\
\midrule
Finite mean degree (F) & $\eta=1$, $0\leq b_n\leq B_0$ & $0\leq t_n\leq3b_n$ or $0\leq t_n\leq C_0/n$\\
Weak penalty (W) & \raggedright $0<\eta<1$, with $B=0$ or \mbox{$\gamma_1>1-\eta$} & $0\leq t_n\leq\max\{3b_n,2b_n+M/n\}$\\
Balance line (B) & \raggedright $0<\eta<1$, $B>0$, \mbox{$\gamma_1=1-\eta$} & $0\leq t_n\leq3b_n$, $2Be^a<1$\\
\bottomrule
\end{tabular*}
\end{center}
\medskip\noindent In asymptotic statements the coefficient bounds must hold for all sufficiently large $n$. In finite-sample estimates they must hold at each $n$ under consideration. Independent graphs fall under (F) when $\eta=1$ and under (W) when $0<\eta<1$.

We standardize counts using their Gibbs means and standard deviations. Write $d_\ast$ for either the Kolmogorov distance or the Wasserstein distance, defined respectively by
\[
d_{\mathrm{Kol}}(X,Y)\coloneqq\sup_{z\in\mathbb R}|\mathbb P(X\le z)-\mathbb P(Y\le z)|,
 \quad d_{\mathrm{Wass}}(X,Y)\coloneqq\sup_{\operatorname{Lip}(f)\le1}|\mathbb E f(X)-\mathbb E f(Y)|,
\]
where the Lipschitz constant is $\operatorname{Lip}(f)\coloneqq\sup_{u\ne v}|f(u)-f(v)|/|u-v|$ for $f:\mathbb R\to\mathbb R$.

At finite mean degree, the leading coefficient of the edge variance depends on the degree law $\pi_b$ in \eqref{eq:finite-law} at the original intercept $a$. For $D\sim\pi_b$, write $s_b^2\coloneqq\operatorname{Var}(D)$ and define
\begin{equation}\label{eq:finite-edge-variance-coefficient}
 \sigma_b^2\coloneqq\frac{d_bs_b^2}{2(2d_b-s_b^2)}.
\end{equation}

Under a weak penalty, the mean and variance of $E$ are both asymptotic to $Nq_n$. We quantify the errors in this regime using $\delta_n\coloneqq b_n(1+nq_n)+t_n(1+nq_n^2)$ and $\alpha_n\coloneqq2(n-2)e^Mq_n(b_n+t_n)$. In all three sparse regimes, the next theorem estimates the edge-count variance and bounds the normal approximation error in both distances (for normal approximation in dense ERGMs, see Fang, Liu, Shao and Zhao~\cite{FangLiuShaoZhao2026}).

\Needspace{7\baselineskip}
\begin{theorem}\label{thm:edge-fluctuations} Let $Z\sim N(0,1)$. The following estimates hold uniformly over the admissible triangle coefficients, for all sufficiently large $n$.
\begin{enumerate}
\item[(i)] Under (F),
\begin{equation}\label{eq:finite-edge-moments}
 \left|\frac{\mathbb EE}{n}-\frac{d_{b_n}}2\right|\leq\frac K n,
 \qquad
 \left|\frac{\operatorname{Var}(E)}n-\sigma_{b_n}^2\right|
 \leq K n^{-1/2},
\end{equation}
and
\begin{equation}\label{eq:finite-edge-normal}
 d_\ast\!\left(\frac{E-\mathbb EE}{\sqrt{\operatorname{Var}(E)}},Z\right)
\leq Kn^{-1/2}.
\end{equation}
In particular, $2E/n-d_{b_n}\to0$ in $L^2$.
\item[(ii)] Under (W) or (B), the expected number of edges per vertex satisfies
\begin{equation}\label{eq:degree-equilibria}
 \frac{\mathbb EE}{n}=\frac{\bar d_n}{2}=
 \begin{cases}
 \frac{(n-1)q_n}{2}\{1+O(\delta_n)\}\sim\frac{e^a}{2}n^{1-\eta},&\textnormal{in (W)},\\
 \frac{\rho}{2}n^{1-\eta}\{1+O(q_n+(nq_n)^{-1})\},&\textnormal{in (B)},
 \end{cases}
\end{equation}
and $2E/(n\bar d_n)\to1$ in $L^2$. The edge-count variance per vertex is
\begin{equation}\label{eq:unified-edge-variance}
 \frac{\operatorname{Var}(E)}{n}
 =\frac{\bar d_n}{2\{1+2b_n\bar d_n\}}
 \begin{cases}
 1+O(\alpha_n+\delta_n+q_n),&\textnormal{in (W)},\\
 1+O(q_n+(nq_n)^{-1/2}),&\textnormal{in (B)}.
 \end{cases}
\end{equation}
For either choice of $d_\ast$, we have
\begin{equation}\label{eq:growing-edge-normal}
 d_\ast\!\left(\frac{E-\mathbb EE}{\sqrt{\operatorname{Var}(E)}},Z\right)
 \leq K\left\{
 \frac{\{(b_n+t_n)\bar d_n\}^2+t_n\bar d_n q_n}{\sqrt{\bar d_n}}
 +\frac1{\sqrt{n\bar d_n}}\right\}.
\end{equation}
The bound is $O(\bar d_n^{-1/2})$ in both regimes. At $t_n=0$ it improves to $O((n\bar d_n)^{-1/2})$.
\end{enumerate}
\noindent where $K$ and the implied constants depend only on $a,B_0,C_0$ in (i) and on the fixed parameters in (ii), including the positive gap $1-2Be^a$ in (B). They do not depend on $n$ or $t_n$. Part (i) also holds uniformly for $a$ in a fixed compact interval, with the constants allowed to depend on that interval. \end{theorem}

\begin{remark}\label{rem:matched-edge-variance}\label{rem:rate-curvature} To see when edge-count fluctuations are smaller at the same mean degree, we compare the variance in Theorem~\ref{thm:edge-fluctuations} with that in the matched independent graph $Q_n$. At finite mean degree, the unpenalized law in \eqref{eq:finite-law} is $\pi_0=\operatorname{Poisson}(e^a)$, so $\sigma_0^2=e^a/2$. For $b>0$, the recursion $(k+1)\pi_b(k+1)=z_be^{-bk}\pi_b(k)$ implies $s_b^2-d_b=z_b\operatorname{Cov}_{\pi_b}(D,e^{-bD})<0$, since $e^{-bD}$ decreases with $D$. Substituting $s_b^2<d_b$ into \eqref{eq:finite-edge-variance-coefficient}, we find $\sigma_b^2<d_b/2$, the latter being the independent-edge value. When the mean degree grows, the variance ratio $\operatorname{Var}(E)/\operatorname{Var}_{Q_n}(E)$ tends to one in (W) by \eqref{eq:unified-edge-variance}. In (B), where $2Be^a<1$, this ratio tends to $(1+2B\rho)^{-1}$ and $\operatorname{Var}_{Q_n}(E)\sim\rho n^{2-\eta}/2$. By \eqref{eq:balance-equation} and \eqref{eq:edge-deviation-rate}, the limiting normalized variance equals both the second derivative of the free energy and the reciprocal curvature of the upper-tail exponent at $\rho$,
\[
 \lim_{n\to\infty}\frac{2\operatorname{Var}(E)}{n^{2-\eta}}
 =\frac{\rho}{1+2B\rho}
 =\partial_a^2(\rho+B\rho^2)=\{I''(\rho+)\}^{-1}.
\]
\end{remark}

\subsection{Subgraph fluctuations}\label{sec:subgraph-main}

The edge count can explain most of the variation in the number of copies of a fixed subgraph, but the accuracy of this approximation depends on how the copies overlap. Let $\mathcal V(H)$ and $\mathcal E(H)$ be the vertex and edge sets of a fixed connected simple graph $H$, with $v_H\coloneqq|\mathcal V(H)|$ and $e_H\coloneqq|\mathcal E(H)|\ge2$. Write $\Hom(H,G_y)$ for the set of injective edge-preserving maps from $H$ to $G_y$. The resulting embedding count is
\[
 |\Hom(H,G_y)|=\sum_{\iota:\mathcal V(H)\hookrightarrow[n]}
                    \prod_{\{i,j\}\in\mathcal E(H)}y_{\{\iota(i),\iota(j)\}}.
\]
Nonedges need not be preserved. In particular, $|\Hom(K_2,G)|=2E$, $|\Hom(P_3,G)|=2S$ and $|\Hom(K_3,G)|=6T$, where $P_3$ is the path on three vertices.

To identify the contribution of the edge count, insert a fixed missing edge in the matched independent graph. The expected number of embeddings completed by this insertion is
\[
 c_{H,n}\coloneqq\frac{e_H(n)_{v_H}}{N}\widetilde p_n^{e_H-1},
\]
where the falling factorial is $(x)_r\coloneqq x(x-1)\cdots(x-r+1)$ for integers $r\ge1$, with $(x)_0\coloneqq1$. We compare the centred embedding count with $c_{H,n}(E-\mathbb EE)$. The error comes from interactions between edges and from pairs of embeddings that share at least two edges. Both enter the estimate through
\begin{equation}\label{eq:subgraph-overlap-error}
 \Delta_{H,n}\coloneqq b_n+t_n+
 \sum_{J\subseteq H,\,e_J\ge2}
 \frac1{n^{v_J-2}\widetilde p_n^{e_J-1}},
\end{equation}
where the sum runs over subgraphs $J$ without isolated vertices and $v_J,e_J$ are their vertex and edge counts.

Each denominator in \eqref{eq:subgraph-overlap-error} is of the same order as the expected number of copies of $J$ extending a fixed present edge in $Q_n$. There are $v_J-2$ vertices left to place and $e_J-1$ edges to realize. We require
\begin{equation}\label{eq:subgraph-overlap-condition}
 n^{v_J-2}\widetilde p_n^{e_J-1}\longrightarrow\infty
 \quad\text{for every such }J\subseteq H.
\end{equation}
Since $b_n+t_n\to0$ in (W) and (B), \eqref{eq:subgraph-overlap-condition} is equivalent to $\Delta_{H,n}\to0$ in \eqref{eq:subgraph-overlap-error}. It holds for fixed trees with at least two edges throughout $0<\eta<1$, for a four-cycle exactly when $\eta<2/3$, and for $K_4$ exactly when $\eta<2/5$. Under this condition we obtain the following mean-square bound for the standardized edge and embedding counts, denoted by $\widehat W$ and $\widehat W_H$. It transfers the normal approximation from edges to embeddings.

\begin{theorem}\label{thm:subgraph-fluctuations} Under (W) or (B) and \eqref{eq:subgraph-overlap-condition}, the following bounds hold for all sufficiently large $n$, uniformly over the admissible triangle coefficients:
\begin{equation}\label{eq:subgraph-edge-remainder}
 \frac{\operatorname{Var}(|\Hom(H,G_Y)|-c_{H,n}E)}
 {c_{H,n}^2\operatorname{Var}(E)}\leq K_H\Delta_{H,n},
 \quad \left|\frac{\operatorname{Var}(|\Hom(H,G_Y)|)}
 {c_{H,n}^2\operatorname{Var}(E)}-1\right|
 \leq K_H\sqrt{\Delta_{H,n}}.
\end{equation}
For $Z\sim N(0,1)$, we also have
\begin{equation}\label{eq:subgraph-normal-transfer}
 \begin{gathered}
 \mathbb E(\widehat W_H-\widehat W)^2\leq K_H\Delta_{H,n},\\
 d_{\mathrm{Wass}}(\widehat W_H,Z)
 \leq d_{\mathrm{Wass}}(\widehat W,Z)+K_H\Delta_{H,n}^{1/2},
 \quad d_{\mathrm{Kol}}(\widehat W_H,Z)
 \leq d_{\mathrm{Kol}}(\widehat W,Z)+K_H\Delta_{H,n}^{1/3},
\end{gathered}
\end{equation}
\noindent where $K_H$ depends only on $H$, the fixed model parameters and, in (B), the positive gap $1-2Be^a$, but not on $n,t_n$. \end{theorem}

\begin{remark}\label{rem:subgraph-examples} Under \eqref{eq:subgraph-overlap-condition}, the variance comparison in Remark~\ref{rem:matched-edge-variance} extends from edges to embeddings. By \eqref{eq:subgraph-edge-remainder}, their leading variance is $c_{H,n}^2\operatorname{Var}(E)$, so for the matched independent graph $Q_n$,
\begin{equation}\label{eq:subgraph-matched-variance}
 \frac{\operatorname{Var}(|\Hom(H,G_Y)|)}{\operatorname{Var}_{Q_n}(|\Hom(H,G_Y)|)}
 \longrightarrow
 \begin{cases}
 1,&\textnormal{in (W)},\\
 (1+2B\rho)^{-1},&\textnormal{in (B)}.
 \end{cases}
\end{equation}
Thus on the balance line the degree penalty reduces the leading edge and subgraph variances by the same factor. \end{remark}

The triangle count admits a normal approximation by Theorem~\ref{thm:subgraph-fluctuations} when $\eta<1/2$. To cover sparser graphs as well, the next theorem establishes a Poisson approximation at finite mean degree and estimates the triangle mean and variance throughout (W) and (B), including $\eta\ge1/2$. The Poisson parameter depends on the triangle reward and the ratio of the second factorial moment to the mean under $\pi_b$. Write
\[
 \nu_b\coloneqq\frac{\sum_{k=0}^{\infty}k(k-1)\pi_b(k)}{d_b}
       =\frac{z_bF_b''(z_b)}{F_b'(z_b)},\qquad
 \lambda_n\coloneqq\frac{e^{t_n}\nu_{b_n}^3}{6}.
\]
A related prediction for the Poisson parameter comes from the model of Burda, Jurkiewicz and Krzywicki~\cite[Eqs.~(1) and~(10)]{BurdaJurkiewiczKrzywickiPerturb2004}, who weight simple graphs with $m$ edges by $e^{tT}\prod_i d_i!\,p_{d_i}$. Since $\sum_{i=1}^n d_i=2m$, their law with $p_k=\pi_{b_n}(k)$ and $t=t_n$ coincides with ours conditional on $E=m$. Their diagram expansion predicts the same Poisson parameter when $(p_k)$ has mean $2m/n$. With $E$ random, Theorem~\ref{thm:triangle-fluctuations}(i) approximates $\operatorname{Law}(T)$, the law of $T$, by $\operatorname{Poisson}(\lambda_n)$ in total variation. Here $d_{\rm TV}(P,Q)\coloneqq\sup_A|P(A)-Q(A)|$ over subsets $A$ of the common countable state space.

When the mean degree diverges, the relative error in the triangle variance estimate is $O(\epsilon_n)$, where
\begin{equation}\label{eq:new-error-parameters}
 \epsilon_n\coloneqq
 \begin{cases}
 \sqrt{q_n+\delta_n}+\alpha_n,&\textnormal{in (W)},\\
 q_n+(nq_n)^{-1/2},&\textnormal{in (B)}.
 \end{cases}
\end{equation}
\begin{theorem}\label{thm:triangle-fluctuations} The following estimates hold uniformly over admissible $t_n$.
\begin{enumerate}
\item[(i)] Under (F), for every $n\geq3$,
\begin{align}
 |\mathbb ET-\lambda_n|+|\operatorname{Var}(T)-\lambda_n|&\leq K/n,
 \label{eq:finite-mean-var}\\
 d_{\rm TV}\{\operatorname{Law}(T),\operatorname{Poisson}(\lambda_n)\}
 &\leq K/n.\label{eq:finite-poisson}
\end{align}
\item[(ii)] Under (W) or (B), for all sufficiently large $n$,
\begin{equation}\label{eq:ws-triangle-mean}
 \mathbb ET=\binom n3\widetilde p_n^3
 \begin{cases}
 1+O(\delta_n),&\textnormal{in (W)},\\
 1+O((nq_n)^{-1}),&\textnormal{in (B)},
 \end{cases}
\end{equation}
and
\begin{equation}\label{eq:unified-triangle-variance}
 \operatorname{Var}(T)=\left\{\frac{\bar d_n^3}{6}
       +\frac{\bar d_n^5}{2n\{1+2b_n\bar d_n\}}\right\}
       \{1+O(\epsilon_n)\}.
\end{equation}
\end{enumerate}
\noindent where $K$ and the implied constants depend only on $a,B_0,C_0$ in (i), and on the fixed parameters and, in (B), the positive gap $1-2Be^a$ in (ii), but not on $n,t_n$. \end{theorem}

At finite mean degree with $b_n=B$ and $t_n=C\le3B$, the reward enters the limiting triangle mean $e^C\nu_B^3/6$, compared with $d_B^3/6$ in the independent graph of the same limiting mean degree. The leading edge-count mean and variance depend only on $a$ and $B$ by Theorem~\ref{thm:edge-fluctuations}(i).

\begin{remark}\label{rem:triangle-variance-regimes} For diverging mean degree, the relative size of the two variance terms in \eqref{eq:unified-triangle-variance} depends on $\eta$. The edge-fluctuation term divided by the individual-triangle term is $3\bar d_n^2/\{n(1+2b_n\bar d_n)\}\asymp n^{1-2\eta}$. Thus edge fluctuations dominate for $\eta<1/2$, the terms are comparable at $\eta=1/2$, and individual triangles dominate for $\eta>1/2$. Reducing the edge term on the balance line changes the leading variance relative to $Q_n$ exactly when $\eta\le1/2$. The normal approximation in Theorem~\ref{thm:subgraph-fluctuations} applies for $\eta<1/2$, whereas the standardized triangle count under $Q_n$ has a normal limit throughout $0<\eta<1$~\cite[Theorem~2]{Rucinski1988}. \end{remark}

We conclude with an explicit example in which a small two-star penalty makes local concentrations of triangles less likely while the expected triangle count remains above that in $G(n,q_n)$. This independent graph has the same edge parameter, whereas $Q_n$ in \eqref{eq:ws-triangle-mean} matches the mean degree and varies with the penalty. To measure local concentration, let $A_n$ be the event that some $r_n\coloneqq\lceil n^{1-\eta/2}\rceil$ vertices span at least half their $\binom{r_n}{3}$ possible triangles. The following proposition compares $\mathbb P(A_n)$ with and without the penalty at fixed edge parameter and reward. A larger penalty can lower the triangle mean below that in $G(n,q_n)$. Subscripts $b,t$ indicate the penalty and reward.

\Needspace{8\baselineskip}
\begin{proposition}\label{prop:triangle-penalty-comparison} Suppose $0<\eta<2/3$ and $t_n=C/n$, with $0<6B<C$ and $2Be^a<1$. For the penalty $b_n=B/n^2$ there are constants $c_1,c_2>0$, depending only on the fixed parameters, such that for all sufficiently large $n$,
\begin{equation}\label{eq:triangle-penalty-comparison}
 \frac{\mathbb P_{b_n,t_n}(A_n)}{\mathbb P_{0,t_n}(A_n)}
 \le e^{-c_1 n^{1-3\eta/2}},\qquad
 \mathbb E_{b_n,t_n}T-\binom n3q_n^3\ge c_2 n^{2-3\eta}.
\end{equation}
In this case $\mathbb E_{b_n,t_n}T/\{\binom n3q_n^3\}\to1$. With the larger penalty $b_n=Bn^{\eta-1}$ at the same reward,
\[
 \frac{\mathbb E_{b_n,t_n}T}{\binom n3q_n^3}\longrightarrow
 \left(\frac{\rho}{e^a}\right)^3=e^{-6B\rho}<1,
\]
where $\rho$ solves \eqref{eq:balance-equation}. \end{proposition}

\section{Proofs of Proposition~\ref{thm:phase-selection} and Theorems~\ref{thm:log-partition}--\ref{thm:deviation-costs}}\label{sec:stability-proofs}

The sparse regimes identified in Proposition~\ref{thm:phase-selection} have different edge-count scales. We compute the free energy on each scale in Section~\ref{sec:partition-proof} and use the corresponding partition function estimates to bound the upper tail in Section~\ref{sec:deviation-proofs}. The auxiliary lemmas are proved in the supplement.

\subsection{Proof of Proposition~\ref{thm:phase-selection}}\label{sec:phase-proof}

To distinguish sparse from dense graphs, we compare the total weight at each edge density with the weight of the empty or complete graph, as in Jonasson's edge--triangle model~\cite[Theorems~4.1 and~4.5]{Jonasson1999}. In the sparse regime, we determine the order of the edge count using the free energy from Section~\ref{sec:partition-proof} when $0<\eta<1$ and the edge-count mean and variance from Section~\ref{sec:finite-edge-proof} when $\eta=1$.

\begin{proof}[Proof of Proposition~\ref{thm:phase-selection}.] Each triangle closes three two-stars and each edge belongs to at most $n-2$ triangles. Hence $S\ge3T$ and $3T\le(n-2)E$. With $(u)_+\coloneqq\max\{u,0\}$ and $s_n\coloneqq a-\eta\log n+(n-2)(t_n-3b_n)_+/3$, we have
\begin{equation}\label{eq:global-energy-upper}
 (a-\eta\log n)E-b_nS+t_nT=(a-\eta\log n)E-b_n(S-3T)+(t_n-3b_n)T\leq s_nE.
\end{equation}
In the first range of \eqref{eq:phase-window-regions}, $s_n\le-\varepsilon\log n$ eventually for some $\varepsilon>0$, and $Z_n\ge1$ by the empty graph. In the second, $t_n\ge3b_n$ and $s_n\ge\varepsilon\log n$ eventually. Since $S(K_n)=3T(K_n)=N(n-2)$, the complete graph alone ensures $Z_n\ge e^{Ns_n}$. By \eqref{eq:global-energy-upper}, a graph with $k$ present edges in the first range or $k$ missing edges in the second has probability at most $e^{-k|s_n|}$. Summing over graphs bounds $\mathbb P(E\ge xN)$ and $\mathbb P(N-E\ge xN)$, respectively, by
\[
 \sum_{k=\lceil xN\rceil}^N\binom Nk e^{-k|s_n|}
 \le \exp\{N(\log 2-x\varepsilon\log n)\}\longrightarrow0
 \qquad(0<x<1).
\]
As $0\le E/N\le1$, both limits also hold in $L^1$.

If $n(t_n-3b_n)/\log n\to\infty$, then $s_n/\log n\to\infty$. We now sum the same bound over all nonempty sets of missing edges to obtain
\[
 \mathbb P(G\ne K_n)\le\sum_{j=1}^N\binom Nj e^{-js_n}
 =(1+e^{-s_n})^N-1\le \exp(Ne^{-s_n})-1=o(1).
\]

For the powers in \eqref{eq:intro-model}, either condition in \eqref{eq:stable-power-regions} implies $\limsup n(t_n-3b_n)/\log n\le0$, so the first range of \eqref{eq:phase-window-regions} applies. If both fail, then $C>0$ and $\gamma_2<1$. When $B=0$ or $\gamma_2<\gamma_1$, we have $t_n-3b_n\sim Cn^{-\gamma_2}$, and in the remaining case $t_n-3b_n=(C-3B)n^{-\gamma_2}$ with $C>3B$. Thus $n(t_n-3b_n)/\log n\to\infty$, so $\mathbb P(G\ne K_n)\to0$ by the preceding bound.

To determine the edge-count scale in the sparse regime, first suppose $0<\eta<1$ and $\gamma_1\ge1-\eta$. Write $X_n=2E/n^{2-\eta}$ and $v_n=n^{2-\eta}/2$. Multiplying the graph weights by $e^{zv_nX_n}=e^{zE}$ shifts the intercept from $a$ to $a+z$. By Theorem~\ref{thm:log-partition}(i),
\[
 \frac1{v_n}\log\mathbb E e^{zv_nX_n}
 =\frac1{v_n}\log\frac{Z_n(a+z;b_n,t_n)}{Z_n(a;b_n,t_n)}
 \longrightarrow\mathcal P(a+z)-\mathcal P(a),
\]
where $\mathcal P(s)\coloneqq x+\beta x^2$ and $\log x+2\beta x=s$. For $h>0$, we use Jensen's inequality and $e^{|u|}\le e^u+e^{-u}$ to bound the mean absolute deviation as follows.
\[
h\limsup_{n\to\infty}\mathbb E|X_n-x_*|
 \le\limsup_{n\to\infty}\frac1{v_n}\log\!\sum_{z=\pm h}\mathbb E e^{zv_n(X_n-x_*)}
 =\max_{z=\pm h}\{\mathcal P(a+z)-\mathcal P(a)-zx_*\}=o(h),
\]
where the logarithm of the sum differs from that of its larger term by at most $\log 2$, and $\mathcal P'(a)=x_*$. Divide by $h$ and let $h\downarrow0$ to obtain $X_n\to x_*$ in $L^1$. Here $x_*=e^a$ when $\beta=0$ and $x_*=\rho$ when $\beta=B$, proving \eqref{eq:phase-sparse-lln} and the corresponding mean limits. At $\eta=1$, $\operatorname{Var}(E)=O(n)$ by \eqref{eq:finite-edge-moments} and, by continuity in \eqref{eq:finite-law}, $2\mathbb EE/n\to d_b(a)>0$. The assertion follows by Chebyshev's~inequality. \end{proof}

\subsection{Proof of Theorem~\ref{thm:log-partition}}\label{sec:partition-proof}

The first lemma shows that under weak or balanced penalties, removing the triangle reward changes $\log Z_n$ by $o(n^{2-\eta})$. We use this estimate at $s=a$ for the free energy and at shifted intercepts for the edge upper tail.

\begin{lemma}\label{lem:edge-field-limits} Suppose $0<\eta<1$, $b_n=Bn^{-\gamma_1}$ with $B=0$ or $\gamma_1\ge1-\eta$, and $0\le t_n\le\max\{3b_n,2b_n+M/n\}$ for fixed $M\ge0$. With $v_n\coloneqq n^{2-\eta}/2$,
\begin{equation}\label{eq:deviation-reward-negligible}
 0\le\log\frac{Z_n(s;b_n,t_n)}{Z_n(s;b_n,0)}=o(v_n)
\end{equation}
locally uniformly in $s$. The same estimate holds for nonnegative sequences with $t_n\le2b_n+M/n$ and $b_n(1+nq_n)\to0$. \end{lemma}

Under a strong penalty, a comparable triangle reward can affect the upper bound at shifted edge parameters. Set $\gamma\coloneqq\gamma_1$ and $d_n\coloneqq n^\gamma\log n$, and let $r$ vary in the graph weight
\[
 w_r(G)\coloneqq\exp\{(a+r\log n)E(G)-b_nS(G)+t_nT(G)\},\qquad Z_n(r)\coloneqq\sum_{G:\,\mathcal V(G)=[n]} w_r(G),
\]
where the sum runs over all simple graphs on $[n]$. The next lemma bounds $v_n^{-1}\log Z_n(r)$ at the original parameter $r=-\eta$ and at $r=-\eta+\theta$, the value obtained by tilting by $e^{\theta E\log n}$ in Section~\ref{sec:deviation-proofs}.
\Needspace{8\baselineskip}
\begin{lemma}\label{lem:strong-weight-estimates} Suppose $B>0$ and $0\le\gamma=\gamma_1<1-\eta$ with $0<\eta<1$. Take $c\coloneqq0$ if $t_n=o(b_n)$ and $c\coloneqq C$ if $t_n=Cn^{-\gamma}$ with $0<C\le3B$. For $v_n=n^{1+\gamma}(\log n)^2/2$ and each fixed $r>\gamma-1$ in the ranges below,
\[
 \limsup_{n\to\infty}\frac{\log Z_n(r)}{v_n}\le \mathcal P_{B,c}(r)\coloneqq
 \begin{cases}
 \displaystyle\max\left\{\frac{(1-\gamma+r)^2}{4B},\frac{r_+^2}{4(B-c/3)}\right\},&0\le c<3B,\\[3pt]
 \displaystyle\frac{(1-\gamma+r)^2}{4B},&c=3B,\ r<0 .
 \end{cases}
\]
\end{lemma}

In the proof of Theorem~\ref{thm:log-partition}, Lemma~\ref{lem:edge-field-limits} lets us remove the triangle reward in (i), and Lemma~\ref{lem:strong-weight-estimates} bounds the free energy from above in (ii). At finite mean degree we use the limiting degree law.

\begin{proof}[Proof of Theorem~\ref{thm:log-partition}.] \textbf{Part (i).} By \eqref{eq:deviation-reward-negligible} in Lemma~\ref{lem:edge-field-limits}, it suffices to evaluate $\log Z_n(s;b_n,0)$, with $s=a$ in the original model. The identity $S=\tfrac12\sum_{i=1}^n d_i^2-E$ separates the edge count from the quadratic degree penalty. Using $\sum_{i=1}^n d_i=2E$, we can complete the square about any real $m$
\[
\begin{aligned}
 (s-\eta\log n)E-b_nS
 &=(s-\eta\log n+b_n)E-\frac{b_n}{2}\sum_{i=1}^n d_i^2\\
 &=(s-\eta\log n+b_n-2b_nm)E+\frac{nb_nm^2}{2}-\frac{b_n}{2}\sum_{i=1}^n(d_i-m)^2.
\end{aligned}
\]
Choose $p$ with odds $p/(1-p)=n^{-\eta}\exp\{s+b_n-2b_nm\}$. Then $(1-p)^N(p/(1-p))^E=p^E(1-p)^{N-E}$ is the graph probability under $G(n,p)$. Summing under this law, we obtain
\begin{equation}\label{eq:degree-square-tilt}
 \log Z_n(s;b_n,0)=-N\log(1-p)+\frac{nb_nm^2}{2}
 +\log\mathbb E_{G(n,p)}\exp\!\left\{-\frac{b_n}{2}\sum_{i=1}^n(d_i-m)^2\right\}.
\end{equation}

To choose $m$, we estimate the last term in \eqref{eq:degree-square-tilt}. Under $G(n,p)$ each $d_i$ is binomial with mean $\mu\coloneqq(n-1)p$. By Jensen's inequality,
\[
\begin{aligned}
 0\le -\log\mathbb E_{G(n,p)}\exp\!\left\{-\frac{b_n}{2}\sum_{i=1}^n(d_i-m)^2\right\}
 &\le \frac{b_n}{2}\sum_{i=1}^n\mathbb E_{G(n,p)}(d_i-m)^2\\
 &=\frac{nb_n}{2}\{\mu(1-p)+(\mu-m)^2\}.
\end{aligned}
\]
We make the squared bias negligible on scale $v_n$ by matching $m$ to the reference mean degree. The edge field $s-\eta\log n$ suggests $m=xn^{1-\eta}$ with $x>0$ fixed. Then $b_n n^{1-\eta}\to\beta$ and the definition of $p$ imply
\[
 p\sim\frac p{1-p}\sim e^{s-2\beta x}n^{-\eta},
 \qquad \frac{\mu}{n^{1-\eta}}=\frac{(n-1)p}{n^{1-\eta}}\longrightarrow e^{s-2\beta x}.
\]
Thus $\mu/m\to1$ when $\log x+2\beta x=s$. The left-hand side increases strictly from $-\infty$ to $+\infty$, so this choice is unique. As $b_n\to0$, the variance and squared bias contribute only $o(1)$ on this scale, since
\[
 \frac{nb_n}{2v_n}\{\mu(1-p)+(\mu-m)^2\}
 =b_n\frac{\mu(1-p)}{n^{1-\eta}}
  +x^2(b_n n^{1-\eta})(\mu/m-1)^2=o(1).
\]
We now substitute $-\log(1-p)\sim p\sim xn^{-\eta}$ into \eqref{eq:degree-square-tilt} and restore the triangle reward by \eqref{eq:deviation-reward-negligible} to obtain
\begin{equation}\label{eq:deviation-logz}
 \begin{aligned}
 \frac{\log Z_n(s;b_n,t_n)}{v_n}
 &=-\frac{N}{v_n}\log(1-p)+\frac{nb_nm^2}{2v_n}+o(1)\\
 &=x+x^2 b_n n^{1-\eta}+o(1)\longrightarrow
 \mathcal P(s)\coloneqq x+\beta x^2,\qquad \mathcal P'(s)=x .
 \end{aligned}
\end{equation}
Differentiating $\log x+2\beta x=s$ implicitly, we find $\mathcal P'(s)=(1+2\beta x)\,dx/ds=x$. On compact intervals of $s$, $x$ is bounded above and away from zero, so the estimates are uniform. For the general sequences in Lemma~\ref{lem:edge-field-limits}, $b_n(1+nq_n)\to0$ implies $b_n n^{1-\eta}\to0$, and the same calculation applies with $\beta=0$. Equation~\eqref{eq:deviation-logz} proves \eqref{eq:free-energy-weak-balanced} at $s=a$ and supplies the tilted free energy at $s=a+\theta$ for Section~\ref{sec:deviation-proofs}.

\medskip\noindent\textbf{Part (ii).} At $r=-\eta$, the upper bound in Lemma~\ref{lem:strong-weight-estimates} reads $\limsup_n v_n^{-1}\log Z_n(-\eta)\le(1-\gamma-\eta)^2/(4B)=Bx_*^2$. For the lower bound, apply Jensen's inequality under $G(n,p)$ with $p\coloneqq x_*d_n/(n-1)$, matching its mean degree to $x_*d_n$ (see also Chatterjee and Dembo~\cite[Theorem~1.6]{ChatterjeeDembo2016})
\[
\begin{aligned}
 \log Z_n(-\eta)
 &=\log\mathbb E_{G(n,p)}\frac{w_{-\eta}(G)}{p^E(1-p)^{N-E}}\\
 &\ge -N\{p\log p+(1-p)\log(1-p)\}+(a-\eta\log n)Np-b_n n\binom{n-1}{2}p^2 .
\end{aligned}
\]
Here $n\binom{n-1}{2}p^2$ is the expected two-star count, and the triangle reward is nonnegative. Using $Np\log n=v_nx_*$, $-(1-p)\log(1-p)=O(p)$ and $\log(1/p)=(1-\gamma)\log n+O(\log\log n)$, the lower bound becomes
\[
 \begin{aligned}
 \frac{\log Z_n(-\eta)}{v_n}
 &\ge x_*\left\{\frac{\log(1/p)+O(1)}{\log n}-\eta\right\}
       -Bx_*^2\frac{n-2}{n-1}\\
 &=(1-\gamma-\eta)x_*-Bx_*^2+o(1)=Bx_*^2+o(1),
 \end{aligned}
\]
where the last equality uses $2Bx_*=1-\gamma-\eta$. Together with the upper bound this~proves~\eqref{eq:free-energy-strong}.

\Needspace{5\baselineskip}To deduce concentration of the edge count from the free energy, take $\theta$ of either sign close enough to zero that $\eta-\theta$ still satisfies the hypotheses of (ii). Since $v_nX_n=E\log n$, the tilt replaces $\eta$ by $\eta-\theta$, and therefore
\[
 \frac1{v_n}\log\mathbb E e^{\theta v_nX_n}
 =\frac1{v_n}\log\frac{Z_n(-\eta+\theta)}{Z_n(-\eta)}
 \longrightarrow\frac{(1-\gamma-\eta+\theta)^2-(1-\gamma-\eta)^2}{4B}
 =x_*\theta+\frac{\theta^2}{4B}.
\]
Apply the mean absolute deviation bound from Section~\ref{sec:phase-proof} at $\theta=\pm h$ to obtain $\limsup_n\mathbb E|X_n-x_*|\le h/(4B)$. Letting $h\downarrow0$ yields $X_n\to x_*$ in $L^1$.

\medskip\noindent\textbf{Part (iii).} At $\eta=1$ and zero reward the interaction depends only on the degrees. For $c\ge0$ and $\lambda>0$, Mukherjee's variational formula for $G(n,\lambda/n)$ with nonincreasing potential $k\mapsto-c\binom{k}{2}$ has a positive maximizer satisfying $z=\lambda F_c'(z)/F_c(z)$~\cite[Definition~1.3 and Theorem~1.4]{Mukherjee2020}. Let $D$ have the degree distribution defined by the normalized weights in \eqref{eq:finite-function}. Shifting the summation index yields $F_c'/F_c=\mathbb E e^{-cD}$, with $z$-derivative $\operatorname{Cov}(D,e^{-cD})/z\le0$. The ratio is positive and equals one at zero, so $zF_c/F_c'$ increases strictly from zero to infinity. Its inverse at $\lambda$ is the unique root $z=z_c(\log\lambda)\le\lambda$. Restoring the reference normalizing factor, we obtain
\[
\begin{aligned}
 \lim_{n\to\infty}\frac1n\log\sum_{G:\,\mathcal V(G)=[n]}
       \left(\frac{\lambda}{n-\lambda}\right)^{E(G)}e^{-cS(G)}
 &=\lim_{n\to\infty}\frac1n\log\left[(1-\lambda/n)^{-N}
       \mathbb E_{G(n,\lambda/n)}e^{-cS}\right]\\
 &=\log F_c(z)-\frac{z^2}{2\lambda}
 =\log F_c(z)-\frac{d_c(\log\lambda)}2 .
\end{aligned}
\]
Here $-N\log(1-\lambda/n)/n\to\lambda/2$, cancelling the reference term $-\lambda/2$ in the variational formula.

To recover the edge odds $e^a/n$, take $\lambda_n\coloneqq ne^a/(n+e^a)$, so $\lambda_n/(n-\lambda_n)=e^a/n$. The sum above increases in $\lambda$ and decreases in $c$. For each $0<\delta<e^a$, its value at $(\lambda_n,b_n)$ eventually lies between its values at $(e^a-\delta,b+\delta)$ and $(e^a+\delta,(b-\delta)_+)$. Local uniform convergence of $F_c,F_c'$ and uniqueness of the root $z\le\lambda$ imply that $z$ and its associated mean $z^2/\lambda$ depend continuously on $(\lambda,c)$. Letting $n\to\infty$ and then $\delta\downarrow0$ identifies the limit at $(e^a,b)$.

By \eqref{eq:stable-power-regions}, $t_n=O(n^{-1})$ or $t_n\le3b_n$ eventually, so (F) holds for $0\le u\le t_n$. To restore the reward, integrate $\partial_u\log Z_n(a;b_n,u)=\mathbb E_uT$. Lemma~\ref{lem:triangle-stein}(i) bounds the integrand uniformly, so the change is $O(t_n)=O(1)$ and vanishes on the scale $v_n=n/2$. This proves \eqref{eq:free-energy-finite}. \end{proof}

\subsection{Proof of Theorem~\ref{thm:deviation-costs}}\label{sec:deviation-proofs}

Tilting by the edge count shifts only the edge parameter, so the partition function estimates of Section~\ref{sec:partition-proof} also bound the edge upper tail. For $x>x_*$ and $\theta>0$, $e^{\theta v_nX_n}\ge e^{\theta v_nx}$ on $\{X_n>x\}$. Taking expectations and logarithms, we obtain the Chernoff bound
\begin{equation}\label{eq:edge-tail-tilt}
 \frac{1}{v_n}\log\mathbb P(X_n>x)\le-\theta x+\frac{1}{v_n}\log\mathbb E e^{\theta v_nX_n}.
\end{equation}
In (i) and (iii), $v_nX_n=E$, so the tilt replaces $a$ by $a+\theta$ and
\begin{equation}\label{eq:edge-limiting-cgf}
 \frac1{v_n}\log\mathbb E e^{\theta v_nX_n}
 =\frac1{v_n}\log\frac{Z_n(a+\theta;b_n,t_n)}{Z_n(a;b_n,t_n)} .
\end{equation}
By Theorem~\ref{thm:log-partition}, the right-hand side of \eqref{eq:edge-limiting-cgf} converges to the difference between the free energies at $a+\theta$ and $a$. In (ii), $v_nX_n=E\log n$. Multiplying by $e^{\theta v_nX_n}$ now changes the coefficient of $\log n$ in the edge parameter from $-\eta$ to $r\coloneqq-\eta+\theta$. We use Lemma~\ref{lem:strong-weight-estimates} for the resulting numerator $Z_n(r)$ and Theorem~\ref{thm:log-partition} for the denominator $Z_n(-\eta)$.

\begin{proof}[Proof of Theorem~\ref{thm:deviation-costs}.] \textbf{Part (i).} It follows from \eqref{eq:deviation-logz} that the limit in \eqref{eq:edge-limiting-cgf} is $\mathcal P(a+\theta)-\mathcal P(a)$. We minimize the limiting bound in \eqref{eq:edge-tail-tilt} by choosing the tilt satisfying $\mathcal P'(a+\theta)=x$. Since $a+\theta=\log x+2\beta x$ and $a=\log x_*+2\beta x_*$, we have $\theta=\log(x/x_*)+2\beta(x-x_*)>0$. The exponent is the~negative~of
\[
\begin{aligned}
 \theta x-\mathcal P(a+\theta)+\mathcal P(a)
 &=x\log(x/x_*)+2\beta x(x-x_*)-(x+\beta x^2)+x_*+\beta x_*^2\\
 &=x\log(x/x_*)-x+x_*+\beta(x-x_*)^2,
\end{aligned}
\]
as claimed in \eqref{eq:edge-deviation-rate}.

\medskip\noindent\textbf{Part (ii).} Set $r=-\eta+\theta$ in \eqref{eq:edge-tail-tilt}. Applying Lemma~\ref{lem:strong-weight-estimates} to the numerator and using $v_n^{-1}\log Z_n(-\eta)\to Bx_*^2$ for the denominator, we obtain
\begin{equation}\label{eq:edge-strong-tilt}
 \limsup_{n\to\infty}\frac{1}{v_n}\log\mathbb P(X_n>x)
 \le -\big\{(\eta+r)x-\mathcal P_{B,c}(r)+Bx_*^2\big\},
 \qquad r>-\eta ,
\end{equation}
where $r<0$ is also required if $c=3B$. Write $\Phi_x(r)\coloneqq(\eta+r)x-\mathcal P_{B,c}(r)+Bx_*^2$ for the exponent in braces. At an interior maximum on a differentiable branch, the field satisfies $\mathcal P_{B,c}'(r)=x$. For $c=0$, only the first quadratic is needed. In this case $\Phi_x$ is maximized at $r=2Bx-(1-\gamma)$, with $\theta=2B(x-x_*)>0$ and $\Phi_x(r)=B(x-x_*)^2$. When $0<c<3B$, the branches meet where $(1-\gamma+r)/\sqrt B=r/\sqrt{B-c/3}$. The positive solution is $r_*\coloneqq2Bx_--(1-\gamma)=2(B-c/3)x_+$. Thus the first quadratic attains the maximum defining $\mathcal P_{B,c}$ below $r_*$ and the second above it. The maximizer of $\Phi_x$ is $2Bx-(1-\gamma)<r_*$ on the first branch when $x<x_-$, and $2(B-c/3)x>r_*$ on the second when $x>x_+$. Evaluating $\Phi_x$ at these two fields, we find
\[
 \begin{aligned}
 \Phi_x(2Bx-(1-\gamma))&=B(x-x_*)^2, &&x_*<x<x_-,\\
 \Phi_x(2(B-c/3)x)&=Bx_*^2+\eta x+(B-c/3)x^2, &&x>x_+.
 \end{aligned}
\]

For $x_-\le x\le x_+$, the one-sided derivatives at the junction $r_*$ satisfy
\[
 \Phi_x'(r_*-)=x-\frac{1-\gamma+r_*}{2B}=x-x_-\ge0,\qquad
 \Phi_x'(r_*+)=x-\frac{r_*}{2(B-c/3)}=x-x_+\le0.
\]
Since $\mathcal P_{B,c}$ is the maximum of two convex functions, $\Phi_x$ is concave and these derivative inequalities imply that its maximum occurs at $r_*$. The same tilt $\theta=\eta+r_*$ is thus optimal for every $x\in[x_-,x_+]$. At this field $\mathcal P_{B,c}(r_*)=Bx_-^2$ and $\eta+r_*=2B(x_--x_*)$, so the exponent in \eqref{eq:edge-strong-tilt} is affine in $x$. Its value is
\[
 \Phi_x(r_*)=(\eta+r_*)x-Bx_-^2+Bx_*^2
 =B(x_--x_*)^2+2B(x_--x_*)(x-x_-).
\]

When $c=3B$, the admissible fields approach zero from below, where the first quadratic has limiting slope $x_-=(1-\gamma)/(2B)$. In the range $x_*<x<x_-$, the optimizer $r=2Bx-(1-\gamma)$ is negative. For $x\ge x_-$, $\Phi_x'(r)=x-(1-\gamma+r)/(2B)>0$ on $(-\eta,0)$. Apply \eqref{eq:edge-strong-tilt} with $r\in(-\eta,0)$ fixed as $n\to\infty$, then let $r\uparrow0$ to obtain $\sup_{-\eta<r<0}\Phi_x(r)=\eta x-Bx_-^2+Bx_*^2$.

\medskip\noindent\textbf{Part (iii).} At finite mean degree the limiting free energy at intercept $s$ is $2\log F_b(z)-e^{-s}z^2$, with $z=z_b(s)$, by Theorem~\ref{thm:log-partition}(iii). The root is differentiable in $s$ by the implicit function theorem since $F_b'/F_b$ is nonincreasing. Using $F_b'(z)/F_b(z)=e^{-s}z$, we find
\[
 \frac{d}{ds}\{2\log F_b(z)-e^{-s}z^2\}
 =2\{F_b'(z)/F_b(z)-e^{-s}z\}z'(s)+e^{-s}z^2=d_b(s).
\]
The limiting log moment generating function is therefore $\int_a^{a+\theta}d_b(s)\,ds$. As $s$ increases, $e^s=zF_b(z)/F_b'(z)$ implies $z_b(s)\uparrow\infty$. For $D$ with the normalized weights of $F_b(z)$, $\partial_z\mathbb ED=\operatorname{Var}(D)/z>0$ and $\mathbb P(D\le k)\to0$ as $z\to\infty$ by comparison with the term of degree $k+1$ for each fixed $k$. Thus $d_b(s)$ increases strictly to infinity. For $x>d_b(a)$ the derivative $x-d_b(a+\theta)$ of the objective in $I(x)$ changes from positive to negative at its unique zero, the maximizing tilt. In all three regimes \eqref{eq:edge-tail-tilt} now yields \eqref{eq:edge-upper-tail} for each stated $\varepsilon$. \end{proof}

\section{Proof of Theorem~\ref{thm:edge-fluctuations}}\label{sec:edge-proofs}

To approximate the standardized edge count $W\coloneqq(E-\mathbb E E)/\widehat\sigma$, where $\widehat\sigma^2\coloneqq\operatorname{Var}(E)$, we use one step of Glauber dynamics (see Reinert and Ross~\cite{ReinertRoss2019} and Liu, Liu and Lu~\cite{LiuLiuLu2026Fluctuations}). Starting from $Y$, we choose one of the $N$ possible edges uniformly and resample its indicator conditional on the others to obtain $Y'$. Given the chosen edge and the other indicators, the old and new values are independent draws from the same law. Hence $(Y,Y')$ is exchangeable.

For $e=\{i,j\}$ let $Y_{-e}$ be the other edge indicators and write $d_i^-\coloneqq d_i-Y_e$, $d_j^-\coloneqq d_j-Y_e$. Adding $e$ creates $d_i^-+d_j^-$ two-stars and $c_e\coloneqq\sum_{\ell\in[n]\setminus\{i,j\}}Y_{i\ell}Y_{j\ell}$ triangles. Thus the conditional probability of setting $Y_e=1$ is
\[
 q_e\coloneqq\Psi\{a-\eta\log n-b_n(d_i^-+d_j^-)+t_nc_e\},
 \qquad \Psi(x)\coloneqq\frac{e^x}{1+e^x}.
\]
To account for the endpoint degrees in the update probability, assign edge $e$ a weight $\omega_e$ depending only on $Y_{-e}$ and put
\[
 D_\omega\coloneqq\sum_{e\in\mathcal I}\omega_e(Y_e-q_e),\qquad
 A_\omega\coloneqq\sum_{e\in\mathcal I}\omega_e(1-Y_e)q_e .
\]
Given the graph, $D_\omega/N$ is the expected net weighted decrease in the edge count after one update and $A_\omega/N$ the expected weighted increment from insertions. For any function $\varphi$ of the edge count, conditioning on $Y_{-e}$ yields
\begin{equation}\label{eq:edge-forward-identity}
 \mathbb E[D_\omega\varphi(E)]
 =\mathbb E[A_\omega\{\varphi(E+1)-\varphi(E)\}].
\end{equation}
Indeed, conditional on $Y_{-e}$, edge $e$ contributes $\omega_eq_e(1-q_e)\{\varphi(E-Y_e+1)-\varphi(E-Y_e)\}$ to each side. In particular, $\mathbb E D_\omega=0$ on taking $\varphi\equiv1$. Equation~\eqref{eq:edge-forward-identity} is the weighted single-edge exchangeable-pair identity (see Chen and R\"ollin~\cite{ChenRollin2010} for the general Stein coupling framework).

To express the normal approximation error in terms of the edge update, we use the following normal Stein equation (see Chen, Goldstein and Shao~\cite[Chapter~2]{ChenGoldsteinShao2011}).
\begin{equation}\label{eq:edge-stein-equation}
 f_h'(w)-wf_h(w)=h(w)-\mathbb Eh(Z),\qquad Z\sim N(0,1).
\end{equation}
Let $f_h$ be the bounded solution. We take $1$-Lipschitz $h$ for the Wasserstein distance and indicators $h(w)=\mathbf1_{\{w\le z\}}$ for the Kolmogorov distance. For indicators we use \eqref{eq:edge-stein-equation} to specify $f_h'(z)$ at the jump. Inserting one edge increases $W$ by $1/\widehat\sigma$, so
\[
 \widehat\sigma\{f_h(W+1/\widehat\sigma)-f_h(W)\}
 =\int_0^1 f_h'(W+s/\widehat\sigma)\,ds.
\]
In the Stein equation, split the centred edge count into $D_\omega$ and its remainder. Applying \eqref{eq:edge-forward-identity} to $\mathbb E[D_\omega f_h(W)]$ with the forward difference above, we obtain
\begin{samepage}
\begin{equation}\label{eq:edge-stein-reduction}
 \mathbb E h(W)-\mathbb E h(Z)=I_1(h)+I_2(h)+I_3(h),
\end{equation}
where
\[
 \begin{gathered}
 I_1(h)\coloneqq\int_0^1\mathbb E[f_h'(W)-f_h'(W+s/\widehat\sigma)]\,ds,
 \quad I_2(h)\coloneqq\int_0^1\mathbb E[(1-A_\omega/\widehat\sigma^2)f_h'(W+s/\widehat\sigma)]\,ds,\\
 I_3(h)\coloneqq-\widehat\sigma^{-1}\mathbb E[(E-\mathbb E E-D_\omega)f_h(W)] .
\end{gathered}
\]
\end{samepage}
Only the estimate of $I_1$ depends on the choice of distance. In both classes of test functions, $\|f_h\|_\infty+\|f_h'\|_\infty\le K$, which bounds $I_2$ and $I_3$ in terms of $\mathbb E|A_\omega-\widehat\sigma^2|$ and $\mathbb E|E-\mathbb E E-D_\omega|$, respectively. For a Lipschitz test, $\operatorname{Lip}(f_h')\le2$, so $|I_1|\le\int_0^1 2s/\widehat\sigma\,ds=1/\widehat\sigma$ (see Chen, Goldstein and Shao~\cite[Chapter~2]{ChenGoldsteinShao2011} for these bounds on the Stein solution). An indicator test also requires a bound on the probability that a single step crosses its jump. Since the forward difference of $\mathbf1_{\{E>j\}}$ is $\mathbf1_{\{E=j\}}$, we can apply \eqref{eq:edge-forward-identity} to this indicator to obtain, for each integer $j$,
\[
 \widehat\sigma^2\mathbb P(E=j)
 \le \mathbb E|A_\omega-\widehat\sigma^2|+\mathbb E|D_\omega|
 \le \mathbb E|A_\omega-\widehat\sigma^2|+\widehat\sigma+\mathbb E|E-\mathbb E E-D_\omega|.
\]
In \eqref{eq:edge-stein-equation}, the term $wf_h(w)$ changes by at most $Ks(1+|W|)/\widehat\sigma$ between $W$ and $W+s/\widehat\sigma$. The indicator can change only for $z-1/\widehat\sigma<W\le z$, an interval containing at most one possible value of $W$. Substituting this point probability bound and $\mathbb E|W|\le1$ into the estimates for \eqref{eq:edge-stein-reduction}, we conclude that for $\widehat\sigma\ge1$ and either distance,

\begin{equation}\label{eq:edge-pair-bound}
 d_\ast(W,Z)\le K\left\{\frac{1+\mathbb E|E-\mathbb E E-D_\omega|}{\widehat\sigma}
                 +\frac{\mathbb E|A_\omega-\widehat\sigma^2|}{\widehat\sigma^2}\right\}.
\end{equation}
We therefore choose the weights to control the $L^1$ errors in approximating the centred edge count by $D_\omega$ and its variance by $A_\omega$. The supplement proves the auxiliary lemmas for both choices of weights.

\subsection{Proof of part~(i) of Theorem~\ref{thm:edge-fluctuations}}\label{sec:finite-degree}\label{sec:finite-edge-proof}

At finite mean degree we first bound the effect of the reward on a single-edge update. With $Y_{-e}$ fixed, adding $e$ creates a triangle only if its endpoints share a neighbour. The reward thus increases the probability of setting $Y_e=1$ by at most $q_e\mathbf1_{\{c_e>0\}}$. Conditioning on $Y_{-e}$ and summing over $e$, we bound the expected total increase by
\[
 \mathbb E\sum_{e\in\mathcal I}q_e\mathbf1_{\{c_e>0\}}
 =\mathbb E\sum_{e\in\mathcal I}Y_e\mathbf1_{\{c_e>0\}}
 \le 3\mathbb ET .
\]
Every edge in the middle sum belongs to a triangle. Part~(i) of the following lemma bounds $\mathbb ET$ and approximates the law of a vertex degree. The insertion estimate in part~(ii) yields the Poisson approximation in Section~\ref{sec:poisson-stein}, following Barbour~\cite[Sections~1--2, equations~(2.8)--(2.9)]{Barbour1982}.

\begin{lemma}\label{lem:triangle-stein} Under (F), the following estimates hold uniformly over the admissible coefficients.
\begin{enumerate}
\item[(i)] For any vertex $i$, $d_{\rm TV}(\operatorname{Law}(d_i),\pi_{b_n})\le K/n$. Moreover, for any fixed prescribed graph $H$ and positive integer $r$, $\mathbb P(H\subseteq G)\le K_Hn^{-e_H}$ and $\mathbb ET^r\le K_r$, where containment requires the edges of $H$ to be present and allows other edges. The parameter $\lambda_n$ stays in a compact subinterval of $(0,\infty)$.
\item[(ii)] Let $H$ be a prescribed union of $j$ vertex-disjoint triangles, where $j\geq1$ is fixed and $n\geq3j$. For a bounded function $f:\mathbb Z_{\geq0}\to\mathbb R$, write $\Delta f(k)\coloneqq f(k+1)-f(k)$. Then
\begin{equation}\label{eq:finite-tested-insertion}
 \left|\mathbb E[\mathbf1_{\{H\subseteq G\}}f(T)]
       -\left(\frac{6\lambda_n}{n^3}\right)^j\mathbb Ef(T+j)\right|
 \leq\frac{K_j}{n^{3j+1}}
            (\|f\|_\infty+\|\Delta f\|_\infty),
\end{equation}
where $K_j$ depends only on $a,B_0,C_0,j$. The constants in (i) may likewise depend on the prescribed graph or moment order.
\end{enumerate}
\end{lemma}

Even at zero reward, the odds of inserting an absent edge $ij$ are $(e^a/n)e^{-b_n(d_i+d_j)}$ and depend on both endpoint degrees. The next lemma uses the degree recursion for $\pi_{b_n}$ to choose an endpoint weight $g$ that controls both $D_\omega$ and $A_\omega$ in \eqref{eq:edge-pair-bound}.

\begin{lemma}\label{lem:finite-edge-correction} Under (F) there is a bounded function $g$ on the nonnegative integers such that the weights $\omega_{\{i,j\}}\coloneqq\{g(d_i^-)+g(d_j^-)\}/2$ satisfy
\[
 \mathbb E\!\left[\left|D_\omega-\left(E-\tfrac12 nd_{b_n}\right)\right|
              \left(1+\frac{|E-\mathbb E E|}{\sqrt n}\right)\right]\le K,\qquad
 \mathbb E|A_\omega-n\sigma_{b_n}^2|\le K\sqrt n ,
\]
\noindent where $K$ also bounds $\|g\|_\infty$ and depends only on $B_0,C_0$ and the compact interval containing $a$. \end{lemma}

We now use the two estimates in Lemma~\ref{lem:finite-edge-correction} to determine the edge-count variance and then bound the normal approximation error in Theorem~\ref{thm:edge-fluctuations}(i).

\begin{proof}[Proof of part~(i) of Theorem~\ref{thm:edge-fluctuations}.] Since $\mathbb ED_\omega=0$, Lemma~\ref{lem:finite-edge-correction} implies $|\mathbb EE-nd_{b_n}/2|\le K$. Testing \eqref{eq:edge-forward-identity} with $E-\mathbb EE$, we have $\mathbb EA_\omega=\mathbb E[D_\omega(E-\mathbb EE)]$. By the weighted error bound in the lemma,
\[
 \big|\widehat\sigma^2-\mathbb E A_\omega\big|
 =\left|\mathbb E\!\left[\left(E-\tfrac12 nd_{b_n}-D_\omega\right)(E-\mathbb E E)\right]\right|
 \le K\sqrt n .
\]
Together with the bound $\mathbb E|A_\omega-n\sigma_{b_n}^2|\le K\sqrt n$ from the lemma, this proves \eqref{eq:finite-edge-moments}. The coefficient in \eqref{eq:finite-edge-variance-coefficient} is positive and continuous on the compact parameter range, so $\widehat\sigma^2\asymp n$ and
\[
 \mathbb E\left(\frac{2E}{n}-d_{b_n}\right)^2
 =\frac{4\widehat\sigma^2}{n^2}
  +\left(\frac{2\mathbb E E}{n}-d_{b_n}\right)^2=O(n^{-1}).
\]

Combining the mean and variance estimates with Lemma~\ref{lem:finite-edge-correction}, we have $\mathbb E|E-\mathbb EE-D_\omega|\le 2K$ and $\mathbb E|A_\omega-\widehat\sigma^2|\le K\sqrt n$. Thus \eqref{eq:edge-pair-bound} bounds both distances in \eqref{eq:finite-edge-normal} by $K(\widehat\sigma^{-1}+\sqrt n\,\widehat\sigma^{-2})=O(n^{-1/2})$. \end{proof}

\subsection{Proof of part~(ii) of Theorem~\ref{thm:edge-fluctuations}}\label{sec:weak-fluctuations-new}\label{sec:balance-fluctuations}\label{sec:growing-edge-proof}

When the mean degree diverges, the drift of the edge count is approximately linear in the centred count. Its coefficient determines both the leading variance and a constant weight for \eqref{eq:edge-pair-bound}. The argument for (W) also applies to arbitrary nonnegative sequences satisfying $t_n\le2b_n+M/n$ and $b_n(1+nq_n)\to0$. To compute the drift, write $c_{ij}$ for $c_e$ when $e=\{i,j\}$ and let $Y^{(e,h)}$ denote the graph with $Y_e$ set to $h$. The corresponding difference is $\Delta_e f\coloneqq f(Y^{(e,1)})-f(Y^{(e,0)})$. When each edge is updated at rate one, the Glauber generator and its \emph{Dirichlet form} are
\[
  \mathcal Lf\coloneqq\sum_{e\in\mathcal I}\{\mathbb E(f\mid Y_{-e})-f\},
  \qquad
  \mathcal D(f)\coloneqq\sum_{e\in\mathcal I}\mathbb E[q_e(1-q_e)(\Delta_e f)^2].
\]

To identify the linear part of the drift, we expand the conditional edge probabilities about the common mean log odds $\ell$. Write $q\coloneqq q_n$, $\widetilde p\coloneqq\widetilde p_n$ and $d\coloneqq(n-1)\widetilde p$, so that $\mathbb EE=nd/2$. For distinct edges, $e\sim f$ means that they share a vertex. Here $q_*$ and $a_*$ denote the value and derivative of $\Psi$ at $\ell$. By symmetry,
\begin{equation}\label{eq:bf-logit-centre}
 \ell\coloneqq a-\eta\log n-2b_n(n-2){\widetilde p}+t_n\mathbb Ec_{12},\qquad
 q_*\coloneqq \Psi(\ell),\qquad a_*\coloneqq q_*(1-q_*).
\end{equation}
The edge drift is $\mathcal LE=A-E$, where $A\coloneqq\sum_{e\in\mathcal I}q_e$. Write $X^{\mathrm c}\coloneqq X-\mathbb EX$. The linear term in the expansion of $q_e$ at the mean logit $\ell$ is $a_*\{-b_n(d_i^-+d_j^-)^{\mathrm c}+t_n c_e^{\mathrm c}\}$ for $e=\{i,j\}$. When we sum over $e$, each edge occurs in the degree term $2(n-2)$ times, and each two-star occurs once in the common-neighbour term. Hence the sum of these linear terms is $a_*\{-2b_n(n-2)E^{\mathrm c}+t_nS^{\mathrm c}\}$. To extract the coefficient of $E^{\mathrm c}$, we expand the degrees about their common mean $d$ and obtain
\[
 S^{\mathrm c}=\tfrac12\sum_{i=1}^n(d_i^2)^{\mathrm c}-E^{\mathrm c}
 =(2d-1)E^{\mathrm c}+\tfrac12\sum_{i=1}^n\{(d_i-d)^2-\mathbb E(d_i-d)^2\}.
\]
Thus the linear edge-count term in $A^{\mathrm c}$ has coefficient $-k$, where
\begin{equation}\label{eq:bf-drift-decomposition}
 k\coloneqq a_*\{2b_n(n-2)-t_n(2d-1)\},\qquad H_n\coloneqq A^{\mathrm c}+kE^{\mathrm c}.
\end{equation}
The remainder $H_n$ collects the quadratic degree fluctuations and the centred Taylor remainders. Since $\mathbb EA=\mathbb EE$, the edge drift takes the form $\mathcal LE^{\mathrm c}=A^{\mathrm c}-E^{\mathrm c}=-(1+k)E^{\mathrm c}+H_n$.

To identify the variance of $E$, we pair the drift with the centred edge count. For any graph function $g$, we have $\mathbb E[(Y_e-q_e)g\mid Y_{-e}]=q_e(1-q_e)\Delta_e g$. Multiplying by $\Delta_e F$ for a graph function $F$ and summing over $e$ yields
\begin{equation}\label{eq:heatbath-dirichlet}
 \mathbb E[(-\mathcal L F)g]
 =\sum_{e\in\mathcal I}\mathbb E[q_e(1-q_e)\Delta_e F\,\Delta_e g].
\end{equation}
Setting $F=g=E^{\mathrm c}$ and using \eqref{eq:bf-drift-decomposition}, we obtain
\begin{equation}\label{eq:bf-variance-identity}
 \mathcal D(E)=(1+k)\widehat\sigma^2-\operatorname{Cov}(E,H_n).
\end{equation}
Estimating the covariance with $H_n$ requires control of the conditional edge probabilities $q_e$ and their single-edge differences.

Since $q_e$ depends on the endpoint degrees and their common neighbours, let $\mathcal A_n$ consist of graphs with maximum degree at most $\lceil K_0nq\rceil$ and at most $\lceil A_0nq/\log n\rceil$ common neighbours per pair of distinct vertices, for constants $K_0,A_0>0$. The following lemma controls $q_e$ and its single-edge differences even after a fixed number of edge changes from $\mathcal A_n$. We use its variance inequality for the drift remainder $H_n$ and, in Step~2, for the insertion rate $A_\omega$ in \eqref{eq:edge-pair-bound}.

\begin{lemma}\label{lem:bf-local-moments} Under (W) or (B),
\begin{equation}\label{eq:bf-edge-comparability}
 {\widetilde p}\asymp q,\qquad d\asymp nq\longrightarrow\infty,\qquad
 (b_n+t_n)d=O(1).
\end{equation}
In (W), $\widetilde p=q\{1+O(\delta_n)\}$ and $(b_n+t_n)d\to0$. For every fixed edge pattern $F$,
\begin{equation}\label{eq:bf-actual-pattern}
 \mathbb P(F\subseteq G)={\widetilde p}^{|F|}\{1+O_F(b_n+t_n)\}.
\end{equation}
Fix an integer $j\ge0$. Every graph obtained from a graph in $\mathcal A_n$ by at most $j$ edge additions or deletions satisfies
\[
  q_e\le K_jq,\qquad |\Delta_f q_e|\le K_j q(b_n+t_n)\mathbf1_{\{e\sim f\}} .
\]
In (W) with $t_n\le2b_n+M/n$, these bounds hold for every graph. Otherwise, $\mathbb P(\mathcal A_n^c)\le Ke^{-cnq}$ for suitable $K_0,A_0$. Moreover, for each fixed $L\ge0$ and every graph function $g$ with $\max g-\min g\le n^L$,
\begin{equation}\label{eq:growing-variance-input}
  \operatorname{Var}(g)\le K\mathcal D(g)+K n^{2L+3}e^{-cnq}.
\end{equation}
We may omit the additive error in \eqref{eq:growing-variance-input} in (W) when $t_n\le2b_n+M/n$. All estimates hold for all sufficiently large $n$, uniformly over admissible $t_n$. The constants may depend on the fixed parameters and, where indicated, on $j$ or $F$. \end{lemma}

In the next lemma, we expand about the mean log odds $\ell$ to bound $\widetilde p-q_*$ for the mean degree estimate in (B) and $\operatorname{Var}(H_n)$ for the covariance term in \eqref{eq:bf-variance-identity}.

\begin{lemma}\label{lem:edge-drift-remainder} Under (W) or (B), the mean edge probability satisfies
\begin{equation}\label{eq:bt-pinned-p}
 |\widetilde p-q_*|\le Kq(b_n+t_n)^2d .
\end{equation}
For the centred remainder in \eqref{eq:bf-drift-decomposition}, we have
\begin{equation}\label{eq:bf-drift-error}
 \frac{\operatorname{Var}(H_n)}{Nq}
 \le \frac Kd\left\{\big((b_n+t_n)d\big)^4+(t_nd)^2q^2\right\},
\end{equation}
\noindent where $K$ may depend on the fixed parameters. Both bounds hold uniformly over the admissible rewards. \end{lemma}

To prove Theorem~\ref{thm:edge-fluctuations}(ii), we first use Lemmas~\ref{lem:bf-local-moments} and~\ref{lem:edge-drift-remainder} to estimate the mean and variance of $E$. This variance estimate then determines the normalization in the Stein bound.

\begin{proof}[Proof of part~(ii) of Theorem~\ref{thm:edge-fluctuations}.] \textbf{Step 1.} The mean degree estimate in (W) follows directly from Lemma~\ref{lem:bf-local-moments}. In (B), $d\asymp nq$ and $(b_n+t_n)d=O(1)$, hence $t_n\mathbb Ec_{12}=O(t_n nq^2)=O(q)$ by \eqref{eq:bf-actual-pattern}. Moreover, \eqref{eq:bt-pinned-p} implies $|\widetilde p-q_*|/q=O(d^{-1})$, and the two log odds differ by $O(d^{-1})$. With $b_n=Bn^{\eta-1}$, \eqref{eq:bf-logit-centre} becomes
\[
 \begin{aligned}
 \log(n^{\eta-1}d)+2Bn^{\eta-1}d
 &=\log[\widetilde p/(1-\widetilde p)]+\eta\log n+2b_n(n-2)\widetilde p+O(q)\\
 &=\ell+\eta\log n+2b_n(n-2)\widetilde p+O(q+d^{-1})
 =a+O(q+d^{-1}).
 \end{aligned}
\]
As $\log\rho+2B\rho=a$ and $(\log x+2Bx)'\ge2B>0$, the mean value theorem yields $|n^{\eta-1}d-\rho|\le K(q+d^{-1})$. Together with $d\asymp nq$ from \eqref{eq:bf-edge-comparability}, this proves \eqref{eq:degree-equilibria}.

To evaluate the coefficient $1+k$ in \eqref{eq:bf-variance-identity}, use $d=(n-1)\widetilde p$, $|a_*-\widetilde p|\le|q_*-\widetilde p|+q_*^2$ and \eqref{eq:bt-pinned-p} to obtain
\begin{align}
 |k-2b_nd|
 &\le 2b_n(n-2)|a_*-\widetilde p|+2b_n\widetilde p+t_n a_*|2d-1|\notag\\
 &\le K\{(b_n+t_n)dq+(b_nd)(b_n+t_n)^2d\}.
 \label{eq:bf-feedback-coefficient}
\end{align}
Thus $k\to0$ in (W) and $k\to2B\rho<1$ in (B), so $-1/2\le k\le3/2$ for large $n$.

By Lemma~\ref{lem:bf-local-moments}, $q_e\le Kq$ outside a set of probability $O(e^{-cnq})$. Using $\mathbb E q_e=\widetilde p\asymp q$, we bound the Dirichlet form directly, then apply \eqref{eq:growing-variance-input} and the Cauchy--Schwarz inequality to estimate the variance and covariance, respectively.
\[
\begin{aligned}
 0\le N\widetilde p-\mathcal D(E)&=N\mathbb E q_e^2\le KN(q\widetilde p+e^{-cnq})=O(Nq^2),\\
 \widehat\sigma^2&\le K\mathcal D(E)+O(n^Ke^{-cnq})=O(Nq),\\
 |\operatorname{Cov}(E,H_n)|&\le\widehat\sigma\sqrt{\operatorname{Var}(H_n)}
 \le KNq\,\frac{\{(b_n+t_n)d\}^2+(t_nd)q}{\sqrt d},
\end{aligned}
\]
where the last bound uses \eqref{eq:bf-drift-error}. The variance identity \eqref{eq:bf-variance-identity} now takes the form
\begin{equation}\label{eq:bt-edge-variance-input}
 \widehat\sigma^2=\frac{N{\widetilde p}}{1+k}
 \left[1+O\left\{q+
       \frac{((b_n+t_n)d)^2+(t_nd)q}{\sqrt d}\right\}\right].
\end{equation}
In view of \eqref{eq:bf-edge-comparability} and \eqref{eq:bt-edge-variance-input}, $\widehat\sigma^2\asymp N\widetilde p=nd/2$. Replacing $k$ by $2b_nd$ incurs relative error $O(q+\alpha_n)$ in (W) and $O(q+d^{-1})$ in (B) by \eqref{eq:bf-feedback-coefficient}. After division by $n$, this is \eqref{eq:unified-edge-variance}. Moreover, $\mathbb E(2E/(nd)-1)^2=4\widehat\sigma^2/(nd)^2=O((nd)^{-1})$.

\medskip\noindent\textbf{Step 2.} With $\widehat\sigma^2\asymp nd$ from Step~1, consider first $t_n=0$. The vertex polynomial of the degree weights $e^{-b_n\binom j2}$ has only negative real zeros~\cite[Lemma~25]{BencsCsikvariRegts}, as does the edge-count polynomial by Wagner's theorem~\cite{WagnerSubgraphs}. Its linear factors, normalized at one, are Bernoulli generating functions, so $E$ has the law of an independent Bernoulli sum. Each summand's third absolute centred moment is at most its variance, and the independent-sum bounds~\cite[Theorems~3.1 and~3.6]{ChenGoldsteinShao2011} yield $d_\ast(W,Z)\le K/\widehat\sigma=O((nd)^{-1/2})$. For $t_n>0$ the weight depends on more than the degrees. In \eqref{eq:edge-pair-bound} we take $\omega_e=(1+k)^{-1}$ to cancel the linear drift. By \eqref{eq:bf-drift-decomposition} and \eqref{eq:bf-variance-identity},
\begin{equation}\label{eq:edge-flip-probability}
 E^{\mathrm c}-D_\omega=\frac{H_n}{1+k},\quad
 A_\omega=\frac1{1+k}\sum_{e\in\mathcal I}(1-Y_e)q_e,\quad
 \mathbb EA_\omega=\frac{\mathcal D(E)}{1+k}
 =\widehat\sigma^2-\frac{\operatorname{Cov}(E,H_n)}{1+k}.
\end{equation}
Here $\mathbb E[(1-Y_e)q_e]=\mathbb E[(1-q_e)q_e]$ by conditioning on $Y_{-e}$. Flipping $f$ changes only the terms of $A_\omega$ indexed by $f$ and its neighbours. Lemma~\ref{lem:bf-local-moments} therefore yields, globally or on $\mathcal A_n$,
\[
 (1+k)|\Delta_f A_\omega|\le 1+\sum_{e\in\mathcal I:\,e\sim f}|\Delta_f q_e|
 \le 1+Knq(b_n+t_n)=O(1).
\]
In the local case $0\le A_\omega\le2N$, so $\mathcal A_n^c$ contributes at most $4N^3\mathbb P(\mathcal A_n^c)$ to the Dirichlet sum. By \eqref{eq:growing-variance-input} and the Cauchy--Schwarz inequality in \eqref{eq:edge-flip-probability},
\[
\begin{aligned}
 \operatorname{Var}(A_\omega)&\le K\sum_{f\in\mathcal I}\mathbb E q_f+O(n^Ke^{-cnq})=O(Nq),\\
 \mathbb E|A_\omega-\widehat\sigma^2|
 &\le \sqrt{\operatorname{Var}(A_\omega)}+\frac{\widehat\sigma\|H_n\|_2}{1+k}
 \le K\widehat\sigma(1+\|H_n\|_2),
\end{aligned}
\]
where the exponential term vanishes in the global case and $\|X\|_2\coloneqq(\mathbb E|X|^2)^{1/2}$. Combining this estimate with \eqref{eq:bf-drift-error} in the Stein bound \eqref{eq:edge-pair-bound}, we obtain
\[
 d_\ast(W,Z)\le K\,\frac{1+\|H_n\|_2}{\widehat\sigma}
 \le K\left\{\frac1{\sqrt{nd}}+\frac{\{(b_n+t_n)d\}^2+(t_nd)q}{\sqrt d}\right\},
\]
which proves \eqref{eq:growing-edge-normal}. \end{proof}

\section{Proofs for subgraph and triangle counts}\label{sec:subgraph-triangle-proofs}

Under the overlap condition in Theorem~\ref{thm:subgraph-fluctuations}, the edge count controls embedding fluctuations. Triangle insertion yields a Poisson approximation at finite mean degree. When the mean degree diverges, the edge and triangle drifts together determine the triangle variance. Section~\ref{sec:triangle-penalty-comparison-proof} compares two choices of the two-star penalty at the same edge parameter and triangle reward.

\subsection{Proof of Theorem~\ref{thm:subgraph-fluctuations}}\label{sec:subgraph-proofs}

We estimate the variance left after subtracting $c_{H,n}E$ from the embedding count. In dense ERGMs, Sambale and Sinulis~\cite[Section~3.1]{SambaleSinulis2020} compared triangle and edge fluctuations under a discrete logarithmic Sobolev inequality, and Liu, Liu and Lu~\cite{LiuLiuLu2026Fluctuations} obtained a quantitative comparison for general fixed subgraphs. Inserting one edge in the matched independent graph completes $c_{H,n}$ embeddings on average. We use \eqref{eq:bf-actual-pattern} to compare the first two moments of this increment under the Gibbs and independent laws.

\begin{proof}[Proof of Theorem~\ref{thm:subgraph-fluctuations}.] Let $F_H\coloneqq|\Hom(H,G_Y)|-\mathbb E|\Hom(H,G_Y)|-c_{H,n}(E-\mathbb EE)$ and let $U_f\coloneqq\Delta_f|\Hom(H,G_Y)|$ count the embeddings completed by inserting $f$. Since $\Delta_f F_H=U_f-c_{H,n}$ depends only on $Y_{-f}$, we can condition on $Y_{-f}$ in the variance bound \eqref{eq:growing-variance-input} to obtain
\[
\begin{aligned}
 \operatorname{Var}(F_H)
 &\leq K\sum_{f\in\mathcal I}\mathbb E[q_f(1-q_f)(U_f-c_{H,n})^2]+O_H(n^{K_H}e^{-cnq_n})\\
 &\leq K\sum_{f\in\mathcal I}\mathbb E[Y_f(U_f-c_{H,n})^2]+O_H(n^{K_H}e^{-cnq_n}).
\end{aligned}
\]

Put $p\coloneqq\widetilde p_n$. Under $Q_n=G(n,p)$, each of the $e_H(n)_{v_H}/N$ candidate embeddings needs $e_H-1$ further edges, so $\mathbb E_{Q_n}U_f=c_{H,n}$. Two rooted embeddings are independent unless they share a further edge. Apply the rooted variance estimate of \v{S}ileikis and Warnke~\cite[Section~2]{SileikisWarnke2022} to each of the $2e_H$ oriented root choices and combine the estimates by the $L^2$ triangle inequality to obtain
\[
 \operatorname{Var}_{Q_n}(U_f)\le K_H c_{H,n}^2
 \sum_{J\subseteq H,\,e_J\ge2}(n^{v_J-2}p^{e_J-1})^{-1}.
\]
With the root edge fixed, an overlap $J$ costs $v_J-2$ vertex choices and saves $e_J-1$ required edges, explaining the factor $n^{-(v_J-2)}p^{-(e_J-1)}$. To transfer the estimate, expand $Y_fU_f^j$ into fixed edge patterns. By \eqref{eq:bf-actual-pattern} and independence of $U_f$ and $Y_f$ under $Q_n$,
\[
 \mathbb E[Y_fU_f^j]=\{1+O_H(b_n+t_n)\}p\,\mathbb E_{Q_n}U_f^j,
 \qquad j=1,2.
\]
Since $\mathbb E Y_f=p$, we can expand the square and apply these moment bounds to obtain
\begin{equation}\label{eq:subgraph-root-square}
\mathbb E[Y_f(U_f-c_{H,n})^2]
 \le p\operatorname{Var}_{Q_n}(U_f)+K_H(b_n+t_n)p\{\mathbb E_{Q_n}U_f^2+c_{H,n}^2\}
 \le K_Hp c_{H,n}^2\Delta_{H,n},
\end{equation}
where $\mathbb E_{Q_n}U_f^2=O_H(c_{H,n}^2)$ under \eqref{eq:subgraph-overlap-condition}. Summing over $f$ and using $\widehat\sigma^2=\operatorname{Var}(E)\asymp Np$ from \eqref{eq:unified-edge-variance} yields $\|F_H\|_2\le K_H c_{H,n}\widehat\sigma\sqrt{\Delta_{H,n}}$. The exponential error is negligible since $p\asymp n^{-\eta}$, $nq_n\asymp n^{1-\eta}$ and $\Delta_{H,n}\ge(np)^{-1}$ because $H$ contains a two-edge path.

By the reverse triangle inequality, the standard deviations differ by at most $\|F_H\|_2=o(c_{H,n}\widehat\sigma)$. This proves the variance estimate in \eqref{eq:subgraph-edge-remainder}, so the embedding count can be standardized for large $n$. Using $\|\widehat W_H\|_2=1$, we obtain
\[
 c_{H,n}\widehat\sigma\|\widehat W_H-\widehat W\|_2
 \le \left|c_{H,n}\widehat\sigma-\sqrt{\operatorname{Var}(|\Hom(H,G_Y)|)}\right|+\|F_H\|_2
 \le 2\|F_H\|_2 .
\]

This coupling adds at most $\mathbb E|\widehat W_H-\widehat W|$ to the Wasserstein error. For the Kolmogorov distance, shift the threshold $z$ by $\pm u$ and use the normal density bound and Chebyshev's~inequality to get
\[
 d_{\mathrm{Kol}}(\widehat W_H,Z)
 \le d_{\mathrm{Kol}}(\widehat W,Z)+\frac{u}{\sqrt{2\pi}}
                 +\mathbb P(|\widehat W_H-\widehat W|>u)
 \le d_{\mathrm{Kol}}(\widehat W,Z)+\frac{u}{\sqrt{2\pi}}+\frac{K_H\Delta_{H,n}}{u^2}.
\]
Taking $u=\Delta_{H,n}^{1/3}$ proves \eqref{eq:subgraph-normal-transfer}. For any fixed collection of subgraphs satisfying \eqref{eq:subgraph-overlap-condition}, the standardized counts therefore converge jointly to $(Z,\ldots,Z)$, since each approaches the same $\widehat W$ in $L^2$ and $\widehat W\Rightarrow Z\sim N(0,1)$.

To complete the proof of Remark~\ref{rem:subgraph-examples}, we estimate the embedding variance under $Q_n$. By the Efron--Stein inequality and the rooted estimate used in \eqref{eq:subgraph-root-square}, $\operatorname{Var}_{Q_n}(F_H)\le Np(1-p)\operatorname{Var}_{Q_n}(U_f)=o(c_{H,n}^2Np(1-p))$. Comparing standard deviations as above, we find $\operatorname{Var}_{Q_n}(|\Hom(H,G_Y)|)\sim c_{H,n}^2Np(1-p)$. It then follows from \eqref{eq:subgraph-edge-remainder} and \eqref{eq:unified-edge-variance} that
\[
 \frac{\operatorname{Var}(|\Hom(H,G_Y)|)}{\operatorname{Var}_{Q_n}(|\Hom(H,G_Y)|)}
 =(1+o(1))\,\frac{\operatorname{Var}(E)}{N\widetilde p_n(1-\widetilde p_n)}
 =\frac{1+o(1)}{1+2b_n\bar d_n},
\]
as asserted in \eqref{eq:subgraph-matched-variance}. \end{proof}

\subsection{Proof of part~(i) of Theorem~\ref{thm:triangle-fluctuations}}\label{sec:poisson-stein}

Lemma~\ref{lem:triangle-stein}(ii) compares the triangle count after insertion with $T+1$, the shift in the Poisson Stein equation. A constant test function also controls the triangle and triangle-pair probabilities for the first two factorial moments.

\begin{proof}[Proof of part~(i) of Theorem~\ref{thm:triangle-fluctuations}.] Let $P\sim\operatorname{Poisson}(\lambda_n)$. For $A\subseteq\mathbb Z_{\ge0}$, let $f_A$ be the solution of the Poisson Stein equation (see Chen~\cite{Chen1975})
\[
 \lambda_n f_A(k+1)-k f_A(k)
 =\mathbf1_{\{k\in A\}}-\mathbb P(P\in A),\qquad f_A(0)=0.
\]
Lemma~\ref{lem:triangle-stein}(i) bounds $\lambda_n$ above and away from zero, so $\|f_A\|_\infty+\|\Delta f_A\|_\infty\le K$ uniformly in $A$ (see Ross~\cite[Lemmas~4.2 and~4.4]{Ross2011}). By vertex symmetry and \eqref{eq:finite-tested-insertion} with $j=1$,
\begin{equation}\label{eq:triangle-stein-error}
\begin{aligned}
 &\bigl|\mathbb P(T\in A)-\mathbb P(P\in A)\bigr|
 =\bigl|\lambda_n\mathbb E f_A(T+1)-\mathbb E[Tf_A(T)]\bigr|\\
 &\quad{}=\left|\lambda_n\mathbb E f_A(T+1)-\binom n3\mathbb E[Y_{12}Y_{13}Y_{23}f_A(T)]\right|
 \le K\left|1-\frac{6\binom n3}{n^3}\right|+K\binom n3 n^{-4}\le K/n.
\end{aligned}
\end{equation}
Taking the supremum of the left-hand side of \eqref{eq:triangle-stein-error} over $A$ proves the total variation bound \eqref{eq:finite-poisson}.

For the first two factorial moments, take $f=1$ in the insertion estimate for a single triangle and, when $n\ge6$, for each of the $(n)_6/36$ ordered pairs of vertex-disjoint triangles. Pairs meeting at one vertex have six edges on five vertices, and pairs sharing an edge have five on four. After accounting for these overlaps by Lemma~\ref{lem:triangle-stein}(i), we obtain
\begin{align}
 \mathbb ET
 &=\binom n3\left\{\frac{6\lambda_n}{n^3}+O(n^{-4})\right\}
   =\lambda_n+O(n^{-1}),\label{eq:finite-triangle-mean-input}\\*
 \mathbb E[T(T-1)]
 &=\frac{(n)_6}{36}\left\{\left(\frac{6\lambda_n}{n^3}\right)^2+O(n^{-7})\right\}
   +O(n^5n^{-6}+n^4n^{-5})=\lambda_n^2+O(n^{-1}).\label{eq:finite-factorial}
\end{align}
The bounds on $\mathbb ET^2$ and $\lambda_n$ in Lemma~\ref{lem:triangle-stein}(i) extend \eqref{eq:finite-factorial} to $3\le n<6$ by enlarging the constant. Since $\lambda_n=O(1)$,
\[
 \operatorname{Var}(T)
 =\mathbb E[T(T-1)]+\mathbb ET-(\mathbb ET)^2=\lambda_n+O(n^{-1}),
\]
as asserted in \eqref{eq:finite-mean-var}. \end{proof}

\begin{remark}\label{rem:finite-reward-correction} At finite mean degree we can identify the $O(1)$ reward correction to $\log Z_n$ in Section~\ref{sec:partition-proof} by integrating the triangle mean. The estimate in \eqref{eq:finite-triangle-mean-input} is uniform in the reward, so
\[
 \log\frac{Z_n(a;b_n,t_n)}{Z_n(a;b_n,0)}
 =\int_0^{t_n}\mathbb E_uT\,du
 =\frac{(e^{t_n}-1)\nu_{b_n}^3}{6}+O(t_n/n).
\]
Given the degrees, $E$ and $S$ are fixed, so at $t_n=6\alpha$ our conditional law is the uniform law on graphs with these degrees tilted by $e^{6\alpha T}$, as in Aguirre L\'opez and Coolen~\cite[Section~3]{AguirreCoolen2021}. For degree laws with finite first and second moments, the leading correction in their Poisson approximation for isolated triangles has the same form, with $\sum_{i=1}^n d_i(d_i-1)/\sum_{i=1}^n d_i$ in place of $\nu_{b_n}$. \end{remark}

\subsection{Proof of part~(ii) of Theorem~\ref{thm:triangle-fluctuations}}\label{sec:triangle-moments-proof}

By symmetry, $\mathbb ET$ is determined by the probability that three fixed vertices span a triangle. For the variance we test both the edge drift \eqref{eq:bf-drift-decomposition} and the triangle drift $-\mathcal LT=3T-H$, where $H\coloneqq\sum_{e\in\mathcal I}q_ec_e$, against $T$, as in Reinert and R\"ollin's analysis of subgraph counts in $G(n,p)$~\cite[Section~5 and Remark~5]{ReinertRollin2010}. With $\Delta_eE=1$ and $\Delta_eT=c_e$, the identity \eqref{eq:heatbath-dirichlet} reads
\begin{equation}\label{eq:bt-covariance-identity}
 (1+k)\operatorname{Cov}(E,T)=D_1+\operatorname{Cov}(H_n,T),\qquad
 3\operatorname{Var}(T)=D_2+\operatorname{Cov}(H,T),
\end{equation}
where $D_j\coloneqq\sum_{e\in\mathcal I}\mathbb E[q_e(1-q_e)c_e^j]$ for $j=1,2$. To use the first identity, we isolate the edge-count term in $H^{\mathrm c}$. Write $\widetilde p=\widetilde p_n$, $q=q_n$ and $d=(n-1)\widetilde p$ as in Section~\ref{sec:growing-edge-proof}. The matched independent graph has mean codegree $\kappa\coloneqq(n-2)\widetilde p^2$ and mean triangle count $\mu\coloneqq\binom n3\widetilde p^3$. Expanding $q_ec_e$ about $(\widetilde p,\kappa)$ and using $\sum_{e\in\mathcal I}c_e=S$ and $\sum_{e\in\mathcal I}q_e=A$ leaves the quadratic remainder
\[
 J\coloneqq\sum_{e\in\mathcal I}(q_e-\widetilde p)(c_e-\kappa)
   =H-\widetilde p S-\kappa A+N\widetilde p\kappa .
\]
The linear term in $A^{\mathrm c}$ is already known from the edge drift. For $S^{\mathrm c}$, expand both indicators of each two-star about $\widetilde p$ and let $H_2$ be the sum of the quadratic terms. Each edge belongs to $2(n-2)$ possible two-stars, so
\[
 H_2\coloneqq S-2(n-2)\widetilde p E+N(n-2)\widetilde p^2,\qquad
 S^{\mathrm c}=2(n-2)\widetilde p E^{\mathrm c}+H_2^{\mathrm c}.
\]
In $\widetilde p S^{\mathrm c}+\kappa A^{\mathrm c}$ the coefficient of $E^{\mathrm c}$ is $2(n-2)\widetilde p^2-k\kappa=(2-k)\kappa$ by \eqref{eq:bf-drift-decomposition}. Set $V\coloneqq\mu+N\kappa^2\widetilde p/(1+k)\asymp d^3(1+dq)$, combining the individual-triangle term with $\kappa^2$ times the leading edge variance in \eqref{eq:bt-edge-variance-input}. Lemma~\ref{lem:edge-drift-remainder} controls $H_n$. To bound the remaining covariances with $T$, we use the following variance estimates for $H_2$ and $J$.

\begin{lemma}\label{lem:bt-j} Under (W) or (B), the centred triangle drift term satisfies
\begin{equation}\label{eq:bt-h-decomposition}
 H^{\mathrm c}
 ={\widetilde p}S^{\mathrm c}+\kappa A^{\mathrm c}+J^{\mathrm c}
 =(2-k)\kappa E^{\mathrm c}
       +{\widetilde p}H_2^{\mathrm c}+\kappa H_n+J^{\mathrm c}.
\end{equation}
Moreover, $\operatorname{Var}(H_2)\le KNqd$ and
\begin{equation}\label{eq:bt-j-variance}
 \frac{\operatorname{Var}(J)}V
 \leq K\frac{((b_n+t_n)d)^2q}{1+dq},
\end{equation}
\noindent where the constant $K$ may depend on the fixed parameters and, in (B), the positive gap $1-2Be^a$, but not on $n,t_n$. \end{lemma}

To prove Theorem~\ref{thm:triangle-fluctuations}(ii), we first compute the mean by summing the triangle probabilities. For the variance, Lemma~\ref{lem:bt-j} controls the remainders when we combine the edge and triangle drift identities.

\begin{proof}[Proof of part~(ii) of Theorem~\ref{thm:triangle-fluctuations}.] On summing \eqref{eq:bf-actual-pattern} over the $\binom n3$ triples, we obtain $\mathbb ET=\mu\{1+O(b_n+t_n)\}$. This proves \eqref{eq:ws-triangle-mean}, since $b_n+t_n\le\delta_n$ in (W) and $b_n+t_n=O(d^{-1})$ in (B).

We now substitute \eqref{eq:bt-h-decomposition} into \eqref{eq:bt-covariance-identity} and eliminate $\operatorname{Cov}(E,T)$. The remaining identity is
\begin{equation}\label{eq:bt-exact-variance}
\begin{aligned}
 3\operatorname{Var}(T)
 &=D_2+(2-k)\kappa\operatorname{Cov}(E,T)
     +\operatorname{Cov}(\widetilde pH_2^{\mathrm c}+\kappa H_n+J^{\mathrm c},T)\\
 &=D_2+\frac{(2-k)\kappa}{1+k}D_1+\operatorname{Cov}(\mathcal R,T),
\end{aligned}
\end{equation}
where $\mathcal R\coloneqq\widetilde pH_2^{\mathrm c}+3\kappa H_n/(1+k)+J^{\mathrm c}$.

For $e=\{1,2\}$, separate the diagonal and off-diagonal terms in $c_e^2$ to evaluate $D_1$ and $D_2-D_1$, respectively. Conditioning on $Y_{-e}$ allows us to replace $q_e$ by $Y_e$ in such products. By Lemma~\ref{lem:bf-local-moments}, $q_e^2\le Kq q_e$ globally or on $\mathcal A_n$, with $\mathbb P(\mathcal A_n^c)\le Ke^{-cnq}$ and $q_e\le1$ in the local case. We now apply \eqref{eq:bf-actual-pattern} to one triangle and to two sharing $e$.
\[
 \begin{aligned}
 D_1&=N(n-2)\mathbb E[q_e(1-q_e)Y_{13}Y_{23}]
      =3\mu\{1+O(q+b_n+t_n)\},\\
 D_2-D_1&=N(n-2)(n-3)\mathbb E[q_e(1-q_e)Y_{13}Y_{23}Y_{14}Y_{24}]
      =3\mu(n-3)\widetilde p^2\{1+O(q+b_n+t_n)\}.
 \end{aligned}
\]
Since $3\mu=N\kappa\widetilde p$ and $(n-3)\widetilde p^2=\kappa-\widetilde p^2$,
\[
D_2+\frac{(2-k)\kappa}{1+k}D_1
   =3\mu+N\kappa^2\widetilde p\left(1+\frac{2-k}{1+k}\right)
    +O((q+b_n+t_n)V)
 =3V\{1+O(q+b_n+t_n)\},
\]
where $\mu\widetilde p^2=O(qV)$ and $-1/2\le k\le3/2$ by \eqref{eq:bf-feedback-coefficient}. To control the covariance in \eqref{eq:bt-exact-variance}, apply the $L^2$ triangle inequality to $\mathcal R$ and use Lemma~\ref{lem:bt-j}, \eqref{eq:bf-drift-error} and $V\asymp d^3(1+dq)$. We obtain
\[
 \begin{aligned}
 \frac{\|\mathcal R\|_2}{\sqrt V}
 &\le\frac{\widetilde p\sqrt{\operatorname{Var}(H_2)}}{\sqrt V}
      +\frac{3\kappa\|H_n\|_2}{(1+k)\sqrt V}
      +\sqrt{\frac{\operatorname{Var}(J)}V}\\
 &\le K\left\{\sqrt{\frac q{1+dq}}
       +\frac{(b_n+t_n)d+((b_n+t_n)d)^2}{\sqrt d}\right\}
 =O(\epsilon_n).
 \end{aligned}
\]
Indeed, $q/(1+dq)\le d^{-1}$ and $(b_n+t_n)d=O(1)$ in (B), while $(b_n+t_n)d=O(\alpha_n)$ in (W). In both cases $q+b_n+t_n=O(\epsilon_n)$ and $\epsilon_n\to0$ by \eqref{eq:new-error-parameters}, since $q\to0$, $nq\to\infty$ and $\delta_n,\alpha_n=o(1)$ in (W). The unknown variance also occurs in the covariance term of \eqref{eq:bt-exact-variance}. By the Cauchy--Schwarz inequality,
\[
|\operatorname{Var}(T)-V|
 \le K\epsilon_n V+\tfrac13\|\mathcal R\|_2\sqrt{\operatorname{Var}(T)}
 \le K\epsilon_n\sqrt V\bigl(\sqrt V+\sqrt{\operatorname{Var}(T)}\bigr).
\]
After division by the sum of the standard deviations, this becomes $|\sqrt{\operatorname{Var}(T)}-\sqrt V|\le K\epsilon_n\sqrt V$, hence $\operatorname{Var}(T)=V\{1+O(\epsilon_n)\}$. With $\widetilde p=d/(n-1)$,
\[
 \mu=\frac{d^3}{6}\left(1-\frac{1}{(n-1)^2}\right),\qquad
 N\kappa^2\widetilde p=\frac{d^5}{2n}\left(1-\frac{1}{(n-1)^2}\right)^2 .
\]
Replacing $1+k$ by $1+2b_nd$ in $V$ incurs relative error $O(\epsilon_n)$ by \eqref{eq:bf-feedback-coefficient} and $1+k\ge1/2$. This proves \eqref{eq:unified-triangle-variance}. \end{proof}

\subsection{Proof of Proposition~\ref{prop:triangle-penalty-comparison}}\label{sec:triangle-penalty-comparison-proof}

To bound the probability of $A_n$, we first count the two-stars forced by this event. For the mean triangle count, symmetry reduces the comparison with the independent graph to the probability of a triangle on three fixed vertices.

\begin{proof}[Proof of Proposition~\ref{prop:triangle-penalty-comparison}.] Take $b_n=B/n^2$. Under $\mathbb P_{0,t_n}$, the edge odds conditional on all other edges are $q_ne^{t_nc_{ij}}/(1-q_n)$ with $t_nc_{ij}\le C$. Each conditional edge probability is therefore at most $e^Cq_n$. Conditioning successively on the two edges of a two-star, we obtain
\[
 \mathbb E_{0,t_n}S\le n\binom{n-1}{2}e^{2C}q_n^2
 =O(n^{3-2\eta})=o(r_n^3).
\]
On $A_n$ the selected triangles force at least $\tfrac32\binom{r_n}{3}$ distinct two-stars, since a closed two-star determines its triangle. Under the tilt by $e^{-b_n S}$, Jensen's inequality bounds the denominator of the following ratio from below.
\[
 \frac{\mathbb P_{b_n,t_n}(A_n)}{\mathbb P_{0,t_n}(A_n)}
 =\frac{\mathbb E_{0,t_n}[e^{-b_nS}\mid A_n]}{\mathbb E_{0,t_n}e^{-b_nS}}
 \le \exp\!\left\{-b_n\left(\tfrac32\binom{r_n}{3}-\mathbb E_{0,t_n}S\right)\right\}.
\]
Since $b_nr_n^3\asymp n^{1-3\eta/2}$, this proves the probability bound in \eqref{eq:triangle-penalty-comparison}.

To compare the expected triangle count with that in $G(n,q_n)$, condition on all edges except those of a fixed triple. Completing an incomplete triple creates at least one triangle and at most $6(n-2)$ two-stars, so its interaction weight exceeds that of each incomplete configuration by a factor of at least $e^{h_n}$, where $h_n\coloneqq(C-6B)/n$. The independent completion odds are $q_n^3/(1-q_n^3)$. Summing the weights of the seven incomplete configurations shows that the conditional completion odds under the Gibbs law are at least $e^{h_n}$ times as large. Thus, for the triangle event $\tau$ and all large $n$,
\[
 \mathbb P_{b_n,t_n}(\tau\mid\text{exterior edges})
 \ge \frac{q_n^3e^{h_n}}{1+q_n^3(e^{h_n}-1)}
 \ge q_n^3(1+h_n/2).
\]
After averaging over the exterior edges and summing over vertex triples, the excess over the independent mean is at least $\binom n3q_n^3h_n/2\asymp n^{2-3\eta}$.

The ratio of the means satisfies $\mathbb E_{b_n,t_n}T/\{\binom n3q_n^3\}\sim(\widetilde p_n/q_n)^3$ by \eqref{eq:ws-triangle-mean}. For $b_n=B/n^2$, $\widetilde p_n\sim q_n$ by \eqref{eq:degree-equilibria} in (W). When $b_n=Bn^{\eta-1}$, (B) applies since $C/n\le3b_n$ eventually and $2Be^a<1$, so $\widetilde p_n/q_n\to\rho/e^a$. By \eqref{eq:balance-equation}, $(\rho/e^a)^3=e^{-6B\rho}$. \end{proof}

\Needspace{15\baselineskip}
\subsection*{AI Statement}
During the preparation of this manuscript, the authors used ChatGPT (OpenAI) for language editing and to assist with proof development and exposition. The authors verified the mathematical arguments and take full responsibility for the manuscript.

\subsection*{Supplementary Material}
Supplement to \textquotedblleft Large deviations and fluctuations in the sparse edge--two-star--triangle exponential random graph model\textquotedblright. Appendices~\ref{app:stability-proofs}--\ref{app:triangle-drift-proof} contain the proofs of the auxiliary lemmas in Sections~\ref{sec:stability-proofs}--\ref{sec:subgraph-triangle-proofs}, respectively.

\subsection*{Funding}
Song-Hao Liu was supported in part by the Fundamental Research Funds for the Central Universities (No.~DUT25RC(3)133). Dawei Lu was supported by the National Natural Science Foundation of China (No.~12371154) and the National Key R\&D Program of China (No.~2023YFA1009200).

\subsection*{Data Availability}
No datasets were generated or analysed during the current study.

\section*{Declarations}

\subsection*{Conflict of interest}
The authors have no relevant financial or non-financial interests to disclose.

\renewcommand{\bibliofont}{\normalsize}

\clearpage
\phantomsection
\pdfbookmark[0]{Supplementary material}{supplement}
\begin{center}
\large
Supplement to ``Large deviations and fluctuations in the sparse\\ edge--two-star--triangle exponential random graph model''
\end{center}
\noindent This supplement contains the proofs of the auxiliary lemmas used in Sections~\ref{sec:stability-proofs}--\ref{sec:subgraph-triangle-proofs}.

\appendix
\renewcommand{\sectionname}{}

\section{Proofs for Section~\ref{sec:stability-proofs}}\label{app:stability-proofs}

\begin{proof}[Proof of Lemma~\ref{lem:edge-field-limits}.] We estimate the change in $\log Z_n$ when the triangle reward is removed. Write $\mathbb P_s$ and $\mathbb E_s$ for the Gibbs law and expectation at intercept $s$ and reward $t_n$. Uniformly on compact $s$-intervals, the reference edge probability is $O(n^{-\eta})$. A prescribed triangle has probability $O(n^{-3\eta})$ by \eqref{eq:localized-patterns} for $B>0$, $t_n\le3b_n$, or by three applications of \eqref{eq:we-conditional-upper} for $t_n\le2b_n+M/n$. By Jensen's inequality and $t_n=O(b_n+n^{-1})$,
\[
\begin{aligned}
 &0\le\frac{1}{v_n}\log\frac{Z_n(s;b_n,t_n)}{Z_n(s;b_n,0)}
 =-\frac{1}{v_n}\log\mathbb E_s e^{-t_nT}
 \le\frac{t_n}{v_n}\mathbb E_s T\\
 &\qquad{}=\frac{t_n}{v_n}\binom n3\mathbb P_s(\{1,2,3\}\text{ spans a triangle})
 \le K(b_n+n^{-1})n^{1-2\eta}=O(n^{-\eta}).
\end{aligned}
\]
The last estimate uses $b_n=O(n^{\eta-1})$ for fixed powers. For general sequences, $b_n=o(n^{\eta-1})$ because $b_n(1+nq_n)\to0$ and $nq_n\asymp n^{1-\eta}$. \end{proof}

\begin{proof}[Proof of Lemma~\ref{lem:strong-weight-estimates}.] We first treat \(t_n=Cn^{-\gamma}\) with \(0<C\le3B\). Under the law \(\mathbb P_r\) with weights \(w_r\), we bound the maximum degree and then count graphs according to how many edges belong to at least a given number of triangles.

Given \(G-i\), restoring vertex \(i\) with neighbourhood \(A\) of size \(j\) creates \(\Delta T=|\mathcal E(G[A])|\le\binom j2\) triangles. The new two-stars include \(\binom j2\) centred at \(i\) and two for every edge of \(G[A]\). Hence
\[
 -b_n\Delta S+t_n\Delta T
 \le n^{-\gamma}\bigl\{-B\tbinom j2+(C-2B)\Delta T\bigr\}
 \le -\min(B,3B-C)n^{-\gamma}\tbinom j2 .
\]
Put \(D\coloneqq\lceil Kn^\gamma\log n\rceil\). For \(C<3B\), choose \(K\min(B,3B-C)/2>3+r\). Comparing with the empty neighbourhood and using \(n^{-\gamma}(j-1)\ge K\log n\) for \(j>D\), we get
\[
\begin{aligned}
 \mathbb P_r(d_i=j\mid G-i)
 &\le \binom{n-1}{j}\exp\{(a+r\log n)j-\min(B,3B-C)n^{-\gamma}\tbinom j2\}\le n^{-2j},\\
 \mathbb P_r(\max_i d_i>D)&\le n\sum_{j=D+1}^{n-1}n^{-2j}=o(1).
\end{aligned}
\]

At \(C=3B\) the interaction cost is \(Bn^{-\gamma}\Delta U\), where \(U\coloneqq S-3T\) counts open two-stars. Restoring \(i\) creates one open two-star per missing edge inside \(A\) and one per edge from \(A\) to its complement in \(G-i\). Let \(N[v]\) denote the closed neighbourhood in \(G-i\). The sum below counts each missing internal edge twice and each boundary edge once, whence
\[
 \sum_{v\in A}|A\triangle N[v]|
 =\Delta U+\tbinom j2-\Delta T\le2\Delta U .
\]
Some \(v\in A\) thus satisfies \(|A\triangle N[v]|\le2\Delta U/j\). This vertex and the symmetric difference determine \(A\), so for \(j>D\) and \(BK>4\),
\[
 \sum_{A\subseteq[n]\setminus\{i\},\,|A|=j}e^{-Bn^{-\gamma}\Delta U}
 \le n\sum_{l=0}^n\binom nl e^{-Bn^{-\gamma}jl/2}
 =n(1+e^{-Bn^{-\gamma}j/2})^n\le2n.
\]
Summing over vertices and degrees, we find for \(r<0\) that
\[
 \mathbb P_r(\max_i d_i>D)
 \le 2n^2\sum_{j=D+1}^{\infty}(e^a n^r)^j
 =2n^2\,\frac{(e^a n^r)^{D+1}}{1-e^a n^r}=o(1).
\]
In either case, restricting the sum to graphs of maximum degree at most \(D\) changes the log partition function by
\[
 \log Z_n(r)-\log\!\sum_{G:\,\mathcal V(G)=[n],\,\max_{i\in[n]}d_i\le D} w_r(G)
 =-\log\mathbb P_r(\max_i d_i\le D)=o(1).
\]

We count graphs of maximum degree at most \(D\) according to how many of their edges belong to at least \(\epsilon D\) triangles, where \(0<\epsilon<1/8\) is fixed. Calling these edges heavy, we adapt the vertex ordering of van der Hoorn, Lippner and Mossel~\cite[Section~2.1]{HoornLippnerMossel2022}. In a class \(\mathcal C\) with fixed edge, two-star, triangle and heavy-edge counts \((m,S,T,h)\), reveal the edges from each vertex \(i\) to later vertices in order \(\pi\). The earlier rows determine the set \(A_i\) of later vertices sharing at least \(k\coloneqq\lceil\epsilon^2D\rceil\) earlier neighbours with \(i\). Counting two-edge paths, we find \(k|A_i|\le d_iD\le D^2\). Record the edges from \(i\) into \(A_i\) by a padded bit string of length \(\lceil D^2/k\rceil\) in label order, and collect all other forward edges in \(L\). The graph can be recovered row by row from these data, so
\[
 \sum_{G\in\mathcal C} n^{-(1-\gamma)|L(G,\pi)|}
 \le 2^{n\lceil D^2/k\rceil}\sum_{L\subseteq\mathcal I}n^{-(1-\gamma)|L|}
 \le e^{O_\epsilon(nD)}(1+n^{\gamma-1})^N .
\]

If at least \(k\) common neighbours precede both endpoints of a heavy edge, the earlier endpoint records the edge in its bit string. For the edge to lie in \(L\), an endpoint must therefore be among the first \(k\) of the \(c_e+2\) vertices. Thus, for a uniform order \(\pi\),
\[
 \mathbb E_\pi |L(G,\pi)|=\sum_{e\in\mathcal E(G)}\mathbb P_\pi(e\in L)
 \le m-h+\sum_{e\in\mathcal E(G),\,c_e\ge\epsilon D}\frac{2k}{c_e+2}
 \le m-(1-4\epsilon)h,
\]
so Jensen's inequality and the encoding bound yield
\[
\begin{aligned}
 |\mathcal C|\,n^{-(1-\gamma)[m-(1-4\epsilon)h]}
 &\le\mathbb E_\pi\sum_{G\in\mathcal C}n^{-(1-\gamma)|L(G,\pi)|}
 \le e^{O_\epsilon(nD)}(1+n^{\gamma-1})^N,\\
 \log|\mathcal C|&\le [(1-\gamma)m-(1-4\epsilon)(1-\gamma)h]\log n+o(v_n).
\end{aligned}
\]
The error is uniform in the class, since \(nD=O_K(n^{1+\gamma}\log n)\) and \(N\log(1+n^{\gamma-1})=O(n^{1+\gamma})\).

For an upper bound on \(T\) and a lower bound on the heavy-edge count \(h\), set \(z_i\coloneqq\tfrac12\sum_{e\in\mathcal E(G),\,i\in e,\,c_e\ge\epsilon D}c_e\) for each vertex \(i\). Each triangle through \(i\) contributes at most one, so \(0\le z_i\le\binom{d_i}2\). Summing over edges,
\[
\begin{aligned}
 3T&=\sum_{e\in\mathcal E(G),\,c_e\ge\epsilon D}c_e+\sum_{e\in\mathcal E(G),\,c_e<\epsilon D}c_e
       \le \sum_{i=1}^n z_i+\epsilon Dm,\\
 \sum_{i=1}^n\frac{z_i}{d_i+1}
 &=\sum_{e=\{i,j\}\in\mathcal E(G),\,c_e\ge\epsilon D}
 \frac{c_e}{2}\left(\frac1{d_i+1}+\frac1{d_j+1}\right)\le h .
\end{aligned}
\]
The last bound uses \(c_e\le\min(d_i,d_j)\). Since \(h\) has a negative coefficient in the count, we may replace it by its lower bound when estimating the weight of the class. Also, \(m\le nD/2\) implies \(|a|m=o(v_n)\) and \(n^{-\gamma}\epsilon Dm=O_K(\epsilon)v_n\). Thus, for any graph in the class,
\[
\begin{aligned}
 \log\sum_{G\in\mathcal C}w_r(G)
 &=\log|\mathcal C|+(a+r\log n)m-Bn^{-\gamma}S+Cn^{-\gamma}T\\
 &\le \sum_{i=1}^n\bigg\{\frac{1-\gamma+r}{2}d_i\log n-Bn^{-\gamma}\binom{d_i}2\\[-2pt]
 &\qquad{}+z_i\left(\frac C3n^{-\gamma}
       -\frac{(1-4\epsilon)(1-\gamma)\log n}{d_i+1}\right)\bigg\}
       +O_K(\epsilon)v_n+o(v_n).
\end{aligned}
\]

For fixed \(d_i\), the summand is affine in \(z_i\), so its maximum over \([0,\binom{d_i}2]\) occurs at an endpoint. The two endpoint values, divided by \(v_n/n\) and written in terms of \(y\coloneqq d_i/(n^\gamma\log n)\), are
\[
 (1-\gamma+r)y-By^2+o(1)
 \qquad\text{and}\qquad
 [r+4\epsilon(1-\gamma)]y-(B-C/3)y^2+o(1).
\]
Both errors are uniform since \(y\le K+o(1)\) and \(d(d-1)/(d+1)=d-2d/(d+1)\). There are \(O(n^{10})\) classes because \(m,h\le N\) and \(T\le S\le3\binom n3\), so the logarithm of their total weight exceeds the largest log class weight by at most \(O(\log n)\). Maximizing over \(y\ge0\) and taking \(\epsilon\downarrow0\), we find for \(C<3B\) that
\[
 \limsup_{n\to\infty}\frac{\log Z_n(r)}{v_n}
 \le \max\left\{\sup_{y\ge0}\big[(1-\gamma+r)y-By^2\big],
                 \sup_{y\ge0}\big[ry-(B-C/3)y^2\big]\right\}
 =\mathcal P_{B,C}(r).
\]
The second supremum is \(r_+^2/\{4(B-C/3)\}\). At \(C=3B\), the second endpoint has supremum zero whenever \(r+4\epsilon(1-\gamma)<0\). Since \(r<0\), the restriction holds as \(\epsilon\downarrow0\), leaving the first supremum.

Finally, suppose $t_n=o(b_n)$ and fix $0<C<3B$. Eventually $t_n\le Cn^{-\gamma}$, so the preceding upper bound applies by monotonicity of $Z_n(r)$ in the triangle reward. As $C\downarrow0$, this bound tends to $(1-\gamma+r)^2/(4B)$ since $r_+\le1-\gamma+r$ on the stated range. \end{proof}

\section{Proofs for Section~\ref{sec:edge-proofs}}\label{app:auxiliary-proofs}\label{app:finite-proofs}

For the estimates at finite mean degree, we work under (F), with $b=b_n$, $t=t_n$, $\eta=1$ and $\lambda_n=e^t\nu_b^3/6$ as in Theorem~\ref{thm:triangle-fluctuations}(i). Expectations without a superscript are under $\mathbb P$, and the bounds remain uniform over the admissible coefficients.

\subsection{Degree replacement and triangle insertion}

If two vertices of an inserted triangle share an exterior neighbour, their edge closes an additional triangle. The following estimate bounds the probability of this edge pattern with an exponential weight on the degrees of its vertices in $G$.

\begin{lemma}\label{lem:fi-restoration}\label{lem:fd-patterns}\label{lem:finite-exponential-tilt} Assign each simple graph $G$ on $[n]$ weight $q^{E(G)}e^{-bS(G)+tT(G)}$, where $q>0$ and $b\geq0$. If $t\leq3b$, put $Q\coloneqq q$. If instead $0\leq t\leq C_0/n$, put $Q\coloneqq qe^{C_0}$. Fix a graph $H$ on a set $A$ of $v$ vertices, with $j\coloneqq e_H$ edges. Write $H\subseteq G$ when all its edges are present, allowing additional edges on $A$. For $s\geq0$,
\begin{equation}\label{eq:fi-weighted-restoration}
 \mathbb E\left[e^{s\sum_{i\in A}d_i}\mathbf1_{\{H\subseteq G\}}
                       \mid G[A^c]\right]
 \leq Q^je^{2sj}(1+Qe^{2s})^{\binom v2-j}(1+Qe^s)^{v(n-v)} .
\end{equation}
Thus at $q=e^a/n$, for fixed $A,H,s$ and each fixed positive integer $r$,
\begin{equation}\label{eq:finite-weighted-pattern}
 \mathbb E\!\left[e^{s\sum_{i\in A}d_i}\mathbf1_{\{H\subseteq G\}}\right]
 \leq K_{A,H,s}n^{-j},\qquad \mathbb ET^r\leq K_r ,
\end{equation}
where the constants are uniform in $n,b,t$ and in $a$ on any fixed compact interval, and may depend on $C_0$ in the second range. Take $s=0$ for the pattern bound and $A=\{i\}$ with $H$ empty for the exponential degree moment. \end{lemma}

\begin{proof}[Proof of Lemma~\ref{lem:fi-restoration}.] Condition on $G[A^c]$, write $w$ for the graph weight and let $G_0$ be the extension with $A$ isolated. Each new triangle meets $A$ and therefore contains at least two restored edges. All three of its two-stars are new, and each determines its triangle, so $\Delta S\ge3\Delta T$. Write $m$ for the number of restored edges. Each restored edge lies in at most $n-2$ triangles, so $\Delta T\le(n-2)m$. Hence
\[
 \frac{w(G)}{w(G_0)}=q^m e^{-b\Delta S+t\Delta T}
 \le
 \begin{cases}
 q^m,&t\le3b,\\
 (qe^{C_0})^m,&0\le t\le C_0/n.
 \end{cases}
\]
The conditional normalizing sum is at least $w(G_0)$. For $G$ containing $H$, let $k$ count the other edges within $A$ and $\ell$ those from $A$ to $A^c$. Then $m=j+k+\ell$ and $\sum_{i\in A}d_i=2(j+k)+\ell$. By the binomial theorem,
\[
\begin{aligned}
 \mathbb E\!\left[e^{s\sum_{i\in A}d_i}\mathbf1_{\{H\subseteq G\}}\mid G[A^c]\right]
 &\le \sum_{k=0}^{\binom v2-j}\sum_{\ell=0}^{v(n-v)}
       \binom{\binom v2-j}{k}\binom{v(n-v)}{\ell}
       (Qe^{2s})^{j+k}(Qe^s)^\ell\\
 &=Q^je^{2sj}(1+Qe^{2s})^{\binom v2-j}(1+Qe^s)^{v(n-v)} .
\end{aligned}
\]
This proves \eqref{eq:fi-weighted-restoration}. At $q=e^a/n$, $Q=O(n^{-1})$ and $(1+Qe^s)^{v(n-v)}\le e^{vnQe^s}=O(1)$. The $O(n^{-j})$ bound therefore holds after averaging over $G[A^c]$.

To bound the $r$th moment of $T$, group ordered $r$-tuples of triangles, allowing repetitions, by the isomorphism type $H$ of their union. Each of the finitely many types in $\mathcal H_r$ has $O_r(n^{v_H})$ tuples. By the pattern bound at $s=0$,
\[
 \mathbb ET^r
 =\sum_{\tau_1,\ldots,\tau_r\in\binom{[n]}3}
       \mathbb P\bigl(\tau_1\cup\cdots\cup\tau_r\subseteq G\bigr)
 \le K_r\sum_{H\in\mathcal H_r} n^{v_H-e_H}=O_r(1),
\]
since every vertex of $H$ has degree at least two and hence $e_H\ge v_H$. \end{proof}

A fixed vertex lies in a triangle with probability at most $3\mathbb ET/n=O(n^{-1})$. This bounds the average total variation error from omitting the reward for triangles through that vertex in its conditional degree law. Given the exterior graph, we approximate the degree law by $\pi_{b,z}(k)\coloneqq e^{-b\binom k2}z^k/(k!F_b(z))$, $k\ge0$, with the value at $z=0$ defined by continuity. Here $z$ depends on the exterior graph. For the unconditional approximation, the next lemma identifies the fixed point $z_b$ and bounds the corresponding degree moments.
\begin{lemma}\label{lem:fd-fixed-point} The equation $z=e^aF_b'(z)/F_b(z)$ has a unique positive solution $z_b\in(0,e^a]$. With $s$ in place of $a$, both the solution and the corresponding mean $d_b(s)$ are jointly continuous in $(b,s)$. For each fixed $b\ge0$, $z_b(s)$ and $d_b(s)$ both increase strictly from zero to infinity as $s$ runs through $\mathbb R$. At fixed $a$, both $d_b$ and $\nu_b$ are bounded above and away from zero on every bounded interval of $b$. When $b>0$, $\operatorname{Var}_{\pi_b}(D)<d_b$ and $\nu_b<d_b$. \end{lemma}

\begin{proof}[Proof of Lemma~\ref{lem:fd-fixed-point}.] Put $H_b(z)\coloneqq F_b'(z)/F_b(z)$ and $m_b(z)\coloneqq\mathbb E_{\pi_{b,z}}D=zH_b(z)$. By termwise differentiation, $F_b'(z)=F_b(e^{-b}z)$ and $z\partial_z\pi_{b,z}(k)=(k-m_b(z))\pi_{b,z}(k)$. Thus $zm_b'(z)=\operatorname{Var}_{\pi_{b,z}}D>0$ for $z>0$, and
\begin{equation}\label{eq:finite-H-decreasing}
 z(\log H_b)'(z)
 =\frac{\operatorname{Var}_{\pi_{b,z}}D}{m_b(z)}-1
 =m_b(e^{-b}z)-m_b(z)\leq0.
\end{equation}
$H_b$ is therefore nonincreasing with $0<H_b(z)\le H_b(0)=1$, so $z/H_b(z)$ increases continuously from zero to infinity. Its inverse at $e^s$ satisfies $0<z_b(s)\le e^s$. Joint continuity in $(b,s)$ follows by local uniform convergence and uniqueness. For fixed $k$, we compare the terms of degree at most $k$ in $F_b$ with the term of degree $k+1$ to obtain $\pi_{b,z}(D\le k)=O_{b,k}(z^{-1})$ as $z\to\infty$. Hence $d_b(s)=m_b(z_b(s))$ increases from zero to infinity.

For $b>0$, the inequality in \eqref{eq:finite-H-decreasing} is strict, so $\operatorname{Var}_{\pi_b}D<d_b$ and $\nu_b=d_b-1+\operatorname{Var}_{\pi_b}D/d_b<d_b$. Positivity and continuity bound $d_b,\nu_b$ away from zero and infinity on compact $b$-intervals. The defining series also bounds every fixed-order derivative of $H_b$ on $[0,B_0]\times[0,e^a]$. \end{proof}

In the triangle insertion formula, the degree penalties at the selected vertices multiply a test function of $T$. To average these factors separately, we use the one-vertex estimate below to approximate the selected degrees by independent draws from $\pi_b=\pi_{b,z_b}$, also~independent~of~$T$.
\begin{lemma}\label{lem:finite-row}\label{lem:finite-degree-concentration}\label{lem:q-factorisation} Let $F\coloneqq G[\{2,\ldots,n\}]$ and set $W_F\coloneqq n^{-1}\sum_{i=2}^n e^{-bd_i(F)}$, where $d_i(F)$ is the degree of $i$ in $F$. Under (F), for each fixed nonnegative integer $r$ and all $n\ge\max\{3,r\}$, we have
\begin{align}
 \mathbb E d_{\rm TV}\{\operatorname{Law}(d_1\mid F),\pi_{b,e^aW_F}\}
 &\le K/n,\label{eq:finite-row-tv}\\
 d_{\rm TV}\!\left(\operatorname{Law}(d_1,\ldots,d_r,T),
                 \pi_b^{\otimes r}\otimes\operatorname{Law}(T)\right)
 &\le K_r/n,\label{eq:q-joint-factorisation}
\end{align}
\noindent where the constants are uniform for $a$ in any compact interval and for all admissible coefficients. They may depend on this interval, $B_0,C_0$ and, for the second bound, on $r$. \end{lemma}

\begin{proof}[Proof of Lemma~\ref{lem:finite-row}.] Given $F$, the neighbour set $A$ of vertex 1 creates $\binom{|A|}{2}+\sum_{i\in A}d_i(F)$ two-stars and $e(F[A])$ triangles. Its conditional law $\mu_t$ at $q\coloneqq e^a/n$ satisfies
\[
  \mu_t(A)\propto q^{|A|}\exp\left\{-b\binom{|A|}{2}-b\sum_{i\in A}d_i(F)+te(F[A])\right\}.
\]
Accept $A\sim\mu_t$ with probability $e^{-te(F[A])}$. Upon acceptance, the law is $\mu_0$, so $d_{\mathrm{TV}}(\mu_t,\mu_0)$ is at most the rejection probability, itself at most $\mathbb P(1\text{ lies in a triangle}\mid F)$. At zero reward, the unnormalized weight of degree $k$ is a sum over distinct neighbours. Allowing repetitions only increases the sum, so
\[
 \frac{q^k e^{-b\binom k2}}{k!}
 \sum_{2\le i_1,\ldots,i_k\le n,\,\text{all distinct}}
      e^{-b\sum_{\ell=1}^k d_{i_\ell}(F)}
 \ \le\ \frac{e^{-b\binom k2}}{k!}(e^aW_F)^k.
\]
The excess on the right is at most $q^k\binom k2(n-1)^{k-1}/k!$, since a repeated pair leaves at most $k-1$ indices free. Both normalizers are at least one, so
\[
\begin{aligned}
 \mathbb E d_{\rm TV}\{\operatorname{Law}(d_1\mid F),\pi_{b,e^aW_F}\}
 &\le \mathbb P(1\text{ belongs to a triangle})
      +\sum_{k=2}^{\infty}\frac{q^k}{k!}\binom k2(n-1)^{k-1}\\
 &\le \frac{3\mathbb ET}{n}+\frac{e^{(n-1)q}q^2(n-1)}{2}
 =O(n^{-1}),
\end{aligned}
\]
by \eqref{eq:finite-weighted-pattern}. For $a$ in a compact interval $I$ all bounds are uniform, including the derivative bounds for $H_b$ on $[0,\exp(\sup I)]$ with $0\le b\le B_0$.

To replace the random parameter in \eqref{eq:finite-row-tv}, put $W\coloneqq n^{-1}\sum_{i=1}^n e^{-bd_i}$, $w_b\coloneqq e^{-a}z_b$ and $\mathbf Y\coloneqq(d_1,\ldots,d_r,T)$. Write $W_i^-,\mathbf Y_i^-$ for the same quantities on $G-i$, retaining denominator $n$. For $i>r$, deletion can change $\mathbf Y$ only if $i$ meets one of the marked vertices or belongs to a triangle. By symmetry and \eqref{eq:finite-weighted-pattern},
\begin{equation}\label{eq:finite-W-row-comparison}
 |W-W_i^-|\le (1+d_i)/n,\qquad
 \mathbb P(\mathbf Y\ne \mathbf Y_i^-)\le r\mathbb E d_i/(n-1)+3\mathbb ET/n=O_r(n^{-1}).
\end{equation}

Define $h_b(w)\coloneqq w-H_b(e^aw)$, so that the fixed-point equation reads $h_b(w_b)=0$. It follows from \eqref{eq:finite-H-decreasing} and the derivative bounds for $H_b$ that $h_b'\ge1$ and $h_b''=O(1)$ on $[0,1]$. For a bounded test $\Psi(w,y)$ twice continuously differentiable in $w$, write $\Psi(w,y)-\Psi(w_b,y)=h_b(w)R(w,y)$. The ratio
\[
 R(w,y)\coloneqq
 \frac{\int_0^1\partial_w\Psi(w_b+s(w-w_b),y)\,ds}
      {\int_0^1h_b'(w_b+s(w-w_b))\,ds}
\]
is defined even at $w=w_b$. Its denominator is at least one, so $\|R\|_\infty+\operatorname{Lip}_w(R)\le KL$ with $L\coloneqq\|\partial_w\Psi\|_\infty+\|\partial_w^2\Psi\|_\infty$. Dropping the first $r$ terms of $W$ and using \eqref{eq:finite-W-row-comparison}, we find
\begin{equation}\label{eq:finite-self-consistency-test}
\begin{aligned}
 &\mathbb E[\Psi(W,\mathbf Y)-\Psi(w_b,\mathbf Y)]=\mathbb E[h_b(W)R(W,\mathbf Y)]\\
 &\quad=\frac1n\sum_{i=r+1}^{n}\mathbb E\big[(e^{-bd_i}-H_b(e^aW_i^-))R(W_i^-,\mathbf Y_i^-)\big]
       +O_r(L/n)=O_r(L/n).
\end{aligned}
\end{equation}
For the last bound, condition on $G-i$, which determines $R(W_i^-,\mathbf Y_i^-)$. Since $\pi_{b,z}(e^{-bD})=H_b(z)$ and $0\le e^{-bD}\le1$, $\mathbb E|\mathbb E(e^{-bd_i}\mid G-i)-H_b(e^aW_i^-)|\le K/n$ by \eqref{eq:finite-row-tv}.

We next replace $d_{r+1}$ by an independent draw from $\pi_b$. For $r<n$ and bounded $g$, take $\Psi(w,y)\coloneqq\sum_{k=0}^\infty\pi_{b,e^aw}(k)g(k,y)$. Termwise differentiation shows that $L\le K\|g\|_\infty$. Replace $\mathbf Y$ by $\mathbf Y_{r+1}^-$ on $G-(r+1)$, apply \eqref{eq:finite-row-tv} to $d_{r+1}$ conditional on this graph, and restore the vertex by \eqref{eq:finite-W-row-comparison}. Then
\[
\begin{aligned}
 \mathbb E g(d_{r+1},\mathbf Y)
 &=\mathbb E\Psi(W_{r+1}^-,\mathbf Y_{r+1}^-)+O_r(\|g\|_\infty/n)\\
 &=\mathbb E\Psi(W,\mathbf Y)+O_r(\|g\|_\infty/n)
  =\mathbb E\Psi(w_b,\mathbf Y)+O_r(\|g\|_\infty/n),
\end{aligned}
\]
using \eqref{eq:finite-self-consistency-test} in the last equality. Since $e^aw_b=z_b$, the last expectation uses the law $\pi_b$. Iterating this replacement from $T$ proves \eqref{eq:q-joint-factorisation}. \end{proof}

\phantomsection\label{app:finite-insertion}

\begin{proof}[Proof of Lemma~\ref{lem:triangle-stein}.] \textbf{Part (i).} Projecting \eqref{eq:q-joint-factorisation} with $r=1$ onto the degree coordinate proves the marginal bound, by vertex symmetry. The pattern and moment bounds follow from \eqref{eq:finite-weighted-pattern} with $s=0$. By Lemma~\ref{lem:fd-fixed-point}, $\nu_b$ stays bounded above and away from zero on $[0,B_0]$. Since $t$ is bounded, the same holds for $\lambda_n=e^t\nu_b^3/6$.

\medskip\noindent\textbf{Part (ii).} Following Barbour's insertion argument for independent graphs~\cite[Sections~1--2]{Barbour1982}, insert the $j$ disjoint triangles of $H$ on their vertex set $A$ when $G[A]$ is empty. Each vertex of $A$ gains two neighbours. The number of additional triangles through an exterior vertex is $J_A$, so
\[
 \begin{aligned}
 \Delta S&=\sum_{i\in A}\left\{\binom{d_i+2}{2}-\binom{d_i}2\right\}
           =3j+2\sum_{i\in A}d_i,\\
 \Delta T&=j+J_A,\qquad J_A\coloneqq\sum_{\{i,k\}\in\mathcal E(H)}\sum_{v\in[n]\setminus A}Y_{iv}Y_{kv}.
 \end{aligned}
\]
At $q=e^a/n$, the insertion bijection with these increments reads
\begin{gather}
 \mathbb E[\mathbf1_{\{G[A]=H\}}f(T)]=q^{3j}\mathbb E[M_Af(T+j+J_A)],\label{eq:finite-insertion-identity}\\
 \text{where}\quad M_A\coloneqq\mathbf1_{\{G[A]\text{ has no edges}\}}
 \exp\left\{j(t-3b)-2b\sum_{i\in A}d_i+tJ_A\right\}.\notag
\end{gather}

Each term of $J_A$ requires two edges. By \eqref{eq:finite-weighted-pattern} on $A\cup\{v\}$, for fixed $s\ge0$,
\[
 \mathbb E\bigl[J_Ae^{s\sum_{u\in A}d_u}\bigr]
 =\sum_{\{i,k\}\in\mathcal E(H)}\sum_{v\in[n]\setminus A}
     \mathbb E\bigl[Y_{iv}Y_{kv}e^{s\sum_{u\in A}d_u}\bigr]
 \le 3j(n-3j)K_{j,s}/n^2 .
\]
Since $H$ is 2-regular, $J_A\le\sum_{i\in A}d_i$ by summing $2Y_{iv}Y_{kv}\le Y_{iv}+Y_{kv}$. With $e^x-1\le xe^x$ for $x\ge0$, $t\le3B_0+C_0$ and the one-edge bound on $A$,
\begin{equation}\label{eq:triangle-extra-error}
 \begin{aligned}
 &\mathbb E(M_AJ_A)
 +\mathbb E\left|M_A-e^{j(t-3b)}\prod_{i\in A}e^{-2bd_i}\right|\\
 &\quad\leq K_j\left\{\mathbb E[J_Ae^{(3B_0+C_0)\sum_{i\in A}d_i}]
                     +\mathbb P(G[A]\text{ has an edge})\right\}
 \leq K_j/n.
 \end{aligned}
\end{equation}
As $|f(T+j+J_A)-f(T+j)|\le2\|f\|_\infty J_A$, apply \eqref{eq:triangle-extra-error} for the extra triangles and \eqref{eq:q-joint-factorisation} to average the degree factors,
\[
\begin{aligned}
 \mathbb E[M_A f(T+j+J_A)]
 &=e^{j(t-3b)}\mathbb E\!\left[f(T+j)\prod_{i\in A}e^{-2bd_i}\right]+O_j(\|f\|_\infty/n)\\
 &=e^{j(t-3b)}\mathbb E f(T+j)\{\pi_b(e^{-2bD})\}^{3j}+O_j(\|f\|_\infty/n).
\end{aligned}
\]
By the fixed-point equation and $F_b'(z)=F_b(e^{-b}z)$,
\begin{equation}\label{eq:nu-insertion}
 \nu_b=e^a\frac{F_b''(z_b)}{F_b(z_b)}
      =e^{a-b}\frac{F_b(e^{-2b}z_b)}{F_b(z_b)}
      =e^{a-b}\pi_b(e^{-2bD}).
\end{equation}
Since $q=e^a/n$ and $\lambda_n=e^t\nu_b^3/6$, substituting \eqref{eq:nu-insertion} into \eqref{eq:finite-insertion-identity} yields
\[
 \mathbb E[\mathbf1_{\{G[A]=H\}}f(T)]=(6\lambda_n/n^3)^j\mathbb E f(T+j)+O_j(n^{-3j-1}\|f\|_\infty).
\]
Allowing extra edges on $A$ costs at most
\[
 \|f\|_\infty\sum_{e\in\binom A2\setminus\mathcal E(H)}\mathbb P(H\cup\{e\}\subseteq G)
 \le \|f\|_\infty\bigl\{\tbinom{3j}{2}-3j\bigr\}K_j n^{-3j-1}
\]
by \eqref{eq:finite-weighted-pattern}, proving \eqref{eq:finite-tested-insertion}. \end{proof}

\subsection{The degree correction for the edge count}\label{app:finite-edges}

\begin{proof}[Proof of Lemma~\ref{lem:finite-edge-correction}.] We construct the endpoint weight $g$ by cancelling the linear term in the edge drift. For bounded $g$, write $h(k)\coloneqq e^{-bk}$ and $\bar u\coloneqq n^{-1}\sum_{i=1}^n u(d_i)$, with $\pi_b(h)=w_b=e^{-a}z_b$. To estimate the drift weighted by $|E-\mathbb E_aE|$, we keep the weights and updates at $a$ and vary the intercept $v$ of the law over $|v-a|\le n^{-1/2}$ at fixed $b,t$.

The reward affects $q_e(a,t)$ only for $c_e>0$, and the odds at $a$ and $v$ differ by the factor $e^{a-v}$. Conditioning on $Y_{-e}$, we obtain
\[
 \begin{gathered}
 0\le q_e(a,t)-q_e(a,0)\le e^{|a-v|}q_e(v,t)\mathbf1_{\{c_e>0\}},\\
 \mathbb E_v\sum_{e\in\mathcal I}\{q_e(a,t)-q_e(a,0)\}
 \le e^{|a-v|}\mathbb E_v\sum_{e\in\mathcal I}Y_e\mathbf1_{\{c_e>0\}}
 \le 3e^{|a-v|}\mathbb E_v T=O(1)
 \end{gathered}
\]
by Lemma~\ref{lem:triangle-stein}(i), uniformly in $v$. Thus removing the reward costs $O(1)$ in $L^1(\mathbb P_v)$ in either weighted insertion sum. The zero-reward odds $(e^a/n)h(d_i^-)h(d_j^-)$ differ from $q_e(a,0)$ by $O(n^{-2})$. Replacing the endpoint degrees by $d_i,d_j$ and dropping $1-Y_e$ in $A_\omega$ cost $O(Y_e/n)$ per edge, with $\mathbb E_v E=O(n)$ by the same lemma. The remaining double sum factors because
\[
 \sum_{1\le i<j\le n}h(d_i)h(d_j)\{g(d_i)+g(d_j)\}
 =n^2\bar h\,\overline{hg}-\sum_{i=1}^n h(d_i)^2g(d_i).
\]
Multiplying by $e^a/(2n)$ leaves a diagonal correction of $O(1)$. Thus
\begin{equation}\label{eq:fd-birth-sum}
 \sum_{e\in\mathcal I}\omega_e q_e=\frac{ne^a}{2}\bar h\,\overline{hg}+O_{L^1(\mathbb P_v)}(1),
 \qquad A_\omega=\frac{ne^a}{2}\bar h\,\overline{hg}+O_{L^1(\mathbb P_v)}(1).
\end{equation}

For the deletion sum, $2\sum_{e\in\mathcal I}Y_e\omega_e=\sum_{i=1}^n d_i g(d_i-1)$ with $0g(-1)=0$. By \eqref{eq:fd-birth-sum} and $z_b=e^aw_b$,
\[
 2D_\omega=\sum_{i=1}^n\{d_i g(d_i-1)-z_bh(d_i)g(d_i)\}
      -ne^a(\bar h-w_b)\overline{hg}+O_{L^1(\mathbb P_v)}(1).
\]
Write $\overline{hg}=\pi_b(hg)+\{\overline{hg}-\pi_b(hg)\}$. To cancel the resulting linear term $-ne^a\pi_b(hg)(\bar h-w_b)$ and retain $2E-nd_b$, choose $g$ to solve
\begin{equation}\label{eq:fd-degree-weight}
 k g(k-1)-z_b h(k)g(k)=k-d_b+e^a\pi_b(hg)\{h(k)-w_b\}.
\end{equation}

The last term in \eqref{eq:fd-degree-weight} equals $z_b\pi_b(hg)\{h(k)/w_b-1\}$. We first treat the coefficient as an unknown constant $c$ and solve for $g$. Multiply the equation at $\ell$ by $\pi_b(\ell)$ and sum from $0$ to $k$. The left-hand side telescopes by $(\ell+1)\pi_b(\ell+1)=z_b h(\ell)\pi_b(\ell)$. Since the right-hand side of the recursion has mean zero under $\pi_b$, we obtain
\[
 g(k)=\frac{\sum_{\ell=k+1}^{\infty}\pi_b(\ell)[\ell-d_b+c\{h(\ell)/w_b-1\}]}{(k+1)\pi_b(k+1)},\qquad k\ge0 .
\]
Successive differences recover the recursion, including $k=0$ by centring. The ratio $\pi_b(k+1+j)/\pi_b(k+1)\le z_b^j/j!$ bounds $g$ uniformly for bounded $c,b$ and compact $a$-intervals. Shifting the summation index in the same recursion, we find $\mathbb E_{\pi_b}[D u(D-1)]=z_b\mathbb E_{\pi_b}[h(D)u(D)]$. Multiply the equation for $g$ by $(k-d_b)\pi_b(k)$ and sum over $k$. The identity then yields
\[
 z_b\pi_b(hg)=s_b^2+\frac{c}{w_b}\operatorname{Cov}_{\pi_b}(D,h(D))
             =s_b^2+\frac c{d_b}(s_b^2-d_b),
\]
since $z_bw_b=d_b$ and $z_b\operatorname{Cov}_{\pi_b}(D,h(D))=s_b^2-d_b$. With $c=z_b\pi_b(hg)$ this identity reduces to $c=d_b s_b^2/(2d_b-s_b^2)=2\sigma_b^2$ by \eqref{eq:finite-edge-variance-coefficient}, so this choice of $g$ solves \eqref{eq:fd-degree-weight}.

For bounded $u$, expand the square and apply \eqref{eq:q-joint-factorisation} at one and two vertices to obtain $\mathbb E_v|\bar u-\pi_{b,z_b(v)}(u)|^2\le K\|u\|_\infty^2/n$. Since $H_b'\le0$, differentiation of $z_b(v)=e^vH_b(z_b(v))$ shows that $0<z_b'(v)/z_b(v)\le1$. As $\partial_{\log z}\pi_{b,z}(u)=\operatorname{Cov}_{\pi_{b,z}}(u,D)$, changing $v$ to $a$ costs $O(\|u\|_\infty|v-a|)$ in the mean. Thus for $|v-a|\le n^{-1/2}$,
\begin{equation}\label{eq:fd-two-averages}
 \mathbb E_v|\bar u-\pi_b(u)|^2\le K\|u\|_\infty^2/n .
\end{equation}

Summing \eqref{eq:fd-degree-weight} over the vertices cancels the linear term in the drift, leaving
\[
 D_\omega-(E-nd_b/2)=-\frac{ne^a}{2}(\bar h-w_b)\{\overline{hg}-\pi_b(hg)\}+O_{L^1(\mathbb P_v)}(1).
\]
By \eqref{eq:fd-two-averages} and the Cauchy--Schwarz inequality, the drift error is $O(1)$ in $L^1(\mathbb P_v)$. At $v=a$, \eqref{eq:fd-birth-sum} yields $\mathbb E_a|A_\omega-n\sigma_b^2|\le K\sqrt n$ by the same bounds and $e^aw_b\pi_b(hg)/2=\sigma_b^2$.

The drift error weighted by $|E-\mathbb E_a E|$ requires an exponential moment bound. With $v=a$, the identity $\mathbb E_aD_\omega=0$ implies $\mathbb E_a E=nd_b(a)/2+O(1)$ uniformly on compact intercept intervals. Repeating the argument with the weights and law at $a+r$, we obtain $\mathbb E_{a+r}E=nd_b(a+r)/2+O(1)$. Since $d_b'(v)=\operatorname{Var}_{\pi_{b,z_b(v)}}(D)z_b'(v)/z_b(v)$ is bounded there, $|\mathbb E_{a+r}E-\mathbb E_aE|\le K(n|r|+1)$. For $u=\pm n^{-1/2}$,
\[
 \log\mathbb E_a e^{u(E-\mathbb E_a E)}
 =\int_0^u(\mathbb E_{a+r}E-\mathbb E_a E)\,dr=O(nu^2+|u|)=O(1).
\]
We keep $D_\omega$ and $d_b$ at $a$ and apply the drift estimate under $\mathbb P_{a+u}$ to obtain
\[
 \mathbb E_a[e^{u(E-\mathbb E_a E)}|D_\omega-E+nd_b/2|]
 =\mathbb E_a[e^{u(E-\mathbb E_a E)}]\,\mathbb E_{a+u}|D_\omega-E+nd_b/2|\le K .
\]
The required $O(\sqrt n)$ bound for the weighted drift error now follows from $|x|\le\sqrt n(e^{x/\sqrt n}+e^{-x/\sqrt n})$ with $x=E-\mathbb E_a E$. \end{proof}

At zero reward, the Bernoulli parameters used in Section~\ref{sec:growing-edge-proof} can be read off from the zeros of the edge-count polynomial $P(y)\coloneqq\sum_{G:\,\mathcal V(G)=[n]} e^{-bS(G)}y^{E(G)}$, with $b\ge0$. The polynomial for the $n-1$ possible edges incident to each vertex is $\sum_{j=0}^{n-1}\binom{n-1}{j}e^{-b\binom j2}y^j$. For $b>0$ this is a positive rescaling of the polynomial in Bencs, Csikv\'ari and Regts~\cite[Lemma~25]{BencsCsikvariRegts} with parameter $e^{b/2}$. When $b=0$, it equals $(1+y)^{n-1}$. In both cases the vertex polynomial has only negative real roots. By Wagner's theorem~\cite{WagnerSubgraphs}, the roots $-r_1,\ldots,-r_N$ of $P$ are also real and negative. At any edge activity $\alpha>0$, the probability generating function of $E$ factors as
\begin{equation}\label{eq:zero-reward-edge-pgf}
 \frac{P(\alpha y)}{P(\alpha)}
 =\prod_{j=1}^N\frac{r_j+\alpha y}{r_j+\alpha}.
\end{equation}
Comparing \eqref{eq:zero-reward-edge-pgf} with the generating function of an independent Bernoulli sum identifies the success probabilities as $\alpha/(r_j+\alpha)$.

\subsection{Conditional probabilities and variance bounds}\label{sec:shared-local}

To estimate the edge drift at diverging mean degree, we need probability and variance bounds after a finite set of edges has been prescribed. Write \(\mathbb P^F\) for the law given \(F\subseteq G\), where \(F\) is an edge set of size \(j\). For any graph function \(g\), \(\mathbb E[g\prod_{e\in F}Y_e]=\mathbb P(F\subseteq G)\mathbb E^Fg\). We measure distances between configurations by the Hamming distance \(d_{\rm H}(x,y)\coloneqq\sum_{e\in\mathcal I}|x_e-y_e|\) and use the single-edge differences from Section~\ref{sec:growing-edge-proof} and the bounds \(\delta_n,\alpha_n\) from Section~\ref{sec:edge-fluctuations-main}.

When the influence matrix $(\sup_x|\Delta_f q_e(x)|)_{e,f\in\mathcal I}$ has row and column sums below one, Reinert and Ross~\cite[Theorem~2.1]{ReinertRoss2019} bound the effect of prescribing edges, and Wu's inequality~\cite[Theorem~2.1]{Wu2006} bounds the conditional variance in terms of the Dirichlet form on the free edges,
\[
 \mathcal D^F(f)\coloneqq\sum_{e\in\mathcal I\setminus F}\mathbb E^F[q_e(1-q_e)(\Delta_e f)^2].
\]
To check the influence condition in our model, the following lemma bounds how much flipping one edge can change the conditional probability of a neighbouring edge.

\Needspace{8\baselineskip}
\begin{lemma}\label{lem:we-local-inputs}\label{lem:new-poincare}\label{lem:bf-contraction} Suppose \(0<\eta<1\) and \(n(t_n-2b_n)_+\le M\) for a fixed \(M\ge0\). The following bounds are uniform in \(t_n\) for each fixed \(j\).

\noindent\textup{(i)} For every configuration and all edges \(e,f\),
\begin{align}
 q_e&\le e^Mq_n,\label{eq:we-conditional-upper}\\
 \sup_x|\Delta_fq_e(x)|&\le e^Mq_n\{b_n+(t_n-2b_n)_+\}\mathbf1_{\{e\sim f\}}.\label{eq:we-influence}
\end{align}
The probability bound also holds after conditioning on any subset of the other coordinates. When \(t_n\le2b_n\), both bounds hold with \(M=0\).

\noindent\textup{(ii)} If the row and column sums in \eqref{eq:we-influence} are at most \(\alpha<1\), then for any graph function \(f\) and Hamming \(1\)-Lipschitz function \(g\),
\begin{align}
 \operatorname{Var}^{F}(f)&\le\frac{\mathcal D^F(f)}{1-\alpha},\label{eq:global-pinned-poincare}\\
 |\mathbb E^Fg-\mathbb Eg|&\le\frac{j}{1-\alpha}.\label{eq:global-pinned-comparison}
\end{align}

\noindent\textup{(iii)} If \(b_n(1+nq_n)\to0\), then
\begin{equation}\label{eq:we-template}
 \mathbb P(F\subseteq G)=q_n^j\{1+O_F(\delta_n)\}.
\end{equation}
In the special case \(t_n\le2b_n\), this probability is at most \(q_n^j\) and its relative error is \(O_F(b_n(1+nq_n))\). The implied constants depend only on \(a,\eta,M,F\). \end{lemma}

\begin{proof}[Proof of Lemma~\ref{lem:we-local-inputs}.] \textbf{Part (i).} For \(e=ij\), each common neighbour contributes twice to \(\Delta_e S=d_i^-+d_j^-\). Hence
\[
 -b_n\Delta_eS+t_nc_e\le(t_n-2b_n)_+c_e\le M,\qquad
 q_e\le\Psi(a-\eta\log n+M)\le e^M q_n.
\]
The bound on \(q_e\) holds conditional on any prescription outside \(e\) by averaging. Applying it along \(F'\), we find
\begin{equation}\label{eq:we-pinned-upper}
 \mathbb P(F'\subseteq G\mid\mathcal A)\le(e^M q_n)^{|F'|},\qquad
 \mathcal A\text{ fixes only edges outside }F'.
\end{equation}
For \(f=ik\) the logit increment at \(ij\) is \(-b_n+t_nY_{jk}\). Since \(\Psi'\le\Psi\le e^M q_n\) between the two logits,
\[
 |\Delta_fq_e|\le e^Mq_n|-b_n+t_nY_{jk}|
 \le e^Mq_n\{b_n+(t_n-2b_n)_+\},\qquad
 \Delta_fq_e=0\ \ (f\not\sim e).
\]
By symmetry this also covers \(f=jk\). For \(t_n\le2b_n\) both estimates hold with \(M=0\).

\medskip\noindent\textbf{Part (ii).} Each edge has \(2(n-2)\) neighbours, so all influence sums in \eqref{eq:we-influence} are at most \(2(n-2)e^Mq_n\{b_n+(t_n-2b_n)_+\}\le\alpha_n\), with bound \(2(n-2)b_nq_n\) for \(t_n\le2b_n\). Prescribing \(F\) only removes entries. Given a common bound \(\alpha<1\), we have by Wu's inequality~\cite[Theorem~2.1 and equation~(2.4)]{Wu2006}
\[
 (1-\alpha)\operatorname{Var}^F(f)
 \le\sum_{e\in\mathcal I\setminus F}\mathbb E^F\operatorname{Var}(f\mid Y_{-e})
 =\sum_{e\in\mathcal I\setminus F}\mathbb E^F[q_e(1-q_e)(\Delta_e f)^2]=\mathcal D^F(f).
\]
Apply Reinert and Ross~\cite[Theorem~2.1]{ReinertRoss2019} with \(p=1\) and the unconditional law as reference. Its Glauber chain is irreducible by positivity. Only the one-edge laws on \(F\) change, and \(\sup_e\|\Delta_e g\|_\infty\le1\), so
\[
 (1-\alpha)|\mathbb E^Fg-\mathbb Eg|
 \le\mathbb E^F\sum_{e\in\mathcal I}
       |\mathbb P^F(Y_e=1\mid Y_{-e})-q_e|
 =\mathbb E^F\sum_{e\in F}(1-q_e)\le j .
\]

\medskip\noindent\textbf{Part (iii).} For \(e\notin F\), at most \(2j\) terms of either \(\Delta_e S\) or \(c_e\) involve prescribed edges. We use \eqref{eq:we-pinned-upper} for the remaining one- and two-edge probabilities, so
\[
 \mathbb E^F\Delta_eS\le2j+2(n-2)e^Mq_n,\qquad
 \mathbb E^Fc_e\le2j+(n-2)e^{2M}q_n^2 .
\]
By the mean value theorem, with \(\Psi'\le e^Mq_n\) between the reference and conditional logits,
\[
 \left|\frac{\mathbb P^F(Y_e=1)}{q_n}-1\right|
 \le\frac{\mathbb E^F|q_e-q_n|}{q_n}
 \le e^M\{b_n\mathbb E^F\Delta_eS+t_n\mathbb E^Fc_e\}
 =O_j(\delta_n).
\]
Since \(\delta_n\le3b_n(1+nq_n)+M/n+Mq_n^2=o(1)\), the product over the prescribed edges satisfies
\[
 \frac{\mathbb P(\{e_1,\ldots,e_j\}\subseteq G)}{q_n^j}
 =\prod_{k=1}^j
   \frac{\mathbb P(Y_{e_k}=1\mid Y_{e_1}=\cdots=Y_{e_{k-1}}=1)}{q_n}
 =1+O_j(\delta_n),
\]
where the first factor is unconditional. For \(t_n\le2b_n\), the derivative bound with \(M=0\) and the sign in (i) imply \(0\le q_n-q_e\le b_nq_n\Delta_eS\), so each factor lies between \(1-O_j(b_n(1+nq_n))\) and one. \end{proof}
Global contraction follows from the preceding lemma for \(t_n\le2b_n+M/n\) in (W) and for \(t_n\le2b_n\) in (B), where \(2(n-2)b_nq_n\le2Be^a<1\). In the remaining fixed-power cases with \(t_n\le3b_n\), the next lemma bounds the probability of exceeding a degree or codegree cutoff even after finitely many edges are prescribed. For constants \(K_0,A_0>0\), put \(R_n\coloneqq\lceil K_0nq_n\rceil\), \(C_n\coloneqq\lceil A_0nq_n/\log n\rceil\) and define
\begin{equation}\label{eq:localized-good-set}
 \mathcal A_n\coloneqq\{\max_i d_i\le R_n,\ \max_{i<j}c_{ij}\le C_n\}.
\end{equation}

\begin{lemma}\label{lem:localized-restoration} Suppose \(0<\eta<1\), \(b_n=Bn^{-\gamma_1}\) with \(B>0\) and \(\gamma_1\ge1-\eta\), and \(0\le t_n\le3b_n\). Let \(\mathcal A_n\) be as in \eqref{eq:localized-good-set}. Then there exist \(K_0,A_0>0\) such that for every fixed \(j\) and every edge set \(F\) of size at most \(j\),
\begin{gather}
 \mathbb P(\mathcal A_n^c)+\mathbb P^F(\mathcal A_n^c)\le K_j e^{-c_jnq_n},\label{eq:localized-bad-tail}\\
 q_e\le q_ne^{3b_nC_n}=q_n\{1+O(1/\log n)\}\le Kq_n\quad\text{on }\mathcal A_n,\label{eq:localized-probability}\\
 c_jq_n^{|F|}\le\mathbb P(F\subseteq G)\le K_jq_n^{|F|}.\label{eq:localized-patterns}
\end{gather}
For graphs obtained from \(\mathcal A_n\) by at most \(j\) edge changes, the degree and codegree caps are \(R_n+j,C_n+j\), and \eqref{eq:localized-probability} holds with \(C_n+j\). In (W), \eqref{eq:we-template} also holds. All estimates are uniform for large \(n\) and admissible \(t_n\), with constants depending only on the fixed parameters and, where indicated, on \(j\) or \(F\). \end{lemma}

\begin{proof}[Proof of Lemma~\ref{lem:localized-restoration}.] Given \(G-i\), write \(W\) for the neighbourhood of \(i\). Restoring \(i\) with neighbourhood \(U\) creates \(\Delta T=|\mathcal E(G[U])|\) triangles and \(\Delta S=\binom{|U|}{2}+\sum_{w\in U}d_w(G-i)\ge3\Delta T\) two-stars. Since \(t_n\le3b_n\), comparison with the empty neighbourhood shows that \(\mathbb P(W=U\mid G-i)\le(e^an^{-\eta})^{|U|}\). For \(A\subseteq[n]\setminus\{i\}\) determined by \(G-i\) and \(k\ge\max\{1,|A|q_n\}\), the binomial Chernoff bound reads here
\[
 \mathbb P(|W\cap A|\ge k\mid G-i)
 \le \sum_{U\subseteq[n]\setminus\{i\},\,|U\cap A|\ge k}(e^an^{-\eta})^{|U|}
 =\frac{\mathbb P\{\operatorname{Bin}(|A|,q_n)\ge k\}}{(1-q_n)^{n-1}}
 \le\frac{(e|A|q_n/k)^k}{(1-q_n)^{n-1}} .
\]
Take \(A=[n]\setminus\{i\}\) for the degree and \(A=N_{G-i}(j)\) for the codegree. In the latter case restrict to \(|N_{G-i}(j)|\le R_n\). We have \(-(n-1)\log(1-q_n)\sim nq_n\) and \(C_n/(eR_nq_n)\asymp n^\eta/\log n\), so the two exponents satisfy
\[
 \begin{aligned}
 \log\mathbb P(d_i>R_n\mid G-i)
 &\le -(n-1)\log(1-q_n)-R_n\log\frac{R_n}{e(n-1)q_n}\\
 &=\{1-K_0\log(K_0/e)+o(1)\}nq_n,\\
 \log\mathbb P(c_{ij}>C_n\mid G-i)
 &\le -(n-1)\log(1-q_n)-C_n\log\frac{C_n}{eR_nq_n}
 =\{1-A_0\eta+o(1)\}nq_n .
 \end{aligned}
\]
With \(K_0>4e\), \(A_0>3/\eta\), both exponents are at most \(-cnq_n\). Using \(|N_{G-i}(j)|\le d_j\) and \(nq_n/\log n\to\infty\), we obtain
\[
 \mathbb P(c_{ij}>C_n)\le e^{-cnq_n}+\mathbb P(d_j>R_n),\qquad
 \varepsilon_n\coloneqq\mathbb P(\mathcal A_n^c)\le Kn^2e^{-cnq_n}\le Ke^{-c'nq_n}.
\]

To condition on \(F\subseteq G\), first bound its probability from below. On \(\mathcal A_n\), the degree and codegree cutoffs imply
\[
 -2b_nR_n\le-b_n(d_i^-+d_j^-)+t_nc_e\le3b_nC_n,\qquad
 e^{-2b_nR_n}q_n\le q_e\le e^{3b_nC_n}q_n .
\]
Since \(b_nR_n=O(1)\) and \(b_nC_n=O(1/\log n)\), this proves \eqref{eq:localized-probability}. After \(j\) flips the cutoffs increase by at most \(j\). For \(e\in F\), condition on \(Y_{-e}\) and use the bounds on \(q_e\) to obtain
\[
 \begin{aligned}
 \mathbb P(F\subseteq G)&=\mathbb E[\mathbf1_{\{F\setminus\{e\}\subseteq G\}}q_e],\\
 cq_n\{\mathbb P(F\setminus\{e\}\subseteq G)-\varepsilon_n\}
 &\le\mathbb P(F\subseteq G)\le Kq_n\mathbb P(F\setminus\{e\}\subseteq G)+\varepsilon_n .
 \end{aligned}
\]
Prescribing the \(j=|F|\) edges successively from the empty set, we obtain
\[
 \begin{aligned}
 (cq_n)^j-O_j(q_n\varepsilon_n)&\le\mathbb P(F\subseteq G)\le(Kq_n)^j+O_j(\varepsilon_n),\\
 \mathbb P^F(\mathcal A_n^c)&\le\frac{\varepsilon_n}{\mathbb P(F\subseteq G)}
 \le K_j q_n^{-j}e^{-c'nq_n}\le K_j e^{-c_jnq_n}.
 \end{aligned}
\]
Here \(\varepsilon_n=o(q_n^j)\) for fixed \(j\). In (W), \(q_e/q_n=1+O(b_nR_n)\) on \(\mathcal A_n\) because \(b_nR_n=o(1)\). Iterating with this sharper estimate, we obtain
\[
 \left|\frac{\mathbb P(F\subseteq G)}{q_n^j}-1\right|
 \le K_j\{b_nR_n+q_n^{-j}\varepsilon_n\}=O_j(\delta_n),
\]
since \(b_nR_n=O(\delta_n)\) and the exponential error is \(o(b_nR_n)\) for these fixed powers. \end{proof}

The next lemma bounds conditional variances and the change in expectations when further edges are prescribed. We use path coupling~\cite{BubleyDyer1997} on \(\mathcal A_n\) and Lemma~\ref{lem:localized-restoration} to control its complement. The contribution from $\mathcal A_n^c$ then involves the oscillation and Hamming Lipschitz constant of $f$ on the full graph space,
\[
 \operatorname{osc}(f)\coloneqq\max f-\min f,\qquad
 \operatorname{Lip}_{\rm H}(f)\coloneqq\max_{d_{\rm H}(x,y)=1}|f(x)-f(y)|.
\]

\Needspace{8\baselineskip}
\begin{lemma}\label{lem:localized-comparison} Under the hypotheses of Lemma~\ref{lem:localized-restoration}, assume \(2Be^a<1\) if \(\gamma_1=1-\eta\). Fix \(j\) and take \(|F_0\cup F|\le j\). For every graph function \(f\) and every Hamming \(1\)-Lipschitz function \(g\), we have
\begin{align}
 \operatorname{Var}^F(f)&\le K_j\mathcal D^F(f)+K_jn^3\operatorname{osc}(f)\operatorname{Lip}_{\rm H}(f)e^{-c_jnq_n},
 \label{eq:local-defective-poincare}\\
 |\mathbb E^{F_0\cup F}g-\mathbb E^{F_0}g|&\le K_j,
 \label{eq:bf-pinned-comparison}\\
 |\mathbb E^{F_0\cup F}q_e-\mathbb E^{F_0}q_e|&\le K_j b_nq_n,\qquad e\notin F_0\cup F,
 \label{eq:localized-pinned-probability}\\
 \mathbb P(F\subseteq G)&=\widetilde p_n^{|F|}\{1+O_j(b_n)\},
 \label{eq:localized-true-pattern}
\end{align}
\noindent where the estimates hold for sufficiently large \(n\), uniformly over admissible \(t_n\). The constants \(K_j,c_j>0\) and the implied constant may depend on \(a,\eta,B,\gamma_1,j\) and, in (B), the gap \(1-2Be^a\). \end{lemma}

\begin{proof}[Proof of Lemma~\ref{lem:localized-comparison}.] We couple updates at the same edge. A stationary coupling compares the two prescribed laws, and a coupling started independently under one law bounds the lag-\(m\) covariance used in the variance estimate.

For \(X,Y\in\mathcal A_n\) differing only at \(f=ik\), the logit increment at \(ij\) is \(-b_n+t_nY_{kj}\). Equation~\eqref{eq:localized-probability} bounds the logistic derivative between the two logits, so
\[
 |q_{ij}(X)-q_{ij}(Y)|
 \le q_ne^{3b_nC_n}|-b_n+t_nY_{kj}|
 \le q_ne^{3b_nC_n}\{b_n+(t_n-2b_n)_+Y_{kj}\}.
\]
Since \(d_i^-+d_k^-\le2R_n\) and \(t_n\le3b_n\), the sum over the edges meeting \(i\) or \(k\) satisfies
\begin{align}
 \sum_{e\in\mathcal I}|q_e(X)-q_e(Y)|
 &\le q_ne^{3b_nC_n}\{2(n-2)b_n+(t_n-2b_n)_+(d_i^-+d_k^-)\}\notag\\
 &\le 2b_nq_ne^{3b_nC_n}(n-2+R_n).
 \label{eq:localized-column-sum}
\end{align}
This bound tends to zero in (W) and to \(2Be^a<1\) in (B), so it is at most \(1-\kappa\) for some fixed \(\kappa>0\) and all large \(n\). Between arbitrary \(X,Y\in\mathcal A_n\), delete \(X\setminus Y\) before adding \(Y\setminus X\). Each intermediate graph is a subgraph of \(X\) or \(Y\) and hence satisfies both the degree and codegree cutoffs. Thus we sum \eqref{eq:localized-column-sum} along this shortest path to find
\[
 \sum_{e\in\mathcal I}|q_e(X)-q_e(Y)|\le(1-\kappa)d_{\rm H}(X,Y).
\]

Run the chains with stationary marginals \(\mathbb P^{F_0}\), \(\mathbb P^{F_0\cup F}\) and a common uniform variable for each update. For \(D_m\coloneqq d_{\rm H}(X_m,Y_m)\), we distinguish updates at free and prescribed edges, obtaining
\[
 \begin{aligned}
 &\mathbb E[D_{m+1}\mid X_m,Y_m]-(1-N^{-1})D_m\\
 &\quad=\frac1N\sum_{e\in\mathcal I\setminus(F_0\cup F)}|q_e(X_m)-q_e(Y_m)|
   +\frac1N\sum_{e\in F\setminus F_0}(1-q_e(X_m))\\
 &\quad\le\frac{(1-\kappa)D_m+|F\setminus F_0|}{N}
      +\mathbf1_{\{X_m\notin\mathcal A_n\}}+\mathbf1_{\{Y_m\notin\mathcal A_n\}}.
 \end{aligned}
\]
Taking expectations and applying \eqref{eq:localized-bad-tail} to the two indicators, we find
\begin{gather}
 \mathbb E D_{m+1}\le r\,\mathbb E D_m+|F\setminus F_0|/N+\varepsilon,
 \qquad r\coloneqq1-\kappa/N,\label{eq:localized-coupling-recursion}\\
 \text{where}\quad \varepsilon\coloneqq\mathbb P^{F_0}(\mathcal A_n^c)+\mathbb P^{F_0\cup F}(\mathcal A_n^c)\le K_je^{-c_jnq_n}.\notag
\end{gather}
A stationary coupling exists by finiteness and has the prescribed marginals by irreducibility. In this coupling \(\mathbb E D_{m+1}=\mathbb E D_m\), so
\[
 |\mathbb E^{F_0\cup F}g-\mathbb E^{F_0}g|
 \le\mathbb E D_m\le\frac{|F\setminus F_0|+N\varepsilon}{\kappa}\le K_j .
\]
For \(e\notin F_0\cup F\), the single-edge estimate along the same path bounds \(|q_e(X_m)-q_e(Y_m)|\) by \(2b_nq_ne^{3b_nC_n}D_m\) when both graphs lie in \(\mathcal A_n\) and by one elsewhere. Hence
\[
 |\mathbb E^{F_0\cup F}q_e-\mathbb E^{F_0}q_e|
 \le 2b_nq_ne^{3b_nC_n}\mathbb E D_m+\varepsilon=O_j(b_nq_n),
\]
since \(\varepsilon=o(b_nq_n)\). Take \(F_0=\varnothing\). Since \(\widetilde p_n=\mathbb E q_e\ge cq_n\) by \eqref{eq:localized-patterns},
\[
 \frac{\mathbb P(F\cup\{e\}\subseteq G)}{\widetilde p_n\,\mathbb P(F\subseteq G)}
 =\frac{\mathbb E^F q_e}{\widetilde p_n}=1+O_j(b_n).
\]
The product of these ratios proves \eqref{eq:localized-true-pattern}.

For the variance, start both chains independently from \(\mathbb P^F\). Taking \(F_0=F\) in \eqref{eq:localized-coupling-recursion} and using \(D_0\le N\), we have
\[
 \mathbb E D_m\le Nr^m+\varepsilon\frac{1-r^m}{1-r}
 \le N(r^m+\varepsilon/\kappa).
\]
Since the updates and \(Y_0\) are independent of \(X_0\), so is \(Y_m\). Thus
\[
 \operatorname{Cov}(f(X_0),f(X_m))
 =\mathbb E[(f(X_0)-\mathbb E^F f)\{f(X_m)-f(Y_m)\}]
 \le\operatorname{osc}(f)\operatorname{Lip}_{\rm H}(f)\,\mathbb E D_m .
\]
To convert this covariance estimate to a variance bound, consider the one-step operator \(P\). It averages conditional expectations at free edges and identity updates at prescribed edges, so its spectrum lies in \([0,1]\). Set \(f^{\mathrm c}=f-\mathbb E^F f\). By stationarity, \(\langle f^{\mathrm c},P^m f^{\mathrm c}\rangle_{\mathbb P^F}=\operatorname{Cov}(f(X_0),f(X_m))\). If \(\lambda\le\sqrt r\), then \(1-\lambda\ge\kappa/(2N)\), while \(\lambda\ge\sqrt r\) implies \(\lambda^m\ge r^{m/2}\). We integrate \(1\le(2N/\kappa)(1-\lambda)+r^{-m/2}\lambda^m\) against the spectral measure of \(f-\mathbb E^Ff\) and use \(N\langle f,(I-P)f\rangle_{\mathbb P^F}=\mathcal D^F(f)\) to conclude that
\[
 \begin{aligned}
 \operatorname{Var}^F(f)
 &\le\frac2\kappa\mathcal D^F(f)+r^{-m/2}\operatorname{Cov}(f(X_0),f(X_m))\\
 &\le\frac2\kappa\mathcal D^F(f)
    +N\operatorname{osc}(f)\operatorname{Lip}_{\rm H}(f)
      (r^{m/2}+\kappa^{-1}\varepsilon r^{-m/2}).
 \end{aligned}
\]
For \(m=\lceil c_jnq_n/|\log r|\rceil\) and large \(n\), \(r\ge1/2\) and \(r^{m/2}+\varepsilon r^{-m/2}=O_j(e^{-c_jnq_n/2})\). This proves \eqref{eq:local-defective-poincare} with a smaller exponent. \end{proof}

\subsection{Local moments and the edge drift}\label{app:diverging-proofs}

In (W) with \(t_n\le2b_n+M/n\), the influence sums tend to zero even for general sequences satisfying \(b_n(1+nq_n)\to0\), so Lemma~\ref{lem:we-local-inputs} applies globally. Otherwise, \(b_n=Bn^{-\gamma_1}\) with \(B>0\) and \(t_n\le3b_n\). The variance bound \eqref{eq:local-defective-poincare} holds globally, while the conditional probability bounds hold on \(\mathcal A_n\) in \eqref{eq:localized-good-set}. After at most \(j\) edge changes, the degree and codegree cutoffs become \(R_n+j\) and \(C_n+j\). The exponential errors here and in Appendix~\ref{app:triangle-drift-proof} arise only in this local case. For \(|F|\le j\), including \(F=\varnothing\), \(\mathbb P^F(\mathcal A_n^c)\le K_j e^{-c_jnq}\) by \eqref{eq:localized-bad-tail}. This bound decays faster than any power of \(n^{-1}\) since \(nq\asymp n^{1-\eta}\).

\begin{proof}[Proof of Lemma~\ref{lem:bf-local-moments}.] The global conditional probability bounds follow from Lemma~\ref{lem:we-local-inputs}(i)--(ii). Locally, take $e=12$ and $f=13$. After $j$ changes from $\mathcal A_n$ and a flip at $f$, every codegree is at most $C_n+j+1$. By \eqref{eq:localized-probability}, the logistic derivative along this update is at most $K_jq$. The log odds at $e$ change by $-b_n+t_nY_{23}$ when $f$ is inserted, so
\[
 |\Delta_f q_e|\le K_jq\,|-b_n+t_nY_{23}|\le K_jq(b_n+t_n)
 \quad(f=13),\qquad \Delta_fq_e=0\quad(f\not\sim e).
\]
Symmetry extends this bound to the other endpoint. Use \eqref{eq:localized-bad-tail} with $F=\varnothing$ and $\operatorname{Lip}_{\rm H}(g)\le\operatorname{osc}(g)\le n^L$ in \eqref{eq:local-defective-poincare} to obtain \eqref{eq:growing-variance-input}.

In (W), $\widetilde p=q\{1+O(\delta_n)\}$ by Lemmas~\ref{lem:we-local-inputs}(iii) and~\ref{lem:localized-restoration}. Under (B), the cutoffs defining $\mathcal A_n$ in \eqref{eq:localized-good-set} bound the interaction terms in the log odds,
\[
 b_n(d_i^-+d_j^-)\le 2b_n R_n=O(1),\qquad
 t_n c_{ij}\le t_n C_n=O(1/\log n).
\]
Hence $cq\le q_e\le Kq$ on \(\mathcal A_n\). Since $\widetilde p=\mathbb E q_e$ and $q_e\le1$ on the complement,
\[
 cq\,\mathbb P(\mathcal A_n)\le\widetilde p
 \le Kq+\mathbb P(\mathcal A_n^c)=O(q).
\]
Consequently $d=(n-1)\widetilde p\asymp nq$ in both regimes. As $(b_n+t_n)nq=O(1)$ in (B) and the same quantity tends to zero in (W), \eqref{eq:bf-edge-comparability} follows.

For the conditional variances of degrees and codegrees, note that a single edge changes a degree by at most one and $\Delta_{ik}c_{ij}=Y_{jk}$, $\Delta_{jk}c_{ij}=Y_{ik}$. Substituting these differences into \eqref{eq:global-pinned-poincare} with \eqref{eq:we-pinned-upper} in the global case, or into \eqref{eq:local-defective-poincare} with \eqref{eq:localized-patterns} in the local case, we obtain
\begin{align}
 \operatorname{Var}^F(d_i^-)
 &\leq K\sum_{e\in\mathcal I\setminus F:\,i\in e}\mathbb E^Fq_e
       +O(n^Ke^{-cnq})\leq K_jnq,\notag\\
 \operatorname{Var}^F(c_{ij})
 &\leq Kq\sum_{k\in[n]\setminus\{i,j\}}
       \{\mathbb E^FY_{ik}+\mathbb E^FY_{jk}\}
       +O(n^Ke^{-cnq})\leq K_j(nq^2+jq).
 \label{eq:bf-local-degree-var}
\end{align}
At most $2j$ indicators are fixed in the second sum, and the others have mean at most $K_jq$. Both statistics are 1-Lipschitz in the Hamming distance. By \eqref{eq:global-pinned-comparison} and \eqref{eq:bf-pinned-comparison}, uniformly over $|F|\le j$ and the marked vertices,
\begin{equation}\label{eq:bf-local-mean-shift}
 |\mathbb E^Fd_i^--\mathbb Ed_i^-|+|\mathbb E^Fc_{ij}-\mathbb Ec_{ij}|\le K_j.
\end{equation}

To compare the probability of a prescribed set with the product of its edge marginals, take $|F|<j$ and $e\notin F$. In the global range, by \eqref{eq:global-pinned-comparison} and \eqref{eq:we-influence},
\[
 |\mathbb E^Fq_e-\widetilde p|
 \le \frac{|F|}{1-\alpha_n}\operatorname{Lip}_{\rm H}(q_e)
 \le K_j q(b_n+t_n).
\]
For fixed powers with $t_n\le3b_n$, the same estimate follows from \eqref{eq:localized-pinned-probability}. Since $F\subseteq G$ depends only on $Y_{-e}$ and $\widetilde p\asymp q$, we may condition on $Y_{-e}$ to write
\[
 \frac{\mathbb P(F\cup\{e\}\subseteq G)}
      {\widetilde p\,\mathbb P(F\subseteq G)}
 =\frac{\mathbb E^Fq_e}{\widetilde p}=1+O_j(b_n+t_n).
\]
Multiply these ratios over the $j$ prescribed edges, beginning with the empty set, to obtain \eqref{eq:bf-actual-pattern}. \end{proof}

Expanding the conditional probabilities about the mean log odds separates the linear drift from the Taylor remainder. In the increment of $H_n$, $k$ cancels the two-star term $-2a_*b_n(n-2)$, leaving a linear term in the degrees at the endpoints of the updated edge.

\begin{proof}[Proof of Lemma~\ref{lem:edge-drift-remainder}.] For $e=ij$, write $q_e=\Psi(\ell+\zeta_e)$, where the centred local field is
\[
  \zeta_e\coloneqq -b_n(d_i^-+d_j^--2(n-2)\widetilde p)+t_n(c_{ij}-\mathbb Ec_{12}).
\]
By \eqref{eq:bf-actual-pattern}, $\mathbb Ec_{12}\le Knq^2$. Combining the mean shifts in \eqref{eq:bf-local-mean-shift} with the variances in \eqref{eq:bf-local-degree-var}, we have for every $|F|\le j$, including prescriptions with $e\in F$,
\begin{align}
 |\mathbb E^F\zeta_e|&\le K_j(b_n+t_n),\label{eq:bf-conditional-logit-moments}\\
 \mathbb E^F\zeta_e^2&=\operatorname{Var}^F(\zeta_e)+(\mathbb E^F\zeta_e)^2
 \le K_j\{b_n^2 d+t_n^2(dq+jq)+(b_n+t_n)^2\}
 \le K_j(b_n+t_n)^2d .\notag
\end{align}

Since $t_n\mathbb Ec_{12}=O(t_n d q)=O(q)$, the mean logit satisfies $\ell\le a-\eta\log n+O(q)$ and hence $\Psi(\ell)=O(q)$. By Lemma~\ref{lem:bf-local-moments}, this bound holds for $q_e$ globally or within any fixed number of flips from $\mathcal A_n$ in the local case. Along the interval from $\ell$ to $\ell+\zeta_e$ we then have $|\Psi''|\le\Psi'\le\Psi=O(q)$, so Taylor's formula takes the form
\begin{equation}\label{eq:bf-local-taylor}
 q_e=q_*+a_*\zeta_e+R_e,\qquad |R_e|\le Kq\zeta_e^2.
\end{equation}
The equality in \eqref{eq:bf-local-taylor} defines $R_e$ everywhere. As $\mathbb E\zeta_e=0$, we obtain \eqref{eq:bt-pinned-p} by averaging and applying \eqref{eq:bf-conditional-logit-moments}, with \eqref{eq:localized-bad-tail} on $\mathcal A_n^c$ in the local case,
\[
 |\widetilde p-q_*|=|\mathbb E R_e|
 \le Kq\mathbb E\zeta_e^2+O(n^K e^{-cnq})
 \le Kq(b_n+t_n)^2d .
\]

For the conditional second moment, $|q_e-q_*|\le Kq|\zeta_e|$ by the mean value theorem under the same derivative bound. In the local case we also use $|q_e-q_*|\le1$ on $\mathcal A_n^c$. Thus~for~\mbox{$|F|\le j$}~and~every~$e$,
\begin{equation}\label{eq:pinned-logit-second-moment}
 \begin{aligned}
 \mathbb E^F(q_e-\widetilde p)^2
 &\le 2\mathbb E^F(q_e-q_*)^2+2(q_*-\widetilde p)^2\\
 &\le Kq^2\mathbb E^F\zeta_e^2+2(q_*-\widetilde p)^2+O_j(n^K e^{-cnq})
 \le K_jq^2(b_n+t_n)^2d .
 \end{aligned}
\end{equation}
The last inequality uses $(b_n+t_n)d=O(1)$ and \eqref{eq:bf-conditional-logit-moments}. For the local estimate, the lower bound $b_n+t_n\ge Bn^{-\gamma_1}$ allows us to absorb the exponential errors in both moment bounds.

To estimate the increment of the drift remainder $H_n$ at $f=ij$, we first expand $\Delta_f A$. Only edges $e\sim f$ contribute. Since $\Delta_fc_{iu}=Y_{ju}$ and $\Delta_fc_{ju}=Y_{iu}$ for $u\notin\{i,j\}$, substitution of \eqref{eq:bf-local-taylor} and $k$ from \eqref{eq:bf-drift-decomposition} yields
\[
\begin{aligned}
 \Delta_f H_n
 &=k+a_*\sum_{e\in\mathcal I:\,e\sim f}\Delta_f\zeta_e
      +\sum_{e\in\mathcal I:\,e\sim f}\Delta_fR_e\\
 &=k+a_*\biggl\{-2(n-2)b_n+t_n\sum_{u\in[n]\setminus\{i,j\}}(Y_{iu}+Y_{ju})\biggr\}
      +\sum_{e\in\mathcal I:\,e\sim f}\Delta_fR_e\\
 &=a_*t_n(d_i^-+d_j^--2d+1)+\sum_{e\in\mathcal I:\,e\sim f}\Delta_fR_e .
\end{aligned}
\]
The degree term in parentheses has mean $2(n-2)\widetilde p-2d+1=1-2\widetilde p$ and variance at most $2\operatorname{Var}(d_i^-)+2\operatorname{Var}(d_j^-)=O(d)$ by \eqref{eq:bf-local-degree-var}.

As a function of $u=\zeta_e$, the Taylor remainder has derivative $\Psi'(\ell+u)-\Psi'(\ell)$. On the graphs covered by \eqref{eq:bf-local-taylor}, $|\Psi''|\le Kq$ between $\ell$ and either updated logit. Integrating between the two centred field values, we find
\[
 |\Delta_fR_e|
 \le Kq|\Delta_f\zeta_e|(|\zeta_e|+|\Delta_f\zeta_e|)
 \le Kq(b_n+t_n)(|\zeta_e|+b_n+t_n).
\]
In the local case we also need a bound on $\mathcal A_n^c$. There, $|\Psi'|\le1/4$ implies $|\Delta_fR_e|\le|\Delta_f\zeta_e|/2$. Thus \eqref{eq:localized-bad-tail} yields
\[
 \mathbb E^F\!\left[(\Delta_f R_e)^2\mathbf1_{\mathcal A_n^c}\right]
 \le (b_n+t_n)^2\mathbb P^F(\mathcal A_n^c)/4
 \le K_j(b_n+t_n)^2e^{-c_jnq}.
\]
Combining \eqref{eq:bf-conditional-logit-moments} with the exceptional contribution in the local case, we have, uniformly for $|F|\le j$,
\begin{equation}\label{eq:bf-remainder-increment}
 \{\mathbb E^F(\Delta_fR_e)^2\}^{1/2}\le K_j q(b_n+t_n)^2\sqrt d,\qquad e\sim f .
\end{equation}

Taking \(F=\varnothing\) in \eqref{eq:bf-remainder-increment} and using the degree bound, we then obtain
\[
 \|\Delta_f H_n\|_2\le Kqt_n\sqrt d+\sum_{e\in\mathcal I:\,e\sim f}\|\Delta_fR_e\|_2
 \le K\sqrt d\{qt_n+nq(b_n+t_n)^2\}.
\]
In the local case the Dirichlet weights satisfy \(q_f(1-q_f)\le Kq\) on \(\mathcal A_n\), and the contribution from \(\mathcal A_n^c\) to \eqref{eq:growing-variance-input} is exponentially small. For the global case, the weight bound holds everywhere. Since \(nq\asymp d\), this proves \eqref{eq:bf-drift-error} in the form
\[
 \frac{\operatorname{Var}(H_n)}{Nq}\le Kd\{qt_n+nq(b_n+t_n)^2\}^2
 \le K\{t_n^2q^2d+(b_n+t_n)^4d^3\}. \qedhere
\]
\end{proof}

\section{Proof for Section~\ref{sec:subgraph-triangle-proofs}}\label{app:triangle-drift-proof}

We first isolate the edge-count term in the centred triangle drift, then estimate the variances of $H_2$ and $J$. In the increment of $J=\sum_{e\in\mathcal I}(q_e-\widetilde p)(c_e-\kappa)$ at an edge $f$, every adjacent codegree has the same coefficient from the two-star penalty. We bound their sum after centring at the matched independent mean $\kappa$. For the remaining terms we condition on the edges entering each codegree and use the moments from Section~\ref{sec:balance-fluctuations}.

\begin{proof}[Proof of Lemma~\ref{lem:bt-j}.] Expanding $J$ and using $\sum_{e\in\mathcal I} c_e=S$, we find $H^{\mathrm c}=\widetilde pS^{\mathrm c}+\kappa A^{\mathrm c}+J^{\mathrm c}$. To isolate the coefficient of $E^{\mathrm c}$, we use \eqref{eq:bf-drift-decomposition} and the definition of $H_2$ to write
\[
 \widetilde p S^{\mathrm c}+\kappa A^{\mathrm c}
 =\widetilde p H_2^{\mathrm c}+\kappa H_n+
       \{2(n-2)\widetilde p^2-k\kappa\}E^{\mathrm c}
 =\widetilde p H_2^{\mathrm c}+\kappa H_n+(2-k)\kappa E^{\mathrm c}.
\]
This proves \eqref{eq:bt-h-decomposition}. For $f=ij$, the increment $\Delta_fH_2=d_i^-+d_j^--2(n-2)\widetilde p$ has mean zero. Using \eqref{eq:bf-local-degree-var} for its second moment and \eqref{eq:growing-variance-input} for $H_2$, we find
\[
 \begin{aligned}
 \mathbb E(\Delta_fH_2)^2&\le 2\operatorname{Var}(d_i^-)+2\operatorname{Var}(d_j^-)\le Kd,\\
 \operatorname{Var}(H_2)&\le Kq\sum_{f\in\mathcal I}\mathbb E(\Delta_fH_2)^2+O(n^K e^{-cnq})\le KNqd .
 \end{aligned}
\]
Here Lemma~\ref{lem:bf-local-moments} bounds $q_f$ by $Kq$ globally or on $\mathcal A_n$ in the local case, where the exponential error accounts for $\mathcal A_n^c$.

For $f=xy$, the penalty term in $\Delta_f J$ involves $\sum_{e\in\mathcal I:\,e\sim f}(c_e-\kappa)$. Before centring, the codegrees at $x$ count two-edge paths from $x$ ending outside $\{x,y\}$,
\[
 P_x\coloneqq\sum_{j\in[n]\setminus\{x,y\}}c_{xj}
 =\sum_{z\in[n]\setminus\{x\}}Y_{xz}\sum_{j\in[n]\setminus\{x,y,z\}}Y_{zj}.
\]
Group the ordered pairs of paths rooted at $x$ by the edges they share. For edge-disjoint paths, the joint probability and the product of the marginals both equal $\widetilde p^4\{1+O(b_n+t_n)\}$ by \eqref{eq:bf-actual-pattern}. Pairs sharing one edge have three distinct edges and at most three vertices besides $x$, and pairs sharing both coincide. The three types contribute, respectively,
\[
 \operatorname{Var}(P_x)
 \le K\bigl\{\underbrace{n^4(b_n+t_n)\widetilde p^4}_{\text{no shared edge}}
             +\underbrace{n^3\widetilde p^3}_{\text{one shared edge}}
             +\underbrace{n^2\widetilde p^2}_{\text{two shared edges}}\bigr\}
 \le Kd^3,
\]
where $d=(n-1)\widetilde p\to\infty$ and $(b_n+t_n)d=O(1)$ by \eqref{eq:bf-edge-comparability}. Each of the $(n-2)^2$ paths has probability $\widetilde p^2\{1+O(b_n+t_n)\}$ by \eqref{eq:bf-actual-pattern}. Since $\kappa=(n-2)\widetilde p^2$, it follows that
\[
 |\mathbb EP_x-(n-2)\kappa|\le K(n-2)^2\widetilde p^2(b_n+t_n)\le Kd .
\]
The same bounds hold at $y$. By the $L^2$ triangle inequality,
\begin{equation}\label{eq:bt-root-centred-sum}
 \biggl\|\sum_{e\in\mathcal I:\,e\sim f}(c_e-\kappa)\biggr\|_2
 =\bigl\|P_x+P_y-2(n-2)\kappa\bigr\|_2\le Kd^{3/2}.
\end{equation}

To expand $\Delta_f J$, write $q_e'\coloneqq q_e(Y^{(f,1-Y_f)})$ for the conditional edge probability after toggling $f$. With $\Delta_fq_e=a_*(-b_n+t_n\Delta_fc_e)+\Delta_fR_e$, the discrete product rule takes the form
\begin{align}
 \Delta_fJ&=\sum_{e\in\mathcal I:\,e\sim f}\{(c_e-\kappa)\Delta_fq_e+(q_e'-\widetilde p)\Delta_fc_e\}
 \label{eq:bt-actual-product-increment}\\
 &=-a_*b_n\sum_{e\in\mathcal I:\,e\sim f}(c_e-\kappa)+\sum_{e\in\mathcal I:\,e\sim f}\Delta_fR_e(c_e-\kappa)\notag\\
 &\quad+\sum_{e\in\mathcal I:\,e\sim f}(\Delta_fc_e)\{a_*t_n(c_e-\kappa)+q_e'-\widetilde p\}.\notag
\end{align}
For the first sum in \eqref{eq:bt-actual-product-increment}, we have $a_* b_n\|\sum_{e\in\mathcal I:\,e\sim f}(c_e-\kappa)\|_2\le Kq b_n d^{3/2}$ by \eqref{eq:bt-root-centred-sum}.

Expand the codegrees in the last two sums into terms $w_i\mathbf1_{\{D_i\subseteq G\}}g_i$, where $w_i\ge0$ is deterministic and $|D_i|\le2$. If $\mathbb E^{D_i\cup D_j}g_i^2\le L^2$ for $1\le i,j\le m$, each cross term is bounded by conditioning on at most four edges and applying the Cauchy--Schwarz inequality. Thus
\[
\begin{aligned}
 \Big\|\sum_{i=1}^m w_i\mathbf1_{\{D_i\subseteq G\}}g_i\Big\|_2^2
 &=\sum_{1\le i,j\le m}w_iw_j\,\mathbb P(D_i\cup D_j\subseteq G)\,
                   \mathbb E^{D_i\cup D_j}(g_i g_j)\\
 &\le L^2\sum_{1\le i,j\le m}w_iw_j\,\mathbb P(D_i\cup D_j\subseteq G)
  =L^2\Big\|\sum_{i=1}^mw_i\mathbf1_{\{D_i\subseteq G\}}\Big\|_2^2.
\end{aligned}
\]
By \eqref{eq:bt-root-centred-sum}, $n\kappa=O(d^2)$ and \eqref{eq:bf-local-degree-var}, the weights in the second and third sums satisfy
\[
 \begin{aligned}
 \Big\|\sum_{e\in\mathcal I:\,e\sim f}(c_e+\kappa)\Big\|_2
 &\le \Big\|\sum_{e\in\mathcal I:\,e\sim f}(c_e-\kappa)\Big\|_2+4(n-2)\kappa\le Kd^2,\\
 \Big\|\sum_{e\in\mathcal I:\,e\sim f}\Delta_fc_e\Big\|_2
 &=\|d_x^-+d_y^-\|_2\le 2(n-2)\widetilde p+K\sqrt d\le Kd .
 \end{aligned}
\]
To estimate the second sum, we apply \eqref{eq:bf-remainder-increment} conditionally on the prescribed edges. The first weight bound then yields
\[
 \Big\|\sum_{e\in\mathcal I:\,e\sim f}\Delta_fR_e(c_e-\kappa)\Big\|_2
 \le Kq(b_n+t_n)^2\sqrt d\,
       \Big\|\sum_{e\in\mathcal I:\,e\sim f}(c_e+\kappa)\Big\|_2
 \le Kq(b_n+t_n)^2d^{5/2}.
\]
Each cross term in the square of the third sum prescribes at most two edges, one from each factor \(\Delta_fc_e\). Writing \(F\) for this set of edges, we combine \eqref{eq:bf-local-degree-var} and \eqref{eq:bf-local-mean-shift} with \(|\mathbb Ec_e-\kappa|=O(\kappa(b_n+t_n))=O(q)\) from \eqref{eq:bf-actual-pattern} to obtain
\[
 \mathbb E^F(c_e-\kappa)^2=\operatorname{Var}^F(c_e)+(\mathbb E^Fc_e-\kappa)^2
 \le K(dq+q)+K(1+q)^2\le Kd .
\]
By Lemma~\ref{lem:bf-local-moments}, $|q_e'-q_e|\le Kq(b_n+t_n)$ globally or on $\mathcal A_n$. In the local case $|\Psi'|\le1/4$, so the contribution of $\mathcal A_n^c$ to $\mathbb E^F(q_e'-q_e)^2$ is at most $(b_n+t_n)^2\mathbb P^F(\mathcal A_n^c)/16=o(q^2(b_n+t_n)^2)$ by \eqref{eq:localized-bad-tail}. Hence, using \eqref{eq:pinned-logit-second-moment} and the preceding codegree bound,
\[
 \begin{aligned}
 \mathbb E^F(q_e'-q_e)^2&\le Kq^2(b_n+t_n)^2,\\
 \mathbb E^F(q_e'-\widetilde p)^2
 &\le 2\mathbb E^F(q_e-\widetilde p)^2+2\mathbb E^F(q_e'-q_e)^2
 \le Kq^2(b_n+t_n)^2d,\\
 \mathbb E^F\{a_*t_n(c_e-\kappa)+q_e'-\widetilde p\}^2
 &\le 2a_*^2t_n^2\mathbb E^F(c_e-\kappa)^2+2\mathbb E^F(q_e'-\widetilde p)^2
 \le Kq^2(b_n+t_n)^2d .
 \end{aligned}
\]
The conditional estimate for sums of indicators now bounds the $L^2$ norm of the third sum by $Kq(b_n+t_n)\sqrt d\,\|\sum_{e\in\mathcal I:\,e\sim f}\Delta_fc_e\|_2\le Kq(b_n+t_n)d^{3/2}$.

Combining the three bounds in \eqref{eq:bt-actual-product-increment}, we conclude that
\[
 \|\Delta_f J\|_2\le Kq d^{3/2}\{b_n+(b_n+t_n)^2d+(b_n+t_n)\}
 \le Kq(b_n+t_n)d^{3/2},
\]
since $(b_n+t_n)d=O(1)$. Summing over $f$ in the variance bound uses $q_f(1-q_f)\le Kq$ and incurs an exponential error on $\mathcal A_n^c$ in the local case. Since $Nq\asymp d^2/q$ and $V\asymp d^3(1+dq)$, we obtain \eqref{eq:bt-j-variance},
\[
 \frac{\operatorname{Var}(J)}{V}
 \le \frac{KNq}{V}\{q(b_n+t_n)d^{3/2}\}^2
 \le K\,\frac{\{(b_n+t_n)d\}^2q}{1+dq}. \qedhere
\]
\end{proof}

\end{document}